\documentclass[11pt]{amsart}
\usepackage{amsfonts,amsmath,amssymb,amsthm}
\allowdisplaybreaks[4]
\usepackage{tikz}

\usepackage{braket}
\usepackage{graphicx}
\usepackage[colorlinks,linkcolor=red,citecolor=green]{hyperref}
\newtheorem{theorem}{Theorem}
\newtheorem{lemma}[theorem]{Lemma}
\newtheorem{remark}[theorem]{Remark}
\newtheorem{proposition}[theorem]{Proposition}
\newtheorem{corollary}[theorem]{Corollary}
\numberwithin{theorem}{section}
\numberwithin{equation}{section}

\newcommand{\dd}{\mathrm{d}}

\ifdefined\pdfinfoomitdate\pdfinfoomitdate=1\fi
\begin{document}
	
	\setlength{\baselineskip}{1.1\baselineskip}
	\title[Regularity and convexity of homogeneous $k$-Hessian equations]{Regularity and convexity of solutions to the homogeneous $k$-Hessian equation}
	
	\author{Wei Zhang}
	\address{School of Mathematics and Statistics\\
		Lanzhou University\\
		Lanzhou, 730000, Gansu Province, China.}
	\email{zhangw@lzu.edu.cn}
	
	\author{Qi Zhou}
	\address{School of Mathematics and Statistics\\
		Lanzhou University\\
		Lanzhou, 730000, Gansu Province, China.}
	\email{zhouqi2025@lzu.edu.cn, zhouqimath20@lzu.edu.cn}
	
	\maketitle
	
	\begin{abstract}
		Let $G_{\Omega,a}$ be the Green function of the $k$-Hessian operator in a bounded, smooth and uniformly convex domain $\Omega\subset\mathbb{R}^n$. For $1\leq k\leq n-1$, we prove that $G_{\Omega,a}$ is smooth away from the pole $a$ and its level sets are strictly convex. Analogous regularity and strict convexity results are obtained for the Dirichlet problem in smooth uniformly convex rings. Our proof is based on the maximum principle for the largest eigenvalue of the Hessian matrix and the minimum principle for its smallest positive eigenvalue. Moreover, for $2k<n$, we prove that $(-G_{\Omega,a})^{-\frac{k}{n-2k}}$ is strictly convex and that the exponent is optimal. We also obtain two estimates for the smallest principal curvature of the level sets and a lower bound for their Gauss curvature. As an application, we give a proof of the Brunn--Minkowski inequality for the $k$-Hessian capacity of smooth uniformly convex bodies when $2k<n$.
	\end{abstract}
	
	2020 Mathematics Subject Classification. Primary 35J08, 35B50. Secondary 35J70.
	
	Keywords and phrases. Homogeneous $k$-Hessian equation, Green function, power convexity, curvature estimates for level sets, Brunn--Minkowski inequality.
	
	\section{Introduction}
	
	\subsection{Main results} In 1957, Gabriel \cite{Gabriel1957} proved that the level surfaces of the Green function of the Laplace operator in a bounded convex domain in $\mathbb{R}^3$ are strictly convex. A natural question is whether a suitable function of the Green function is convex. For example, let $G$ be the Green function of the Laplace operator in the unit ball in $\mathbb{R}^n$, $n\geq 3$, with pole at the origin and $\Delta G=\delta_0$. Then
	\[G(x)=-\frac{1}{(n-2)|\mathbb{S}^{n-1}|}(|x|^{2-n}-1).\]
	A direct calculation shows that $(-G)^{-\frac{1}{n-2}}$ is strictly convex away from the origin, while $(-G)^{-p}$ is not convex near the origin for $0<p<\frac{1}{n-2}$. This strict convexity also holds in smooth bounded convex domains, as follows from the convexity estimates of Shi \cite{Shi2015} and Jia, Ma and Shi \cite{Jia-Ma-Shi2023-PA}.
	
	In this work, we investigate the regularity and convexity of the Green function of the $k$-Hessian operator. Let $\Omega\subset\mathbb{R}^n$ be a bounded, uniformly convex domain with smooth boundary, $a\in\Omega$ and $1\leq k\leq n-1$. Recall that $\sigma_k(\nabla^2u)$ is the $k$-th elementary symmetric function of the eigenvalues of the Hessian matrix $\nabla^2u$. Throughout this paper, we denote these eigenvalues by $\lambda_1\geq \lambda_2\geq \cdots\geq \lambda_n$ and write
	\[F^{\alpha\beta}=\frac{\partial\sigma_k(\nabla^2u)}{\partial u_{\alpha\beta}},\quad 1\leq \alpha,\beta\leq n.\]
	
	Let us first recall the definition of the Green function for the $k$-Hessian operator. For the definitions of $k$-convex functions and the $k$-Hessian measure $\mu_k[u]$, we refer to Trudinger and Wang \cite{Trudinger-Wang1999}. Throughout this paper, we call a $k$-convex function admissible. In particular, $u\in C^2(\Omega)$ is admissible if and only if
	\[\sigma_j(\nabla^2u)\geq0\quad\mathrm{in}\ \Omega,\quad j=1,2,\cdots,k.\]
	In this case, $\mu_k[u]=\sigma_k(\nabla^2u)\dd x$. The Green function $G_{\Omega,a}$ with pole at $a$ is defined as the admissible solution of the Dirichlet problem
	\begin{equation}\label{Equ-green}
		\begin{cases}
			\mu_k[G_{\Omega,a}]=\delta_a & \mathrm{in}\ \Omega,\\
			\hspace{8mm}G_{\Omega,a}=0 & \mathrm{on}\ \partial\Omega,
		\end{cases}
	\end{equation}
	where $\delta_a$ is the Dirac measure at $a$. Thus $G_{\Omega,a}$ satisfies the homogeneous $k$-Hessian equation in $\Omega\setminus\{a\}$.
	
	When $\Omega$ is a ball centered at the pole, the Green function can be written explicitly in terms of the fundamental solution $G_k$ with unit mass at the origin, given by
	\begin{equation}\label{Equ-fundamental}
		G_k(x)=\begin{cases}
			\displaystyle\frac{kc_{n,k}}{2k-n}|x|^{\frac{2k-n}{k}}, & 2k\neq n,\\[5pt]
			c_{n,k}\log |x|, & 2k=n,
		\end{cases}
	\end{equation}
	where
	\[c_{n,k}=\left(\frac{k}{|\mathbb{S}^{n-1}|\binom{n-1}{k-1}}\right)^{\frac{1}{k}}.\]
	Here and below, $B_r$ denotes the ball of radius $r$ centered at the origin and $G_k(r)$ denotes the value of $G_k(x)$ on $\partial B_r$. It follows from \eqref{Equ-green} and \eqref{Equ-fundamental} that
	\[G_{B_R,0}(x)=G_k(x)-G_k(R).\]
	In this case, the Green function is smooth away from the pole and its level sets are strictly convex. Our first result shows that both properties still hold for any bounded, smooth and uniformly convex domain.
	\begin{theorem}\label{Theorem-Green}
		Let $\Omega\subset\mathbb{R}^n$ be a bounded, uniformly convex domain with smooth boundary, $a\in\Omega$ and $1\leq k\leq n-1$. Suppose that $G_{\Omega,a}$ is the unique admissible solution of the Dirichlet problem \eqref{Equ-green}. Then $G_{\Omega,a}\in C^\infty(\overline{\Omega}\setminus\{a\})$ and the level sets of $G_{\Omega,a}$ are strictly convex.
	\end{theorem}
	Here and in the sequel, we consider the level sets $\{G_{\Omega,a}=s\}$ with $G_{\Omega,a}(a)<s<0$. When $2k\leq n$, we have
	\[G_{\Omega,a}(x)=G_k(x-a)+O(1)\quad\mathrm{as}\ x\rightarrow a,\]
	and we set $G_{\Omega,a}(a)=-\infty$. When $2k>n$, $G_{\Omega,a}$ is continuous at $a$ and attains its minimum there. In either case, the corresponding sublevel set is understood to be
	\[\{x\in\Omega\setminus\{a\}\mid G_{\Omega,a}(x)<s\}\cup\{a\}.\]
	
	We next consider the power convexity of the Green function. When $2k<n$, it follows from \eqref{Equ-fundamental} that $(-G_{\Omega,a})^{-\frac{k}{n-2k}}$ is of the order of $|x-a|$ near the pole. Precisely, our main result is as follows.
	\begin{theorem}\label{Theorem-power}
		Assume that $2k<n$, and let $G_{\Omega,a}$ be the Green function in Theorem \ref{Theorem-Green}. Then
		\[v=(-G_{\Omega,a})^{-\frac{k}{n-2k}}\]
		is strictly convex in $\Omega\setminus\{a\}$ and extends to a convex function in $\Omega$ by setting $v(a)=0$. Moreover, the exponent $\frac{k}{n-2k}$ is optimal.
	\end{theorem}
	The restriction $2k<n$ is essential for the power convexity result. When $\frac{n}{2}\leq k<n$, neither $(-G_{\Omega,a})^{-p}$ nor $-(-G_{\Omega,a})^p$ is convex near the pole for any $p>0$, even when $\Omega$ is a ball and $a$ is its center. This is proved in Proposition \ref{Proposition-ball}.
	
	To prove Theorem \ref{Theorem-Green}, we first consider the Dirichlet problem for the homogeneous $k$-Hessian equation in a convex ring.
	Let $\Omega_0$ and $\Omega_1$ be two bounded, uniformly convex domains in $\mathbb{R}^n$ with smooth boundaries and $\overline{\Omega}_1\subset\Omega_0$. Consider the Dirichlet problem
	\begin{equation}\label{Equ-ring}
		\begin{cases}
			\sigma_k(\nabla^2u)=0 & \mathrm{in}\ \Omega_0\setminus\overline{\Omega}_1,\\
			\hspace{12mm} u=-1 & \mathrm{on}\ \partial\Omega_1,\\
			\hspace{12mm} u=0 & \mathrm{on}\ \partial\Omega_0.
		\end{cases}
	\end{equation}
	We have the following result.
	\begin{theorem}\label{Theorem-ring}
		Let $\Omega_0,\Omega_1\subset\mathbb{R}^n$ be bounded, smooth and uniformly convex domains with $\overline{\Omega}_1\subset\Omega_0$. Suppose that $u$ is the unique admissible solution of the Dirichlet problem \eqref{Equ-ring}. Then $u\in C^\infty(\overline{\Omega}_0\setminus\Omega_1)$ and the level sets of $u$ are strictly convex.
	\end{theorem}
	
	We next study the principal curvatures of the level sets of solutions to the homogeneous $k$-Hessian equation. At a regular point $x$ of $u$, let $\nu=\frac{\nabla u}{|\nabla u|}$ be the unit normal to the level set passing through $x$. Denote its principal curvatures by $\kappa_1\geq\kappa_2\geq\cdots\geq\kappa_{n-1}$, with the convention that the principal curvatures of a sphere with respect to the outer unit normal are positive. The level sets are said to be strictly convex if $\kappa_{n-1}>0$ at each point.
	\begin{theorem}\label{Theorem-curvature}
		Let $\Omega\subset\mathbb{R}^n$ be a bounded domain with smooth boundary. Suppose that $u\in C^4(\Omega)\cap C^2(\overline{\Omega})$ is an admissible solution of $\sigma_k(\nabla^2u)=0$ in $\Omega$ with $|\nabla u|>0$ and $\kappa_{n-1}>0$ in $\overline{\Omega}$. Then
		\begin{equation}\label{Equ-product}
			\sum_{\alpha,\beta=1}^nF^{\alpha\beta}\left(\frac{1}{|\nabla u|\kappa_{n-1}}\right)_{\alpha\beta}\geq 0\quad\mathrm{in}\ \Omega
		\end{equation}
		and
		\begin{equation}\label{Equ-ratio}
			\sum_{\alpha,\beta=1}^nF^{\alpha\beta}\left(\frac{|\nabla u|}{\kappa_{n-1}}\right)_{\alpha\beta}\geq 0\quad\mathrm{in}\ \Omega
		\end{equation}
		in the viscosity sense. In particular, for $x\in\Omega$,
		\begin{equation}\label{Equ-ringcurv}
			|\nabla u(x)|\kappa_{n-1}(x)\geq \min_{\partial\Omega}|\nabla u|\kappa_{n-1},
		\end{equation}
		and
		\begin{equation}\label{Equ-ringcurv-ratio}
			\frac{\kappa_{n-1}(x)}{|\nabla u(x)|}\geq \min_{\partial\Omega}\frac{\kappa_{n-1}}{|\nabla u|}.
		\end{equation}
	\end{theorem}
	
	An immediate consequence of \eqref{Equ-product} and \eqref{Equ-ratio} is that, in a ring bounded by two regular level sets, both
	\[\max_{\{u=s\}}\frac{1}{|\nabla u|\kappa_{n-1}}\qquad\mathrm{and}\qquad\max_{\{u=s\}}\frac{|\nabla u|}{\kappa_{n-1}}\]
	are convex functions of $s$. Indeed, any affine function of $u$ satisfies the linearized equation. In the harmonic case, \eqref{Equ-ringcurv} is due to Chang, Ma and Yang \cite{Chang-Ma-Yang2010}. Weinkove \cite{Weinkove2018} gave a two-point proof of this estimate. For convex rings, \eqref{Equ-ringcurv-ratio} follows from the convexity result of Zhang and Zhang \cite{Zhang-Zhang2013} for $p$-harmonic functions by taking $p=2$.
	
	As in the work of Ma, Ou and Zhang \cite{Ma-etal-CPAM2010} on $p$-harmonic functions, it is natural to seek a lower bound for the Gauss curvature $K=\kappa_1\kappa_2\cdots\kappa_{n-1}$ of the level sets. For this purpose, we first estimate the sum of the principal radii multiplied by a suitable power of $|\nabla u|$. The choice of the exponent is suggested by the fundamental solution $G_k$, for which
	\[|\nabla G_k|^{\frac{k}{n-k}}\sum_{i=1}^{n-1}\frac{1}{\kappa_i}
	=(n-1)|x|\big(G_k'(|x|)\big)^{\frac{k}{n-k}}
	=(n-1)c_{n,k}^{\frac{k}{n-k}}.\]
	This leads to the following result.
	\begin{theorem}\label{Theorem-Gauss}
		Under the assumptions of Theorem \ref{Theorem-curvature}, for each $x\in\Omega$,
		\begin{equation}\label{Estimate-radii}
			|\nabla u(x)|^{\frac{k}{n-k}}\sum_{i=1}^{n-1}\frac{1}{\kappa_i(x)}
			\leq\max_{\partial\Omega}|\nabla u|^{\frac{k}{n-k}}\sum_{i=1}^{n-1}\frac{1}{\kappa_i}.
		\end{equation}
		In particular,
		\begin{equation}\label{Estimate-Gauss}
			\frac{K(x)^{\frac{1}{n-1}}}{|\nabla u(x)|^{\frac{k}{n-k}}}
			\geq\min_{\partial\Omega}\frac{(n-1)K}{|\nabla u|^{\frac{k}{n-k}}\sigma_{n-2}(\kappa_1,\cdots,\kappa_{n-1})}.
		\end{equation}
		For the solution of \eqref{Equ-ring}, equality holds in either \eqref{Estimate-radii} or \eqref{Estimate-Gauss} at an interior point if and only if $\Omega_0$ and $\Omega_1$ are concentric balls.
	\end{theorem}
	
	Letting the inner boundary shrink to the pole, we obtain the following estimates for the Green function.
	\begin{corollary}\label{Theorem-levels}
		Let $G=G_{\Omega,a}$ be as in Theorem \ref{Theorem-Green}. Denote by $\nu$ and $\kappa_{n-1}^{\partial\Omega}$ the outer unit normal and the smallest principal curvature of $\partial\Omega$, respectively. Then for $x\in\Omega\setminus\{a\}$,
		\begin{equation}\label{Equ-greenproduct}
			|\nabla G(x)|\kappa_{n-1}(x)\geq \min_{\partial\Omega}G_\nu\kappa_{n-1}^{\partial\Omega},
		\end{equation}
		\begin{equation}\label{Equ-greenlow}
			\frac{|\nabla G(x)|}{\kappa_{n-1}(x)}+\frac{n-2k}{k}G(x)\leq \max_{\partial\Omega}\frac{G_\nu}{\kappa_{n-1}^{\partial\Omega}},\quad 2k\leq n,
		\end{equation}
		and
		\begin{equation}\label{Equ-greenratio}
			\frac{|\nabla G(x)|}{\kappa_{n-1}(x)}\leq \bigg(1-\frac{G(x)}{G(a)}\bigg)\max_{\partial\Omega}\frac{G_\nu}{\kappa_{n-1}^{\partial\Omega}},\quad 2k>n.
		\end{equation}
		Equality holds in \eqref{Equ-greenlow} and \eqref{Equ-greenratio} when $\Omega$ is a ball centered at $a$.
		
		Moreover, \eqref{Estimate-radii} and \eqref{Estimate-Gauss} hold for $u=G$ with the extrema taken over $\partial\Omega$. Equality holds in either estimate at an interior point if and only if $\Omega$ is a ball centered at $a$.
	\end{corollary}
	
	As an application, we prove the following Brunn--Minkowski inequality for the $k$-Hessian capacity $\mathrm{Cap}_k$ defined in Section \ref{Section 6}.
	\begin{theorem}\label{Theorem-BM}
		Let $1\leq k<\frac{n}{2}$ and let $K_0,K_1\subset\mathbb{R}^n$ be smooth uniformly convex bodies. Then, for $0\leq \lambda\leq 1$,
		\begin{equation}\label{Equ-BM}
			\begin{aligned}
				&~\mathrm{Cap}_k((1-\lambda)K_0+\lambda K_1)^{\frac{1}{n-2k}}\\
				\geq&~(1-\lambda)\mathrm{Cap}_k(K_0)^{\frac{1}{n-2k}}+\lambda\mathrm{Cap}_k(K_1)^{\frac{1}{n-2k}}.
			\end{aligned}
		\end{equation}
	\end{theorem}
	
	\subsection{Previous works}\label{Section 1.2}
	
	Let us first recall some results on the Dirichlet problem for the $k$-Hessian equation
	\[\begin{cases}
		\sigma_k(\nabla^2u)=f & \mathrm{in}\ \Omega,\\
		\hspace{10mm}u=\varphi & \mathrm{on}\ \partial\Omega.
	\end{cases}\]
	For smooth functions $f$ and $\varphi$ with $f>0$, the classical solvability of the above problem in a smooth strictly $(k-1)$-convex domain goes back to Caffarelli, Nirenberg and Spruck~\cite{CNS1985}. In the case of the Green function, the right hand side is a Dirac measure. The theory of Hessian measures developed by Trudinger and Wang \cite{Trudinger-Wang1997,Trudinger-Wang1999,Trudinger-Wang2002} yields the existence and uniqueness of the solution of \eqref{Equ-green}. The behavior of the Green function near the pole can also be studied by means of Wolff potentials. In fact, when $2k\leq n$, the pointwise estimates of Labutin \cite{Labutin2002} and Phuc and Verbitsky \cite{Phuc-Verbitsky2008} imply that $G_{\Omega,a}(x)$ and $G_k(x-a)$ have the same order of singularity at $a$.
	
	Replacing the pole by a small ball and normalizing the boundary values, we are led to the Dirichlet problem \eqref{Equ-ring} in a convex ring. The $C^{1,1}$ estimate in a fixed ring is due to Ma and Zhang~\cite{Ma-Zhang2022}. In a punctured domain, Gao, Ma and Zhang \cite{Gao-Ma-Zhang2023} obtained weighted estimates for the first and second derivatives of the solution. The question of higher regularity in these two cases is addressed in Theorems \ref{Theorem-ring} and \ref{Theorem-Green}, respectively.
	
	As we mentioned earlier, Gabriel \cite{Gabriel1957} proved the strict convexity of the level surfaces of the Green function of the Laplace operator in dimension three. In 1977, Lewis \cite{Lewis1977} obtained the analogous result for $p$-harmonic functions in convex rings in $\mathbb R^n$. For a class of semilinear elliptic equations, the convexity of the level sets was studied by Caffarelli and Spruck \cite{Caffarelli-Spruck1982}. Combining a constant rank theorem for the second fundamental form of the level sets with a deformation argument, Korevaar \cite{Korevaar1990} gave a new proof of Lewis' result. For an approach using the quasiconcave envelope, see~\cite{Bianchini-Longinetti-Salani2009,Cuoghi-Salani2006}.
	
	Once the convexity of the level sets is known, it is natural to estimate their principal curvatures in terms of the boundary data. For planar harmonic functions, the curvature of the convex level curves attains its minimum on the boundary \cite{Longinetti1983,Ortel-Schneider1983,Talenti1983}. In dimension three, Ma, Ye and Ye \cite{Ma-Ye-Ye2011} obtained lower bounds for the principal curvatures of the level sets of harmonic functions and minimal graphs. For $p$-harmonic functions, the Gaussian curvature estimate of Ma, Ou and Zhang \cite{Ma-etal-CPAM2010}, together with a deformation argument, gives another proof of the strict convexity of the level sets. Similar Gaussian curvature estimates for the minimal surface equation and semilinear elliptic equations were obtained by Wang and Zhang \cite{Wang-Zhang2012}.
	
	One can further ask how the curvature varies from one level set to another. For $p$-harmonic potentials in convex rings, Ma and Zhang \cite{Ma-Zhang2013} proved that the minimum of a suitable combination of the Gaussian curvature and the length of the gradient on each level set is concave with respect to the height. In the same setting, Zhang and Zhang \cite{Zhang-Zhang2013} showed that the maximum of the ratio of the gradient length to the smallest principal curvature on each level set is convex with respect to the height.
	
	The convexity of the level sets alone does not imply the power convexity of the solution. In 1971, Makar-Limanov \cite{Makar-Limanov1971} proved the $1/2$-concavity of the torsion function in a bounded convex domain in $\mathbb R^2$ by introducing a superharmonic auxiliary function. This approach was extended to higher dimensions by Ma, Shi and Ye \cite{Ma-Shi-Ye2012}. For the Green function of the Laplace operator, the auxiliary curvature function introduced by Shi \cite{Shi2015} satisfies a minimum principle. Later, Jia, Ma and Shi \cite{Jia-Ma-Shi2023-PA} constructed superharmonic functions to obtain convexity estimates for both the Green function and the first Dirichlet eigenfunction.
	
	In the early 1980s, Korevaar \cite{Korevaar1983b} introduced the concavity maximum principle. Using an improved version of this principle, Kennington \cite{Kennington1985} established the $1/2$-concavity of the torsion function in higher dimensions. In 1997, Alvarez, Lasry and Lions \cite{Alvarez-LL1997} gave an alternative proof by the convex envelope method. Another approach is to use the constant rank theorem for the Hessian of the transformed solution. For semilinear elliptic equations, this approach goes back to Caffarelli and Friedman \cite{Caffarelli-Friedman1985} in dimension two and Korevaar and Lewis \cite{Korevaar-Lewis1987} in higher dimensions. For fully nonlinear elliptic equations, Bian and Guan \cite{Bian-Guan2009} established a general microscopic convexity principle.
	
	One of the earliest applications of the constant rank theorem to Hessian equations is due to Ma and Xu \cite{Ma-Xu2008}, who proved the power convexity of the $2$-Hessian torsion function in $\mathbb R^3$. Using the same method, Liu, Ma and Xu \cite{Liu-Ma-Xu2010} proved the log-concavity of the first eigenfunction and derived a Brunn--Minkowski inequality for the first eigenvalue. See Salani \cite{Salani2012} for new proofs of both convexity results by the convex envelope method. More recently, Li, Ma, Qiu and Salani \cite{Li-Ma-Qiu-Salani2026} extended these results to smooth uniformly convex domains in higher dimensions. Similar questions for the special Lagrangian equation and the complex Monge--Amp\`{e}re equation were studied in \cite{Zhang-Zhou2023,Zhang-Zhou-CMAeig,Zhang-Zhou-CMA,Chen-Hu-Sheng2026}.
	
	Finally, we recall some results on the Brunn--Minkowski inequality for capacity. When $k=1$, \eqref{Equ-BM} reduces to the Brunn--Minkowski inequality of Borell \cite{Borell1983} for the Newtonian capacity. The corresponding inequality for the $p$-capacity and the characterization of the equality case are due to Colesanti and Salani \cite{Colesanti-Salani2003}. See also Colesanti \cite{Colesanti2005} for a discussion of equality in the Brunn--Minkowski inequalities for the first Dirichlet eigenvalue and torsional rigidity.
	
	\begin{remark}
		Recently, Zhang, Zhang and Zhu \cite{Zhang-Zhang-Zhu2026} established the Brunn--Minkowski inequality for the $k$-Hessian capacity of arbitrary nonempty compact convex sets. The regularity and strict convexity results in Theorem \ref{Theorem-ring} were also obtained in their work. To establish uniform ellipticity, they estimate the principal radii of the level sets, while we estimate the smallest positive eigenvalue of $\nabla^2u$. In this paper, we are mainly concerned with the convexity properties of solutions to the homogeneous $k$-Hessian equation and curvature estimates for their level sets.
	\end{remark}
	
	\subsection{Strategy of the proof}\label{Section 1.3}
	
	To prove the regularity of the Green function, we first solve \eqref{Equ-ring} by the method of continuity and then let the inner boundary shrink to the pole. The key is to obtain a positive lower bound for $\lambda_{n-1}$ to ensure the uniform ellipticity of the equation. When $\lambda_{n-1}>0>\lambda_n$, choosing an orthonormal frame such that $\nabla^2u$ is diagonal, we have
	\[\max_{|\xi|=1}\frac{1}{\sigma_n(\nabla^2u)}\sum_{\alpha,\beta}\frac{\partial\sigma_n}{\partial u_{\alpha\beta}}\xi_\alpha\xi_\beta
	=\max_{|\xi|=1}\sum_\alpha\frac{\xi_\alpha^2}{\lambda_\alpha}=\frac{1}{\lambda_{n-1}}.\]
	Motivated by this observation, in Section \ref{Section 3}, we consider the auxiliary function
	\[\phi=\frac{1}{\sigma_n(\nabla^2u)}\sum_{\alpha,\beta}\frac{\partial\sigma_n}{\partial u_{\alpha\beta}}v_\alpha v_\beta,\]
	where $v$ satisfies the linearized equation $Lv=\sum\limits_{\alpha,\beta}F^{\alpha\beta}v_{\alpha\beta}=0$. By the concavity of $\frac{\sigma_k}{\sigma_{k-1}}$ and $\frac{\sigma_{n-k}}{\sigma_{n-k-1}}$, we establish $L\phi\geq0$. Taking $v=\sum\limits_\alpha\xi_\alpha x_\alpha$ yields the minimum principle for $\lambda_{n-1}$. On the other hand, taking $v=u$ and choosing $e_n=\frac{\nabla u}{|\nabla u|}$, we obtain
	\[\phi=\frac{|\nabla u|^2\sigma_{n-1}(\nabla^2u|n)}{\sigma_n(\nabla^2u)}.\]
	Thus the strict convexity of the level sets follows from the maximum principle.
	
	In Section \ref{Section 4}, following Ma, Ou and Zhang \cite{Ma-etal-CPAM2010}, we denote by $(a_{ij})$ the curvature matrix of the level sets and by $(a^{ij})$ its inverse. Since $a^{ll}=\frac{1}{\kappa_l}$ at a point where $a_{ij}=\kappa_i\delta_{ij}$, we consider the auxiliary functions
	\[\frac{a^{ll}}{|\nabla u|}\qquad\mathrm{and}\qquad|\nabla u|a^{ll}.\]
	Estimating the third order terms as in the proof of Lemma \ref{Lemma-quotient} and taking $l=n-1$, we obtain \eqref{Equ-product} and \eqref{Equ-ratio}.
	
	For the Gauss curvature estimate, motivated by the calculation of $L(|\nabla u|a^{ll})$, we establish the minimum principle for
	\[\varphi=-\log\bigg(|\nabla u|^{\frac{k}{n-k}}\sum_l a^{ll}\bigg).\]
	When $2k<n$, we further use the concavity of $\frac{\sigma_{n-k}}{\sigma_{n-k-1}}$, Newton's inequalities and the Codazzi identity to control the terms containing $u_{in}^2$.
	
	In Section \ref{Section 5}, the power convexity of the Green function is obtained by establishing a sharper upper bound for $\phi$, namely,
	\[\phi-\frac{u}{p+1}<0,\qquad p=\frac{k}{n-2k},\quad 2k<n.\]
	
	Finally, in Section \ref{Section 6}, we apply the curvature estimates to the exterior Dirichlet problem and prove the Brunn--Minkowski inequality for the $k$-Hessian capacity by considering the Minkowski addition of sublevel sets at the same height.
	
	\section{Notation and Preliminaries}\label{Section 2}
	
	This section begins with some fundamental properties of the $k$-th elementary symmetric function and the ellipticity of the homogeneous $k$-Hessian equation. We then recall the curvature matrix of the level sets of a smooth function and derive some useful identities. Finally, we recall the divergence formula for the $k$-Hessian operator.
	Throughout this paper, unless otherwise stated, all indices run from $1$ to $n$.
	
	\subsection{Elementary symmetric functions}
	We recall the definition of the $k$-th elementary symmetric function. For $1\leq k\leq n$ and $\lambda=(\lambda_1,\lambda_2,\cdots,\lambda_n)\in\mathbb{R}^n$, define
	\[\sigma_k(\lambda)=\sum_{1\leq i_1<i_2<\cdots<i_k\leq n}\lambda_{i_1}\lambda_{i_2}\cdots\lambda_{i_k}.\]
	We also make the convention that $\sigma_0(\lambda)=1$ and $\sigma_{-1}(\lambda)=\sigma_{n+1}(\lambda)=0$. The definition of $\sigma_k$ for vectors in $\mathbb{R}^n$ can be extended to $n\times n$ symmetric matrices in a natural way by letting $\sigma_k(W)=\sigma_k(\lambda(W))$, where $\lambda(W)=(\lambda_1(W),\lambda_2(W),\cdots,\lambda_n(W))$ are the eigenvalues of the symmetric matrix $W$. We denote by $\sigma_{k-1}(\lambda|i)$ the $(k-1)$-th elementary symmetric function with $\lambda_i=0$ and by $\sigma_{k-2}(\lambda|ij)$ $(i\neq j)$ the $(k-2)$-th elementary symmetric function with $\lambda_i=\lambda_j=0$. For a symmetric matrix $W$, we denote by $\sigma_k(W|\alpha)$ the $k$-th elementary symmetric function of the principal submatrix obtained by deleting the $\alpha$-th row and column of $W$. The notation $\sigma_k(W|\alpha\beta)$ is defined similarly. The following lemma provides the first and second order derivatives of the elementary symmetric functions.
	\begin{lemma}\label{Lemma-sigma_k}
		Suppose that $W=(w_{\alpha\beta})$ is diagonal. For $k=1,2,\cdots,n$, we have
		\[\frac{\partial\sigma_k(W)}{\partial w_{\alpha\beta}}=\begin{cases}
			\sigma_{k-1}(W|\alpha) & \mathrm{if}\ \alpha=\beta,\\
			0 & \mathrm{if}\ \alpha\neq\beta,
		\end{cases}\]
		and
		\[\frac{\partial^2\sigma_k(W)}{\partial w_{\alpha\beta}\partial w_{\gamma\delta}}=\begin{cases}
			\sigma_{k-2}(W|\alpha\gamma) & \mathrm{if}\ \alpha=\beta,\ \gamma=\delta,\ \alpha\neq\gamma,\\
			-\sigma_{k-2}(W|\alpha\gamma) & \mathrm{if}\ \alpha=\delta,\ \beta=\gamma,\ \alpha\neq\gamma,\\
			0 & \mathrm{otherwise}.
		\end{cases}\]
	\end{lemma}
	The following elementary identities will be used in the subsequent calculations,
	\begin{equation}\label{Equality-sigma_k}
		\begin{aligned}
			\sigma_k(\lambda)=&~\lambda_i\sigma_{k-1}(\lambda|i)+\sigma_k(\lambda|i),\\[8pt]
			\sum_{i=1}^n\lambda_i\sigma_{k-1}(\lambda|i)=&~k\sigma_k(\lambda),\\
			\sum_{i=1}^n\sigma_{k-1}(\lambda|i)=&~(n-k+1)\sigma_{k-1}(\lambda).
		\end{aligned}
	\end{equation}
	
	Recall that the G{\aa}rding cone $\Gamma_k$ is defined by
	\[\Gamma_k=\{\lambda\in\mathbb{R}^n\mid\sigma_j(\lambda)>0,\ 1\leq j\leq k\}.\]
	We make the convention that $\Gamma_0=\mathbb{R}^n$. For a symmetric matrix $W$, we write $W\in\Gamma_k$ if $\lambda(W)\in\Gamma_k$. In the following, we shall frequently use Newton's inequalities
	\[\sigma_j^2(\lambda)\geq \frac{(j+1)(n-j+1)}{j(n-j)}\sigma_{j-1}(\lambda)\sigma_{j+1}(\lambda),\quad 1\leq j\leq n-1.\]
	
	\begin{lemma}\label{Lemma-branch}
		Suppose that $1\leq k\leq n-1$, $\sigma_k(\nabla^2u)=0$ and $\lambda_{n-1}>0$. Then $\nabla^2u\in\Gamma_{k-1}$, $\sigma_j(\nabla^2u)<0$ for $k<j\leq n$ and $(F^{\alpha\beta})$ is positive definite.
	\end{lemma}
	\begin{proof}
		Since $\sigma_k(\lambda)=0$, by \eqref{Equality-sigma_k}, we have
		\begin{equation}\label{Equ-negative}
			\lambda_n=-\frac{\sigma_k(\lambda|n)}{\sigma_{k-1}(\lambda|n)}<0.
		\end{equation}
		For $1\leq j\leq n$, it follows from \eqref{Equ-negative} that
		\[\sigma_j(\lambda)=\sigma_{j-1}(\lambda|n)
		\bigg(\frac{\sigma_j(\lambda|n)}{\sigma_{j-1}(\lambda|n)}
		-\frac{\sigma_k(\lambda|n)}{\sigma_{k-1}(\lambda|n)}\bigg).\]
		Since $\lambda_i>0$ for $1\leq i\leq n-1$ and $\sigma_n(\lambda|n)=0$, Newton's inequalities imply that
		\[\sigma_j(\lambda)>0\quad\mathrm{for}\ 1\leq j<k,\]
		and
		\[\sigma_j(\lambda)<0\quad\mathrm{for}\ k<j\leq n.\]
		
		Choose an orthonormal frame such that $u_{\alpha\beta}=\lambda_\alpha\delta_{\alpha\beta}$. Clearly, $F^{nn}=\sigma_{k-1}(\lambda|n)>0$. For $1\leq i\leq n-1$, by \eqref{Equ-negative} and Newton's inequalities again, we obtain
		\begin{align*}
			F^{ii}=&~\sigma_{k-1}(\lambda|in)+\lambda_n\sigma_{k-2}(\lambda|in)\\
			=&~\frac{\sigma_{k-1}^2(\lambda|in)-\sigma_k(\lambda|in)\sigma_{k-2}(\lambda|in)}{\sigma_{k-1}(\lambda|n)}>0.
		\end{align*}
		This completes the proof.
	\end{proof}
	
	\subsection{The curvature matrix of the level sets}\label{Section 2.2}
	In this subsection, the indices $i,j,l,p$ run from $1$ to $n-1$. Let $u$ be a smooth solution of
	\[\sigma_k(\nabla^2u)=0\quad\mathrm{in}\ \Omega\]
	with $|\nabla u|>0$ and strictly convex level sets. For the curvature matrix of the level sets, we follow the notation of Ma, Ou and Zhang \cite{Ma-etal-CPAM2010} with the opposite sign convention. For any fixed point $x_0\in\Omega$, by choosing an orthonormal frame $\{e_1,e_2,\cdots,e_n\}$, we may assume that at $x_0$,
	\begin{equation}\label{Equ-coordinate}
		u_i=0,\quad u_n=|\nabla u|>0,\quad u_{ij}=u_{ii}\delta_{ij},\quad u_{11}\geq u_{22}\geq\cdots\geq u_{n-1,n-1}.
	\end{equation}
	
	In a neighborhood of $x_0$, $u_n>0$. By the implicit function theorem, each level set $\{u=s\}$ near $x_0$ can be locally represented as a graph $x_n=v(x')$, where $x'=(x_1,x_2,\cdots,x_{n-1})$ and
	\[u(x',v(x'))=s.\]
	Differentiating the above equality with respect to $x_i$, we get
	\[u_i+u_nv_i=0.\]
	Hence
	\[v_i=-\frac{u_i}{u_n}\]
	and
	\[W=(1+|\nabla v|^2)^{\frac{1}{2}}=\frac{|\nabla u|}{u_n}.\]
	Differentiating $u_i+u_nv_i=0$ with respect to $x_j$ gives
	\[u_{ij}+u_{in}v_j+u_{jn}v_i+u_{nn}v_iv_j+u_nv_{ij}=0.\]
	It follows that
	\[
	\begin{aligned}
		v_{ij}=&~-\frac{1}{u_n}(u_{ij}+u_{in}v_j+u_{jn}v_i+u_{nn}v_iv_j)\\
		=&~-\frac{1}{u_n^3}(u_n^2u_{ij}+u_{nn}u_iu_j-u_nu_ju_{in}-u_nu_iu_{jn}).
	\end{aligned}
	\]
	Let
	\[h_{ij}=u_n^2u_{ij}+u_{nn}u_iu_j-u_nu_ju_{in}-u_nu_iu_{jn}.\]
	Then
	\[v_{ij}=-\frac{h_{ij}}{u_n^3}.\]
	With respect to the unit normal $\frac{\nabla u}{|\nabla u|}$, the symmetric curvature matrix $(a_{ij})$ of the level set of $u$ is given by
	\begin{equation}\label{Equ-graph}
		|\nabla u|u_n^2a_{ij}=h_{ij}-\frac{\sum_l(u_iu_lh_{jl}+u_ju_lh_{il})}{W(1+W)u_n^2}+\frac{u_iu_j\sum_{l,p}u_lu_ph_{lp}}{W^2(1+W)^2u_n^4}.
	\end{equation}
	At $x_0$, it follows from \eqref{Equ-coordinate} and \eqref{Equ-graph} that
	\begin{equation}\label{Equ-curvature}
		a_{ij}=\frac{u_{ij}}{u_n},\qquad \kappa_i=\frac{u_{ii}}{u_n},\qquad i,j=1,2,\cdots,n-1,
	\end{equation}
	where $\kappa_1\geq\kappa_2\geq\cdots\geq\kappa_{n-1}$ are the principal curvatures of the level set at $x_0$. In particular, $u_{ii}>0$ for $i=1,2,\cdots,n-1$.
	
	Denote
	\[a_{ij,\alpha}=\frac{\partial a_{ij}}{\partial x_\alpha}.\]
	Differentiating \eqref{Equ-graph} at $x_0$, we obtain
	\begin{equation}\label{Equ-Codazzi}
		a_{ij,\alpha}=\frac{u_{ij\alpha}}{u_n}-\frac{u_{ij}u_{n\alpha}+u_{i\alpha}u_{jn}+u_{j\alpha}u_{in}}{u_n^2}.
	\end{equation}
	In particular,
	\[a_{ij,l}=a_{il,j}.\]
	Denote by $(a^{ij})$ the inverse of $a=(a_{ij})$. Differentiating $\sum\limits_p a^{ip}a_{pj}=\delta_{ij}$ once and twice, respectively, at $x_0$ we get
	\[a^{ij}_{,\alpha}=-a^{ii}a^{jj}a_{ij,\alpha}\]
	and
	\begin{equation}\label{Equ-radius}
		a^{ll}_{,\alpha\beta}=(a^{ll})^2\bigg(2\sum_i a^{ii}a_{li,\alpha}a_{li,\beta}-a_{ll,\alpha\beta}\bigg).
	\end{equation}
	
	At $x_0$, we also have
	\begin{equation}\label{Relation-cofactors}
		F^{nn}=\sigma_{k-1}(\nabla^2u|n),\qquad F^{in}=-u_{in}\sigma_{k-2}(\nabla^2u|in).
	\end{equation}
	Indeed, by \eqref{Equ-coordinate} and the definition of $\sigma_k$, we obtain
	\[\sigma_k(\nabla^2u)=\sigma_k(\nabla^2u|n)+u_{nn}\sigma_{k-1}(\nabla^2u|n)-\sum_i u_{in}^2\sigma_{k-2}(\nabla^2u|in).\]
	Differentiating with respect to $u_{nn}$ and $u_{in}=u_{ni}$, respectively, we obtain \eqref{Relation-cofactors}. Similarly, by \eqref{Equality-sigma_k},
	\begin{equation}\label{Equ-normal}
		\begin{aligned}
			\frac{\sigma_n(\nabla^2u)}{\sigma_{n-1}(\nabla^2u|n)}
			=&~u_{nn}-\sum_i\frac{u_{in}^2}{u_{ii}}\\
			=&~-\frac{1}{\sigma_{k-1}(\nabla^2u|n)}\bigg(\sigma_k(\nabla^2u|n)
			+\sum_i\frac{u_{in}^2}{u_{ii}}\sigma_{k-1}(\nabla^2u|in)\bigg)\\
			<&~0.
		\end{aligned}
	\end{equation}
	By \eqref{Equ-coordinate}, at most one eigenvalue of $\nabla^2u$ is less than $u_{n-1,n-1}$. Thus
	\begin{equation}\label{Equ-tanlower}
		\lambda_{n-1}\geq u_{n-1,n-1}=|\nabla u|\kappa_{n-1}>0.
	\end{equation}
	It follows from \eqref{Equ-normal} that $\lambda_n<0$.
	
	\subsection{The $k$-Hessian measure}
	Finally, we recall the divergence formula for the $k$-Hessian operator. Let $u$ be an admissible function in $\Omega$ which is smooth near $\partial\Omega$. Suppose that $u$ is constant on $\partial\Omega$ and $u_\nu>0$, where $\nu$ is the outer unit normal of $\partial\Omega$. Then the $k$-Hessian measure of $u$ satisfies
	\begin{equation}\label{Equ-flux}
		\mu_k[u](\Omega)=\frac{1}{k}\int_{\partial\Omega}u_\nu^k\sigma_{k-1}(\kappa_1,\cdots,\kappa_{n-1})\dd S,
	\end{equation}
	where $\kappa_1,\kappa_2,\cdots,\kappa_{n-1}$ are the principal curvatures of $\partial\Omega$. In fact, for smooth $u$, by the divergence-free property of $(F^{\alpha\beta})$, \eqref{Equality-sigma_k} and integration by parts, we obtain
	\[\begin{aligned}
		k\int_\Omega\sigma_k(\nabla^2u)\dd x
		=&~\int_\Omega\sum_{\alpha,\beta}(F^{\alpha\beta}u_\beta)_\alpha\dd x
		=\int_{\partial\Omega}\sum_{\alpha,\beta}F^{\alpha\beta}u_\beta\nu_\alpha\dd S\\
		=&~\int_{\partial\Omega}u_\nu\sigma_{k-1}(\nabla^2u|n)\dd S
		=\int_{\partial\Omega}u_\nu^k\sigma_{k-1}(\kappa_1,\cdots,\kappa_{n-1})\dd S,
	\end{aligned}\]
	where in the last two equalities we have chosen $e_n=\nu$ and $e_1,\cdots,e_{n-1}$ along the principal directions, so that $u_{ij}=u_\nu\kappa_i\delta_{ij}$ for $1\leq i,j\leq n-1$. In the general case, \eqref{Equ-flux} follows by approximation and the weak continuity of the $k$-Hessian measure \cite{Trudinger-Wang1999}. In particular, for an increasing radial function $u=u(r)$, it follows from \eqref{Equ-flux} that
	\begin{equation}\label{Equ-radialflux}
		\mu_k[u](B_r)=\frac{|\mathbb{S}^{n-1}|}{k}\binom{n-1}{k-1}r^{n-k}(u'(r))^k.
	\end{equation}
	Taking $u=G_k$ in \eqref{Equ-radialflux}, we obtain $\mu_k[G_k](B_r)=1$.
	
	\section{Regularity in convex rings and punctured domains}\label{Section 3}
	
	In this section, we prove Theorems \ref{Theorem-Green} and \ref{Theorem-ring}. We first establish some a priori estimates for the eigenvalues of the Hessian matrix. We then use the method of continuity to solve the Dirichlet problem \eqref{Equ-ring}. Finally, by letting the inner boundary shrink to a point, we obtain the regularity of the Green function and the strict convexity of its level sets.

	\subsection{A differential inequality}
	
	Let $\Omega\subset\mathbb{R}^n$ be a bounded domain and $u\in C^4(\Omega)\cap C^2(\overline{\Omega})$ be a smooth solution of $\sigma_k(\nabla^2u)=0$ with $\lambda_{n-1}>0$ in $\overline{\Omega}$. In the following, we write $\sigma_j$ for $\sigma_j(\nabla^2u)$ and denote
	\[F^{\alpha\beta,\gamma\delta}=\frac{\partial^2\sigma_k}{\partial u_{\alpha\beta}\partial u_{\gamma\delta}},\qquad
	\sigma_n^{\alpha\beta}=\frac{\partial\sigma_n}{\partial u_{\alpha\beta}},\qquad L=\sum_{\alpha,\beta}F^{\alpha\beta}\frac{\partial^2}{\partial x_\alpha\partial x_\beta}.\]
	To estimate the smallest positive eigenvalue of $\nabla^2u$ and the principal curvatures of the level sets of $u$, we first establish the following differential inequality.
	
	\begin{lemma}\label{Lemma-quotient}
		Suppose that $v$ is a smooth solution of $Lv=0$ in $\Omega$. Let
		\[\phi=\frac{1}{\sigma_n}\sum_{\alpha,\beta}\sigma_n^{\alpha\beta}v_\alpha v_\beta.\]
		Then
		\begin{equation}\label{Inequality-quotient}
			\begin{aligned}
				L\phi\geq -\sum_{\alpha,\beta,\gamma,\delta}F^{\alpha\beta,\gamma\delta}v_{\alpha\beta}v_{\gamma\delta}\geq 0.
			\end{aligned}
		\end{equation}
	\end{lemma}
	\begin{proof}
		At any fixed point $x_0\in\Omega$, choose an orthonormal frame such that $u_{\alpha\beta}=\lambda_\alpha\delta_{\alpha\beta}$. By Lemma \ref{Lemma-branch}, $\lambda\in\Gamma_{k-1}$. Since $\sigma_k=0$ and $Lv=0$, by the concavity of $\frac{\sigma_k}{\sigma_{k-1}}$ in $\Gamma_{k-1}$, we obtain
		\begin{equation}\label{Inequality-tangent}
			0\geq\sum_{\alpha,\beta,\gamma,\delta}\frac{\partial^2}{\partial u_{\alpha\beta}\partial u_{\gamma\delta}}\bigg(\frac{\sigma_k}{\sigma_{k-1}}\bigg)v_{\alpha\beta}v_{\gamma\delta}=\frac{1}{\sigma_{k-1}}\sum_{\alpha,\beta,\gamma,\delta}F^{\alpha\beta,\gamma\delta}v_{\alpha\beta}v_{\gamma\delta}.
		\end{equation}
		This proves the second inequality in \eqref{Inequality-quotient}.
		
		We next calculate $L\phi$. At $x_0$,
		\begin{equation}\label{Equ-Lphi}
			\begin{aligned}
				L\phi
				=&~\sum_{\alpha,\beta}v_\alpha v_\beta L\bigg(\frac{\sigma_n^{\alpha\beta}}{\sigma_n}\bigg)+4\sum_{\alpha,\beta,\gamma}F^{\gamma\gamma}\bigg(\frac{\sigma_n^{\alpha\beta}}{\sigma_n}\bigg)_\gamma v_\alpha v_{\beta\gamma}\\
				&~+2\sum_\alpha\frac{v_\alpha}{\lambda_\alpha}Lv_\alpha+2\sum_{\alpha,\gamma}\frac{F^{\gamma\gamma}}{\lambda_\alpha}v_{\alpha\gamma}^2.
			\end{aligned}
		\end{equation}
		Differentiating the identity
		\begin{equation}\label{Equ-row}
			\sum_\delta\frac{\sigma_n^{\alpha\delta}}{\sigma_n}u_{\delta\beta}=\delta_{\alpha\beta}
		\end{equation}
		once and twice with respect to $x_\gamma$, respectively, we obtain at $x_0$,
		\[\bigg(\frac{\sigma_n^{\alpha\beta}}{\sigma_n}\bigg)_\gamma=-\frac{u_{\alpha\beta\gamma}}{\lambda_\alpha\lambda_\beta}\]
		and
		\begin{align*}
			\bigg(\frac{\sigma_n^{\alpha\beta}}{\sigma_n}\bigg)_{\gamma\gamma}
			=&-\frac{u_{\alpha\beta\gamma\gamma}}{\lambda_\alpha\lambda_\beta}-\frac{2}{\lambda_\beta}\sum_\delta\bigg(\frac{\sigma_n^{\alpha\delta}}{\sigma_n}\bigg)_\gamma u_{\delta\beta\gamma}\\
			=&-\frac{u_{\alpha\beta\gamma\gamma}}{\lambda_\alpha\lambda_\beta}+2\sum_\delta\frac{u_{\alpha\delta\gamma}u_{\beta\delta\gamma}}{\lambda_\alpha\lambda_\beta\lambda_\delta}.
		\end{align*}
		Substituting the above equalities into \eqref{Equ-Lphi}, we obtain
		\begin{align*}
			L\phi
			=&~-\sum_{\alpha,\beta}\frac{v_\alpha v_\beta}{\lambda_\alpha\lambda_\beta}Lu_{\alpha\beta}+2\sum_\alpha\frac{v_\alpha}{\lambda_\alpha}Lv_\alpha+2\sum_{\alpha,\beta,\gamma,\delta}\frac{F^{\gamma\gamma}v_\alpha v_\beta}{\lambda_\alpha\lambda_\beta\lambda_\delta}u_{\alpha\delta\gamma}u_{\beta\delta\gamma}\\
			&~-4\sum_{\alpha,\beta,\gamma}\frac{F^{\gamma\gamma}v_\alpha}{\lambda_\alpha\lambda_\beta}
			u_{\alpha\beta\gamma}v_{\beta\gamma}+2\sum_{\alpha,\gamma}\frac{F^{\gamma\gamma}}{\lambda_\alpha}v_{\alpha\gamma}^2\\
			=&~-\sum_{i,j}\frac{v_i v_j}{\lambda_i\lambda_j}Lu_{ij}+2\sum_i\frac{v_i}{\lambda_i}Lv_i+2\sum_{\alpha,\beta}\frac{F^{\alpha\alpha}}{\lambda_\beta}\bigg(v_{\alpha\beta}-\sum_i\frac{v_i}{\lambda_i}u_{\alpha\beta i}\bigg)^2.
		\end{align*}
		
		Differentiating $\sigma_k(\nabla^2u)=0$ with respect to $x_i$ and $x_j$, we have
		\[Lu_{ij}=-\sum_{\alpha,\beta,\gamma,\delta}F^{\alpha\beta,\gamma\delta}u_{\alpha\beta i}u_{\gamma\delta j}.\]
		Similarly, differentiating $Lv=0$ with respect to $x_i$, we get
		\[Lv_i=-\sum_{\alpha,\beta,\gamma,\delta}F^{\alpha\beta,\gamma\delta}v_{\alpha\beta}u_{\gamma\delta i}.\]
		Hence
		\begin{align*}
			L\phi
			=&~\sum_{\alpha,\beta,\gamma,\delta}F^{\alpha\beta,\gamma\delta}\bigg(\sum_i\frac{v_i}{\lambda_i}u_{\alpha\beta i}\bigg)\bigg(\sum_j\frac{v_j}{\lambda_j}u_{\gamma\delta j}\bigg)\\
			&~-2\sum_{\alpha,\beta,\gamma,\delta}F^{\alpha\beta,\gamma\delta}v_{\alpha\beta}\bigg(\sum_i\frac{v_i}{\lambda_i}u_{\gamma\delta i}\bigg)\\
			&+2\sum_{\alpha,\beta}\frac{F^{\alpha\alpha}}{\lambda_\beta}\bigg(v_{\alpha\beta}-\sum_i\frac{v_i}{\lambda_i}u_{\alpha\beta i}\bigg)^2.
		\end{align*}
		For simplicity, we denote
		\[w_{\alpha\beta}=v_{\alpha\beta}-\sum_i\frac{v_i}{\lambda_i}u_{\alpha\beta i}.\]
		Then
		\[L\phi+\sum_{\alpha,\beta,\gamma,\delta}F^{\alpha\beta,\gamma\delta}v_{\alpha\beta}v_{\gamma\delta}=\sum_{\alpha,\beta,\gamma,\delta}F^{\alpha\beta,\gamma\delta}w_{\alpha\beta}w_{\gamma\delta}+2\sum_{\alpha,\beta}\frac{F^{\alpha\alpha}}{\lambda_\beta}w_{\alpha\beta}^2.\]
		Since $Lv=Lu_i=0$,
		\[\sum_\alpha F^{\alpha\alpha}w_{\alpha\alpha}=Lv-\sum_i\frac{v_i}{\lambda_i}Lu_i=0.\]
		On the other hand, for $\alpha\neq\beta$, by \eqref{Equality-sigma_k} and $\sigma_k=0$,
		\[\sigma_k(\lambda|\alpha\beta)=\lambda_\alpha\lambda_\beta\sigma_{k-2}(\lambda|\alpha\beta)-\lambda_\alpha F^{\alpha\alpha}-\lambda_\beta F^{\beta\beta}.\]
		Thus, by Lemma \ref{Lemma-sigma_k}, we obtain
		\begin{equation}\label{Equ-square}
			\begin{aligned}
				&~L\phi+\sum_{\alpha,\beta,\gamma,\delta}F^{\alpha\beta,\gamma\delta}v_{\alpha\beta}v_{\gamma\delta}\\
				=&~\sum_{\alpha\neq\beta}\sigma_{k-2}(\lambda|\alpha\beta)(w_{\alpha\alpha}w_{\beta\beta}-w_{\alpha\beta}^2)+2\sum_{\alpha,\beta}\frac{F^{\alpha\alpha}}{\lambda_\beta}(w_{\alpha\beta}^2-w_{\alpha\alpha}w_{\beta\beta})\\
				=&~\sum_{\alpha\neq\beta}
				\bigg(\sigma_{k-2}(\lambda|\alpha\beta)
				-\frac{F^{\alpha\alpha}}{\lambda_\beta}
				-\frac{F^{\beta\beta}}{\lambda_\alpha}\bigg)
				(w_{\alpha\alpha}w_{\beta\beta}-w_{\alpha\beta}^2)\\
				=&~\sum_{\alpha\neq\beta}
				\frac{\sigma_k(\lambda|\alpha\beta)}{\lambda_\alpha\lambda_\beta}
				(w_{\alpha\alpha}w_{\beta\beta}-w_{\alpha\beta}^2).
			\end{aligned}
		\end{equation}
		
		Let $\mu=(\frac{1}{\lambda_1},\frac{1}{\lambda_2},\cdots,\frac{1}{\lambda_n})$. Since
		\[\sigma_k(\lambda|\alpha\beta)=\frac{\sigma_n}{\lambda_\alpha\lambda_\beta}\sigma_{n-k-2}(\mu|\alpha\beta),\quad \alpha\neq\beta,\]
		it follows from \eqref{Equ-square} that
		\[L\phi+\sum_{\alpha,\beta,\gamma,\delta}F^{\alpha\beta,\gamma\delta}v_{\alpha\beta}v_{\gamma\delta}=\sigma_n\sum_{\alpha\neq\beta}\sigma_{n-k-2}(\mu|\alpha\beta)\bigg(\frac{w_{\alpha\alpha}}{\lambda_\alpha^2}\frac{w_{\beta\beta}}{\lambda_\beta^2}-\bigg(\frac{w_{\alpha\beta}}{\lambda_\alpha\lambda_\beta}\bigg)^2\bigg).\]
		Note that
		\[\sigma_j(\mu)=\frac{\sigma_{n-j}(\lambda)}{\sigma_n(\lambda)}.\]
		It follows from Lemma \ref{Lemma-branch} that $\mu\in\Gamma_{n-k-1}$ and $\sigma_{n-k}(\mu)=0$. Moreover, by \eqref{Equality-sigma_k} and $\sigma_k=0$,
		\[\sum_\alpha\sigma_{n-k-1}(\mu|\alpha)\frac{w_{\alpha\alpha}}{\lambda_\alpha^2}=\frac{1}{\sigma_n}\sum_\alpha
		\frac{\sigma_k(\lambda|\alpha)}{\lambda_\alpha}w_{\alpha\alpha}=-\frac{1}{\sigma_n}\sum_\alpha F^{\alpha\alpha}w_{\alpha\alpha}=0.\]
		Thus, similarly to \eqref{Inequality-tangent}, by the concavity of $\frac{\sigma_{n-k}}{\sigma_{n-k-1}}$ in $\Gamma_{n-k-1}$ and Lemma \ref{Lemma-sigma_k}, at $W=(\mu_\alpha\delta_{\alpha\beta})$, we obtain
		\begin{align*}
			0
			\geq&~\sum_{\alpha,\beta,\gamma,\delta}\frac{\partial^2}{\partial W_{\alpha\beta}\partial W_{\gamma\delta}}
			\bigg(\frac{\sigma_{n-k}}{\sigma_{n-k-1}}\bigg)\frac{w_{\alpha\beta}}{\lambda_\alpha\lambda_\beta}\frac{w_{\gamma\delta}}{\lambda_\gamma\lambda_\delta}\\
			=&~\frac{1}{\sigma_{n-k-1}(\mu)}\sum_{\alpha,\beta,\gamma,\delta}\frac{\partial^2\sigma_{n-k}}{\partial W_{\alpha\beta}\partial W_{\gamma\delta}}\frac{w_{\alpha\beta}}{\lambda_\alpha\lambda_\beta}\frac{w_{\gamma\delta}}{\lambda_\gamma\lambda_\delta}\\
			&~-\frac{2}{\sigma_{n-k-1}^2(\mu)}\bigg(\sum_\alpha\sigma_{n-k-1}(\mu|\alpha)\frac{w_{\alpha\alpha}}{\lambda_\alpha^2}\bigg)\bigg(\sum_\beta\sigma_{n-k-2}(\mu|\beta)\frac{w_{\beta\beta}}{\lambda_\beta^2}\bigg)\\
			=&~\frac{1}{\sigma_{n-k-1}(\mu)\sigma_n}\bigg(L\phi+\sum_{\alpha,\beta,\gamma,\delta}F^{\alpha\beta,\gamma\delta}v_{\alpha\beta}v_{\gamma\delta}\bigg).
		\end{align*}
		Since $\sigma_{n-k-1}(\mu)>0$ and $\sigma_n<0$, we obtain the first inequality in \eqref{Inequality-quotient}. This completes the proof.
	\end{proof}
	
	Let $\xi$ be a constant unit vector. Differentiating $\sigma_k(\nabla^2u)=0$ in the direction $\xi$ yields $Lu_\xi=0$. Differentiating once more, it follows from \eqref{Inequality-tangent} that
	\[Lu_{\xi\xi}=-\sum_{\alpha,\beta,\gamma,\delta}F^{\alpha\beta,\gamma\delta}u_{\alpha\beta\xi}u_{\gamma\delta\xi}\geq 0.\]
	On the other hand, taking $v=\sum\limits_\alpha\xi_\alpha x_\alpha$ in Lemma \ref{Lemma-quotient} yields
	\[L\bigg(\frac{1}{\sigma_n}\sum_{\alpha,\beta}\sigma_n^{\alpha\beta}\xi_\alpha\xi_\beta\bigg)\geq 0.\]
	At any fixed point, choose an orthonormal frame such that $u_{\alpha\beta}=\lambda_\alpha\delta_{\alpha\beta}$. Since $\lambda_{n-1}>0>\lambda_n$, we have
	\[\max_{|\xi|=1}u_{\xi\xi}=\max_{|\xi|=1}\sum_\alpha\lambda_\alpha\xi_\alpha^2=\lambda_1\]
	and
	\[\max_{|\xi|=1}\frac{1}{\sigma_n}\sum_{\alpha,\beta}\sigma_n^{\alpha\beta}\xi_\alpha\xi_\beta=\max_{|\xi|=1}\sum_\alpha\frac{\xi_\alpha^2}{\lambda_\alpha}=\frac{1}{\lambda_{n-1}}.\]
	Applying the maximum principle and then taking the maximum over $|\xi|=1$, we obtain
	\begin{equation}\label{Equ-eigenvalue}
		\max_{\overline{\Omega}}\lambda_1=\max_{\partial\Omega}\lambda_1,\qquad
		\min_{\overline{\Omega}}\lambda_{n-1}=\min_{\partial\Omega}\lambda_{n-1}.
	\end{equation}
	
	Finally, taking $v=u$ in Lemma \ref{Lemma-quotient}, since $Lu=k\sigma_k=0$, we have
	\begin{equation}\label{Equ-level sign}
		L\bigg(\frac{1}{\sigma_n}\sum_{\alpha,\beta}\sigma_n^{\alpha\beta}u_\alpha u_\beta\bigg)\geq 0.
	\end{equation}
	At a regular point, choosing $e_n=\frac{\nabla u}{|\nabla u|}$, we obtain
	\begin{equation}\label{Equ-levelminor}
		\frac{1}{\sigma_n}\sum_{\alpha,\beta}\sigma_n^{\alpha\beta}u_\alpha u_\beta
		=\frac{|\nabla u|^2\sigma_{n-1}(\nabla^2u|n)}{\sigma_n(\nabla^2u)}.
	\end{equation}
	Since $\nabla^2u$ has $n-1$ positive eigenvalues, the matrix $(u_{ij})_{1\leq i,j\leq n-1}$ has at least $n-2$ positive eigenvalues. Hence the level set is strictly convex at this point if and only if the left hand side of \eqref{Equ-levelminor} is negative.
	
	\subsection{The Dirichlet problem in a convex ring}
	
	In this subsection, we prove Theorem \ref{Theorem-ring} by the method of continuity. Following the deformation process of Ma, Ou and Zhang \cite{Ma-etal-CPAM2010}, we deform a concentric annulus into the given convex ring. The key step is to establish a priori estimates for the second derivatives of $u$ and a positive lower bound for $\lambda_{n-1}$. In view of \eqref{Equ-eigenvalue}, it suffices to establish these estimates on the boundary. Finally, we apply \eqref{Equ-level sign} and \eqref{Equ-levelminor} to prove the strict convexity of the level sets of $u$.
	
	\begin{proof}[Proof of Theorem \ref{Theorem-ring}]
		\noindent\textit{Step 1. The method of continuity.} Let $0\in\Omega_1$. We start with the standard ball ring $B_{R_0}(0)\setminus\overline{B}_{R_1}(0)$, where $0<R_1<R_0$, and let
		\[\Omega_{l,s}=(1-s)B_{R_l}(0)+s\Omega_l,\quad 0\leq s\leq 1,\quad l=0,1,\]
		where the sum is the Minkowski vector sum. Then $\Omega_{0,s}\setminus\overline{\Omega}_{1,s}$ is a family of smooth, uniformly convex rings by Schneider \cite{Schneider1993}. Since $\overline{\Omega}_1\subset\Omega_0$, we can choose $d>0$ such that $\Omega_1+B_d\subset\Omega_0$ and $R_1+d<R_0$. Thus
		\begin{align*}
			\Omega_{1,s}+B_d=&~(1-s)B_{R_1+d}+s(\Omega_1+B_d)\\
			\subset&~(1-s)B_{R_0}+s\Omega_0=\Omega_{0,s}.
		\end{align*}
		In particular,
		\[\mathrm{dist}(\partial\Omega_{0,s},\partial\Omega_{1,s})\geq d.\]
		
		For $s\in[0,1]$, consider problem \eqref{Equ-ring} in $\Omega_{0,s}\setminus\overline{\Omega}_{1,s}$. Let
		\[I=\{s\in[0,1]\mid \eqref{Equ-ring}\ \mathrm{admits\ a\ smooth\ solution\ with}\ \lambda_{n-1}>0\ \mathrm{in}\ \overline{\Omega}_{0,s}\setminus\Omega_{1,s}\}.\]
		Clearly $0\in I$, since for $s=0$,
		\[u(x)=-\frac{G_k(x)-G_k(R_0)}{G_k(R_1)-G_k(R_0)},\qquad \lambda_{n-1}=\frac{u'(|x|)}{|x|}>0.\]
		By Lemma \ref{Lemma-branch}, the linearized operator is uniformly elliptic at each such solution. Hence, the openness of $I$ follows from the implicit function theorem.
		
		It remains to prove the closedness of $I$. To this end, it suffices to establish the following a priori estimates,
		\begin{equation}\label{Equ-ringest}
			|\nabla u|+|\nabla^2u|\leq C,\qquad \lambda_{n-1}\geq c>0\quad\mathrm{in}\ \overline{\Omega}_0\setminus\Omega_1.
		\end{equation}
		Here and below we omit the subscript $s$. The constants $c,C$ are independent of $s\in I$.
		
		\noindent\textit{Step 2. $C^1$ estimate.} Since $Lu=k\sigma_k=0$, it follows from the maximum principle that
		\[-1\leq u\leq 0\quad\mathrm{in}\ \overline{\Omega}_0\setminus\Omega_1.\]
		By Ma and Zhang \cite{Ma-Zhang2022}, there exists a smooth strictly $k$-convex subsolution $\underline{u}$ satisfying
		\[\begin{cases}
			\sigma_k(\nabla^2\underline{u})>0&\mathrm{in}\ \Omega_0\setminus\overline{\Omega}_1,\\
			\hspace{1.2cm}\underline{u}=-l&\mathrm{on}\ \partial\Omega_l,\quad l=0,1.
		\end{cases}\]
		Let $v$ be the solution of
		\[\begin{cases}
			\Delta v=0&\mathrm{in}\ \Omega_0\setminus\overline{\Omega}_1,\\
			\hspace{4mm}v=-l&\mathrm{on}\ \partial\Omega_l,\quad l=0,1.
		\end{cases}\]
		Noting that
		\[\sigma_k(\nabla^2\underline{u})>\sigma_k(\nabla^2u)=0\]
		and
		\[\Delta u\geq\Delta v=0,\]
		by the comparison principle we obtain
		\begin{equation}\label{Equ-subsolution}
			\underline{u}\leq u\leq v\quad\mathrm{in}\ \overline{\Omega}_0\setminus\Omega_1.
		\end{equation}
		Let $\nu_l$ be the outer unit normal of $\partial\Omega_l$. Since $\underline{u}=u=v$ on $\partial\Omega_0\cup\partial\Omega_1$, it follows from \eqref{Equ-subsolution}, the construction of $\underline{u}$ and the Hopf lemma that
		\[0<c\leq v_{\nu_0}\leq u_{\nu_0}\leq\underline{u}_{\nu_0}\leq C\quad\mathrm{on}\ \partial\Omega_0\]
		and
		\[0<c\leq\underline{u}_{\nu_1}\leq u_{\nu_1}\leq v_{\nu_1}\leq C\quad\mathrm{on}\ \partial\Omega_1.\]
		Hence
		\begin{equation}\label{Equ-normalbound}
			0<c\leq u_{\nu_l}\leq C\quad\mathrm{on}\ \partial\Omega_l,\quad l=0,1.
		\end{equation}
		Here the constants are independent of $s$ since the domains vary smoothly and the two boundary components are uniformly separated.
		
		For any constant unit vector $\xi$, $Lu_\xi=0$. Applying the maximum principle and using \eqref{Equ-normalbound}, we obtain
		\begin{equation}\label{Equ-gradient}
			\max_{\overline{\Omega}_0\setminus\Omega_1}|\nabla u|=\max_{\partial\Omega_0\cup\partial\Omega_1}|\nabla u|\leq C.
		\end{equation}
		
		\noindent\textit{Step 3. $C^2$ estimate.} We next estimate the second derivatives of $u$. Since $\Delta u\geq 0$,
		\[|\lambda_n|=-\lambda_n\leq\sum_{i=1}^{n-1}\lambda_i\leq(n-1)\lambda_1.\]
		Thus, by \eqref{Equ-eigenvalue}, it suffices to establish an upper bound for $\lambda_1$ and a positive lower bound for $\lambda_{n-1}$ on $\partial\Omega_0\cup\partial\Omega_1$.
		
		For any $x_0\in\partial\Omega_l$, take $x_0$ as the origin, $e_n=\nu_l(x_0)$ and $e_1,\cdots,e_{n-1}$ along the principal directions. In the following boundary estimates, the indices $i,j$ run from $1$ to $n-1$. Near the origin $\partial\Omega_l$ can be written as
		\[x_n=h(x')=-\frac{1}{2}\sum_i\kappa_i^{\partial\Omega_l}(x_0)x_i^2+O(|x'|^3).\]
		Differentiating $u(x',h(x'))=-l$ twice, we have
		\[u_i+u_nh_i=0\]
		and
		\[u_{ij}+u_{in}h_j+u_{jn}h_i+u_{nn}h_ih_j+u_nh_{ij}=0.\]
		Since $h(0)=0$ and $\nabla h(0)=0$, by \eqref{Equ-tanlower}, \eqref{Equ-normalbound} and the uniform convexity of $\Omega_l$, at the origin we have
		\begin{equation}\label{Equ-boundarytangent}
			u_{ij}=u_n\kappa_i^{\partial\Omega_l}\delta_{ij},\qquad c\leq u_{ii}\leq C,\qquad \lambda_{n-1}\geq u_{n-1,n-1}\geq c.
		\end{equation}
		
		We estimate $u_{in}(0)$. Following Ma and Zhang \cite{Ma-Zhang2022}, we consider the tangential operator
		\[T_i=\partial_i+\kappa_i^{\partial\Omega_l}(x_0)(x_n\partial_i-x_i\partial_n).\]
		Since $u_i+u_nh_i=0$ on $\partial\Omega_l$ near the origin, by \eqref{Equ-gradient},
		\[|T_i u|=\big|-u_n\big(h_i+\kappa_i^{\partial\Omega_l}(x_0)x_i\big)+\kappa_i^{\partial\Omega_l}(x_0)x_nu_i\big|\leq C|x'|^2.\]
		Thus,
		\[|T_i u|\leq C|x|^2\quad\mathrm{on}\ \partial\Omega_0\cup\partial\Omega_1.\]
		We consider the auxiliary function
		\[\varphi=A(u-\underline{u})+B|x|^2\pm T_i u,\]
		where $A,B$ are positive constants to be determined. Since $u=\underline{u}$ on $\partial\Omega_0\cup\partial\Omega_1$, taking $B$ sufficiently large, we have
		\[\varphi\geq0\quad\mathrm{on}\ \partial\Omega_0\cup\partial\Omega_1.\]
		
		Next we show that $L\varphi\leq0$ in $\Omega_0\setminus\overline{\Omega}_1$. Since $Lu_\alpha=0$ and the matrices $(F^{\alpha\beta})$ and $\nabla^2u$ can be diagonalized simultaneously, we obtain
		\begin{equation}\label{Equ-rotation}
			\begin{aligned}
				L(T_i u)=&~Lu_i+\kappa_i^{\partial\Omega_l}(x_0)L(x_nu_i-x_iu_n)\\
				=&~2\kappa_i^{\partial\Omega_l}(x_0)\sum_\alpha(F^{n\alpha}u_{i\alpha}-F^{i\alpha}u_{n\alpha})\\
				=&~0.
			\end{aligned}
		\end{equation}
		On the other hand, by the homogeneity of $\frac{\sigma_k}{\sigma_{k-1}}$,
		\[\sum_{\alpha,\beta}\frac{\partial}{\partial u_{\alpha\beta}}\bigg(\frac{\sigma_k}{\sigma_{k-1}}\bigg)u_{\alpha\beta}=\frac{\sigma_k}{\sigma_{k-1}}.\]
		Thus, by the concavity of $\frac{\sigma_k}{\sigma_{k-1}}$ and $\sigma_k(\nabla^2u)=0$, we have
		\begin{align*}
			c\leq\frac{\sigma_k(\nabla^2\underline{u})}{\sigma_{k-1}(\nabla^2\underline{u})}\leq&~\frac{\sigma_k(\nabla^2u)}{\sigma_{k-1}(\nabla^2u)}+\sum_{\alpha,\beta}\frac{\partial}{\partial u_{\alpha\beta}}\bigg(\frac{\sigma_k}{\sigma_{k-1}}\bigg)(\underline{u}_{\alpha\beta}-u_{\alpha\beta})\\
			=&~\sum_{\alpha,\beta}\frac{\partial}{\partial u_{\alpha\beta}}\bigg(\frac{\sigma_k}{\sigma_{k-1}}\bigg)\underline{u}_{\alpha\beta}\\
			=&~\frac{1}{\sigma_{k-1}}\sum_{\alpha,\beta}F^{\alpha\beta}\underline{u}_{\alpha\beta}.
		\end{align*}
		Here the first inequality follows from the construction of $\underline{u}$ in Ma and Zhang \cite{Ma-Zhang2022}. Hence, by \eqref{Equality-sigma_k},
		\[L(u-\underline{u})\leq-c\sigma_{k-1}=-\frac{c}{n-k+1}\sum_\alpha F^{\alpha\alpha}.\]
		Consequently,
		\begin{align*}
			L\varphi=&~AL(u-\underline{u})+2B\sum_\alpha F^{\alpha\alpha}\\
			\leq&~\bigg(2B-\frac{Ac}{n-k+1}\bigg)\sum_\alpha F^{\alpha\alpha}\\
			\leq&~0,
		\end{align*}
		provided that $A$ is sufficiently large. By the maximum principle, $\varphi\geq0$ in $\overline{\Omega}_0\setminus\Omega_1$, i.e.,
		\begin{equation}\label{Equ-barrier}
			|T_i u|\leq A(u-\underline{u})+B|x|^2\quad\mathrm{in}\ \overline{\Omega}_0\setminus\Omega_1.
		\end{equation}
		Since $T_i u(0)=0$ and $u(0)=\underline{u}(0)$, taking the normal derivative at the origin in \eqref{Equ-barrier}, we obtain
		\[|(T_i u)_n(0)|\leq A|u_n(0)-\underline{u}_n(0)|.\]
		Noting that 
		\[(T_i u)_n(0)=u_{in}(0)+\kappa_i^{\partial\Omega_l}(x_0)u_i(0)=u_{in}(0),\] 
		it follows from \eqref{Equ-normalbound} and the construction of $\underline{u}$ that
		\begin{equation}\label{Estimate-mixedboundary}
			|u_{in}(0)|\leq C.
		\end{equation}
		
		Finally, we estimate $u_{nn}(0)$. As in Section \ref{Section 2.2}, the equation $\sigma_k(\nabla^2u)=0$ gives
		\[u_{nn}\sigma_{k-1}(\nabla^2u|n)=\sum_i u_{in}^2\sigma_{k-2}(\nabla^2u|in)-\sigma_k(\nabla^2u|n).\]
		By \eqref{Equ-boundarytangent},
		\[\sigma_{k-1}(\nabla^2u|n)\geq c>0.\]
		This, together with \eqref{Estimate-mixedboundary}, implies that
		\begin{equation}\label{Equ-boundarynormal}
			|u_{nn}|\leq\frac{C(1+\sum_i u_{in}^2)}{\sigma_{k-1}(\nabla^2u|n)}\leq C.
		\end{equation}
		Combining the above boundary estimates with \eqref{Equ-eigenvalue}, we obtain
		\[\max_{\overline{\Omega}_0\setminus\Omega_1}\lambda_1=\max_{\partial\Omega_0\cup\partial\Omega_1}\lambda_1\leq C\]
		and
		\[\min_{\overline{\Omega}_0\setminus\Omega_1}\lambda_{n-1}=\min_{\partial\Omega_0\cup\partial\Omega_1}\lambda_{n-1}\geq c>0.\]
		This completes the proof of \eqref{Equ-ringest}.
		
		\noindent\textit{Step 4. The closedness of $I$.} Suppose that $s_j\in I$ and $s_j\rightarrow s_0$. By Lemma \ref{Lemma-branch} and \eqref{Equ-ringest}, $\nabla^2u$ lies in a compact subset of $\Gamma_{k-1}$. Since $\sigma_k=0$, for any $\xi\in\mathbb{R}^n$,
		\begin{equation}\label{Equ-elliptic}
			c|\xi|^2\leq\sum_{\alpha,\beta}\frac{\partial}{\partial u_{\alpha\beta}}\bigg(\frac{\sigma_k}{\sigma_{k-1}}\bigg)\xi_\alpha\xi_\beta=\frac{1}{\sigma_{k-1}}\sum_{\alpha,\beta}F^{\alpha\beta}\xi_\alpha\xi_\beta\leq C|\xi|^2.
		\end{equation}
		In view of \eqref{Equ-elliptic} and the concavity of $\frac{\sigma_k}{\sigma_{k-1}}$, it follows from the global $C^{2,\gamma}$ estimate of Gilbarg and Trudinger \cite{Gilbarg-Trudinger2001} that
		\[\|u\|_{C^{2,\gamma}(\overline{\Omega}_0\setminus\Omega_1)}\leq C\]
		for some $0<\gamma<1$ independent of $s$. Differentiating the equation and applying the Schauder estimates, we obtain
		\begin{equation}\label{Estimate-higher}
			\|u\|_{C^{m,\gamma}(\overline{\Omega}_0\setminus\Omega_1)}\leq C_m,\quad m\geq 2.
		\end{equation}
		By \eqref{Estimate-higher} and compactness, a subsequence converges smoothly to a solution of \eqref{Equ-ring} in $\Omega_{0,s_0}\setminus\overline{\Omega}_{1,s_0}$. By \eqref{Equ-ringest}, $\lambda_{n-1}\geq c>0$. Hence $s_0\in I$ and $I=[0,1]$. By Lemma \ref{Lemma-branch}, the solution is admissible and therefore coincides with the unique admissible solution of \eqref{Equ-ring}.
		
		\noindent\textit{Step 5. Strict convexity of the level sets.} By \eqref{Equ-levelminor} and \eqref{Equ-boundarytangent},
		\[\frac{1}{\sigma_n}\sum_{\alpha,\beta}\sigma_n^{\alpha\beta}u_\alpha u_\beta=\frac{u_{\nu_l}^{n+1}}{\sigma_n}\prod_{i=1}^{n-1}\kappa_i^{\partial\Omega_l}<0\quad\mathrm{on}\ \partial\Omega_l,\quad l=0,1.\]
		Thus, by \eqref{Equ-level sign} and the maximum principle,
		\[\frac{1}{\sigma_n}\sum_{\alpha,\beta}\sigma_n^{\alpha\beta}u_\alpha u_\beta<0\quad\mathrm{in}\ \Omega_0\setminus\overline{\Omega}_1.\]
		In particular, $|\nabla u|>0$ in $\Omega_0\setminus\overline{\Omega}_1$. It follows from \eqref{Equ-levelminor} that the level sets of $u$ are strictly convex. This completes the proof.
	\end{proof}
	
	\subsection{The Green function}
	
	In this subsection, we prove Theorem \ref{Theorem-Green} by approximation. The first step is to establish the estimates for the first and second derivatives of the approximating solutions and a uniform positive lower bound for the smallest positive eigenvalue of the Hessian matrix. The mass at the origin is then determined by the divergence formula. Finally, we prove the strict convexity of the level sets of the Green function.
	
	\begin{proof}[Proof of Theorem \ref{Theorem-Green}]
		Assume that $a=0$. Choose $r_0,R>0$ such that $B_{2r_0}\Subset\Omega\Subset B_R$. For $0<r<\frac{r_0}{2}$, let $u_r$ be the solution of the homogeneous $k$-Hessian equation in $\Omega\setminus\overline{B}_r$ with
		\[u_r=G_k(r)-G_k(R)\quad\mathrm{on}\ \partial B_r,\qquad u_r=0\quad\mathrm{on}\ \partial\Omega.\]
		Applying Theorem \ref{Theorem-ring} to $\frac{u_r}{G_k(R)-G_k(r)}$, we obtain $u_r\in C^\infty(\overline{\Omega}\setminus B_r)$ and the level sets of $u_r$ are strictly convex. In particular, by Section 2.2,
		\[\lambda_{n-1}(\nabla^2u_r)>0>\lambda_n(\nabla^2u_r)\quad\mathrm{in}\ \overline{\Omega}\setminus B_r.\]
		We first prove that
		\begin{equation}\label{Equ-weighted}
			|x||\nabla u_r|+|x|^2|\nabla^2u_r|\leq C|x|^{2-\frac{n}{k}}\quad\mathrm{in}\ \overline{\Omega}\setminus B_r
		\end{equation}
		and
		\begin{equation}\label{Equ-punctureeig}
			\lambda_{n-1}(\nabla^2u_r)\geq c>0\quad\mathrm{in}\ \overline{\Omega}\setminus B_r,
		\end{equation}
		where $c$ and $C$ are independent of $r$. In the following estimates we write $u=u_r$.
		
		\noindent\textit{Step 1. $C^0$ estimate.} Since $G_k(x)-G_k(R)\leq 0$ on $\partial\Omega$ and $u=G_k(r)-G_k(R)$ on $\partial B_r$, by the comparison principle,
		\[G_k(x)-G_k(R)\leq u(x)\leq 0\quad\mathrm{in}\ \Omega\setminus\overline{B}_r.\]
		Comparing $u$ with the radial solution in $B_{2r_0}\setminus\overline{B}_r$, we further obtain
		\begin{equation}\label{Equ-compare}
			G_k(x)-G_k(R)\leq u(x)\leq\frac{G_k(R)-G_k(r)}{G_k(2r_0)-G_k(r)}\big(G_k(x)-G_k(2r_0)\big)
		\end{equation}
		for $r\leq |x|\leq 2r_0$. Noting that equality holds on both sides of \eqref{Equ-compare} on $\partial B_r$, taking the normal derivatives yields
		\begin{equation}\label{Estimate-normal}
			G_k'(r)\leq|\nabla u|\leq\frac{G_k(R)-G_k(r)}{G_k(2r_0)-G_k(r)}G_k'(r)\quad\mathrm{on}\ \partial B_r.
		\end{equation}
		
		\noindent\textit{Step 2. $C^1$ and $C^2$ estimates.} We use the estimates of Gao, Ma and Zhang \cite{Gao-Ma-Zhang2023} for the approximating equations in $\Omega\setminus\overline{B}_r$. For each sufficiently small $r$, their admissible solutions $v_\varepsilon$ satisfy
		\[\begin{cases}
			\sigma_k(\nabla^2v_\varepsilon)=\varepsilon&\mathrm{in}\ \Omega\setminus\overline{B}_r,\\
			\hspace{12mm}v_\varepsilon=b&\mathrm{on}\ \partial\Omega,\\
			\hspace{12mm}v_\varepsilon=a_r&\mathrm{on}\ \partial B_r,
		\end{cases}\]
		and
		\[|x||\nabla v_\varepsilon|+|x|^2|\nabla^2v_\varepsilon|\leq C|x|^{2-\frac{n}{k}},\]
		where $C$ is independent of $\varepsilon$ and $r$. By the choice of the boundary values in \cite{Gao-Ma-Zhang2023},
		\[b-a_r=\begin{cases}
			r^{2-\frac{n}{k}}+O(1),&2k<n,\\
			-\log r+O(1),&2k=n,\\
			1+O(r^{2-\frac{n}{k}}),&2k>n.
		\end{cases}\]
		Thus by \eqref{Equ-fundamental},
		\[0<c\leq\frac{G_k(R)-G_k(r)}{b-a_r}\leq C.\]
		
		For fixed $r>0$, let
		\[v_0=b+\frac{b-a_r}{G_k(R)-G_k(r)}u.\]
		By the comparison principle,
		\[v_0+\varepsilon^{\frac{1}{k}}(|x|^2-R^2)\leq v_\varepsilon\leq v_0\quad\mathrm{in}\ \Omega\setminus\overline{B}_r.\]
		Hence $v_\varepsilon$ converges uniformly to $v_0$ as $\varepsilon\rightarrow0$. By the weak-$\ast$ convergence in $W^{2,\infty}$ and the smoothness of $v_0$, the above derivative estimates also hold for $v_0$. Consequently,
		\[|x||\nabla u|+|x|^2|\nabla^2u|=\frac{G_k(R)-G_k(r)}{b-a_r}\big(|x||\nabla v_0|+|x|^2|\nabla^2v_0|\big)\leq C|x|^{2-\frac{n}{k}}.\]
		This proves \eqref{Equ-weighted}.
		
		\noindent\textit{Step 3. A positive lower bound for $\lambda_{n-1}$.} By \eqref{Equ-compare},
		\[u\leq G_k(r_0)-G_k(2r_0)<0\quad\mathrm{on}\ \partial B_{r_0}.\]
		Let $v$ be the solution of
		\[\begin{cases}
			\Delta v=0&\mathrm{in}\ \Omega\setminus\overline{B}_{r_0},\\
			\hspace{4mm}v=0&\mathrm{on}\ \partial\Omega,\\
			\hspace{4mm}v=-1&\mathrm{on}\ \partial B_{r_0}.
		\end{cases}\]
		Since $\Delta u\geq0$, by the maximum principle,
		\[u\leq\big(G_k(2r_0)-G_k(r_0)\big)v\quad\mathrm{in}\ \Omega\setminus\overline{B}_{r_0}.\]
		By the Hopf lemma and the gradient estimate above, we have
		\begin{equation}\label{Equ-outergradient}
			0<c\leq\big(G_k(2r_0)-G_k(r_0)\big)v_\nu\leq u_\nu\leq C\quad\mathrm{on}\ \partial\Omega.
		\end{equation}
		It follows from \eqref{Equ-tanlower}, \eqref{Estimate-normal} and \eqref{Equ-outergradient} that
		\[\lambda_{n-1}\geq u_\nu\kappa_{n-1}^{\partial\Omega}\geq c\quad\mathrm{on}\ \partial\Omega\]
		and
		\[\lambda_{n-1}\geq\frac{|\nabla u|}{r}\geq\frac{G_k'(r)}{r}=c_{n,k}r^{-\frac{n}{k}}\quad\mathrm{on}\ \partial B_r.\]
		This, together with \eqref{Equ-eigenvalue}, implies \eqref{Equ-punctureeig}.
		
		\noindent\textit{Step 4. Regularity of the Green function.} Fix $0<\delta<r_0$ and let $r<\frac{\delta}{2}$. By Lemma \ref{Lemma-branch}, \eqref{Equ-weighted} and \eqref{Equ-punctureeig}, $\nabla^2u_r$ lies in a compact subset of $\Gamma_{k-1}$ independent of $r$ in $\overline{\Omega}\setminus B_{\frac{\delta}{2}}$. Thus \eqref{Equ-elliptic} holds with constants independent of $r$. Applying the interior and boundary $C^{2,\gamma}$ estimates of Gilbarg and Trudinger \cite{Gilbarg-Trudinger2001} and the Schauder estimates as in Step 4 of the proof of Theorem \ref{Theorem-ring}, we obtain
		\[\|u_r\|_{C^{m,\gamma}(\overline{\Omega}\setminus B_\delta)}\leq C(m,\delta),\qquad m\geq2.\]
		By compactness, a subsequence of $u_r$ converges to $u$ in $C^\infty_{\mathrm{loc}}(\overline{\Omega}\setminus\{0\})$. Letting $r\rightarrow0$ in \eqref{Equ-compare}, for $0<|x|\leq2r_0$ we obtain
		\[G_k(x)-G_k(R)\leq u(x)\leq G_k(x)-G_k(2r_0),\quad 2k\leq n,\]
		and
		\[G_k(x)\leq u(x)+G_k(R)\leq\frac{G_k(R)}{G_k(2r_0)}G_k(x),\quad 2k>n.\]
		We extend $u$ to $\Omega$ by setting $u(0)=-\infty$ for $2k\leq n$ and $u(0)=-G_k(R)$ for $2k>n$. If $2k\leq n$, no smooth function can touch $u$ from above at $0$. If $2k>n$, for any smooth function $\varphi$ touching $u$ from above at $0$,
		\[\varphi(x)\geq u(x)\geq u(0)=\varphi(0)\]
		in a neighborhood of $0$. Thus $\nabla^2\varphi(0)\geq0$. Hence $u$ is admissible in $\Omega$.
		
		Since $u$ is smooth and $\sigma_k(\nabla^2u)=0$ in $\Omega\setminus\{0\}$, the $k$-Hessian measure of $u$ is supported at the origin. Thus
		\[\mu_k[u]=m\delta_0\]
		for some $m\geq0$. Moreover, by \eqref{Equ-flux}, \eqref{Equ-outergradient} and the uniform convexity of $\Omega$, we have
		\begin{equation}\label{Estimate-mass}
			m=\mu_k[u](\Omega)=\frac{1}{k}\int_{\partial\Omega}u_\nu^k\sigma_{k-1}(\kappa_1^{\partial\Omega},\cdots,\kappa_{n-1}^{\partial\Omega})\dd S>0.
		\end{equation}
		By the homogeneity of the $k$-Hessian operator and the uniqueness results of Trudinger and Wang \cite{Trudinger-Wang1997,Trudinger-Wang2002}, we obtain
		\[G_{\Omega,0}=m^{-\frac{1}{k}}u.\]
		Consequently,
		\[G_{\Omega,0}\in C^\infty(\overline{\Omega}\setminus\{0\}).\]
		
		\noindent\textit{Step 5. Strict convexity of the level sets.} By Theorem \ref{Theorem-ring} and \eqref{Equ-levelminor},
		\[\frac{1}{\sigma_n(\nabla^2u_r)}\sum_{\alpha,\beta}\sigma_n^{\alpha\beta}(\nabla^2u_r)(u_r)_\alpha(u_r)_\beta<0\quad\mathrm{in}\ \overline{\Omega}\setminus B_r.\]
		It follows from \eqref{Equ-punctureeig} and Lemma \ref{Lemma-branch} that
		\[\lambda_{n-1}(\nabla^2u)\geq c>0>\lambda_n(\nabla^2u)\quad\mathrm{in}\ \overline{\Omega}\setminus\{0\}.\]
		Letting $r\rightarrow0$ yields
		\[\frac{1}{\sigma_n}\sum_{\alpha,\beta}\sigma_n^{\alpha\beta}u_\alpha u_\beta\leq0\quad\mathrm{in}\ \overline{\Omega}\setminus\{0\}.\]
		
		On the other hand, \eqref{Equ-outergradient} and the uniform convexity of $\Omega$ imply that
		\[\frac{1}{\sigma_n}\sum_{\alpha,\beta}\sigma_n^{\alpha\beta}u_\alpha u_\beta=\frac{u_\nu^{n+1}}{\sigma_n}\prod_{i=1}^{n-1}\kappa_i^{\partial\Omega}<0\quad\mathrm{on}\ \partial\Omega.\]
		Thus, by \eqref{Equ-level sign} and the strong maximum principle, we obtain
		\[\frac{1}{\sigma_n}\sum_{\alpha,\beta}\sigma_n^{\alpha\beta}u_\alpha u_\beta<0\quad\mathrm{in}\ \Omega\setminus\{0\}.\]
		In particular, $|\nabla u|>0$ in $\Omega\setminus\{0\}$. It follows from \eqref{Equ-levelminor} that the level sets of $u$ are strictly convex. Hence the level sets of $G_{\Omega,0}$ are strictly convex. This completes the proof.
	\end{proof}
	
	\section{Curvature estimates for the level sets}\label{Section 4}
	
	In this section, we prove Theorems \ref{Theorem-curvature}, \ref{Theorem-Gauss} and Corollary \ref{Theorem-levels}. We first estimate the smallest principal curvature and then derive the Gauss curvature estimate.
	
	Throughout this section, the indices $i,j,l,p,q$ run from $1$ to $n-1$ and $\alpha,\beta,\gamma,\delta$ run from $1$ to $n$. At any fixed point $x_0\in\Omega$, choose the coordinates as in \eqref{Equ-coordinate}. By \eqref{Equ-tanlower} and Lemma \ref{Lemma-branch}, $(F^{\alpha\beta})$ is positive definite. By homogeneity, we may assume that $u_n(x_0)=1$. Unless otherwise stated, the calculations below are made at $x_0$.
	
	\subsection{Estimates for the smallest principal curvature}
	
	In this subsection, we prove Theorem \ref{Theorem-curvature}. Following Chang, Ma and Yang \cite{Chang-Ma-Yang2010} and Zhang and Zhang \cite{Zhang-Zhang2013}, we consider the largest principal radius of the level sets of $u$. For $l=n-1$,
	\[a^{ll}(x)\leq\frac{1}{\kappa_{n-1}(x)},\qquad a^{ll}(x_0)=\frac{1}{\kappa_{n-1}(x_0)}.\]
	Thus, to prove \eqref{Equ-product} and \eqref{Equ-ratio}, it suffices to show that at $x_0$,
	\[L\bigg(\frac{a^{ll}}{|\nabla u|}\bigg)\geq0\qquad\mathrm{and}\qquad L(|\nabla u|a^{ll})\geq0.\]
	
	To estimate the terms involving the third derivatives of $u$ in the following calculations, we first derive two inequalities. Let $(\xi_{\alpha\beta})$ be a symmetric matrix satisfying
	\[\sum_{\alpha,\beta}F^{\alpha\beta}\xi_{\alpha\beta}=0.\]
	As in the proof of Lemma \ref{Lemma-quotient}, replacing $w_{\alpha\beta}$ by $\xi_{\alpha\beta}$ in \eqref{Equ-square} and subsequent calculation, we obtain
	\begin{equation}\label{Equ-third}
		\sum_{\alpha,\beta,\gamma,\delta}F^{\alpha\beta,\gamma\delta}\xi_{\alpha\beta}\xi_{\gamma\delta}
		+2\sum_{\alpha,\beta,\gamma,\delta}F^{\alpha\beta}\frac{\sigma_n^{\gamma\delta}}{\sigma_n}
		\xi_{\gamma\alpha}\xi_{\delta\beta}\geq0.
	\end{equation}
	By \eqref{Equ-coordinate} and \eqref{Equ-row},
	\[u_{ii}\sigma_n^{i\gamma}+u_{in}\sigma_n^{n\gamma}
	=\sigma_n\delta_{i\gamma},\qquad 1\leq i\leq n-1.\]
	In particular,
	\[\sigma_n^{in}=-\frac{u_{in}}{u_{ii}}\sigma_n^{nn},\qquad
	\sigma_n^{ij}=\frac{\sigma_n}{u_{ii}}\delta_{ij}
	+\frac{u_{in}u_{jn}}{u_{ii}u_{jj}}\sigma_n^{nn}.\]
	Thus
	\begin{equation}\label{Equ-thirdrow}
		\begin{aligned}
			\sum_{\gamma,\delta}\frac{\sigma_n^{\gamma\delta}}{\sigma_n}\xi_{\gamma\alpha}\xi_{\delta\beta}
			=&~\sum_{i,j}\frac{\sigma_n^{ij}}{\sigma_n}\xi_{i\alpha}\xi_{j\beta}
			+\sum_i\frac{\sigma_n^{in}}{\sigma_n}
			(\xi_{i\alpha}\xi_{n\beta}+\xi_{n\alpha}\xi_{i\beta})
			+\frac{\sigma_n^{nn}}{\sigma_n}\xi_{n\alpha}\xi_{n\beta}\\
			=&~\sum_i\frac{\xi_{i\alpha}\xi_{i\beta}}{u_{ii}}
			+\frac{\sigma_n^{nn}}{\sigma_n}
			\bigg(\xi_{n\alpha}-\sum_i\frac{u_{in}}{u_{ii}}\xi_{i\alpha}\bigg)
			\bigg(\xi_{n\beta}-\sum_i\frac{u_{in}}{u_{ii}}\xi_{i\beta}\bigg).
		\end{aligned}
	\end{equation}
	It follows from \eqref{Equ-third}, \eqref{Equ-thirdrow} and $\sigma_n^{nn}>0>\sigma_n$ that
	\begin{equation}\label{Equ-thirdnonnegative}
		\sum_{\alpha,\beta,\gamma,\delta}F^{\alpha\beta,\gamma\delta}\xi_{\alpha\beta}\xi_{\gamma\delta}
		+2\sum_{i,\alpha,\beta}\frac{F^{\alpha\beta}}{u_{ii}}\xi_{i\alpha}\xi_{i\beta}\geq0.
	\end{equation}
	
	\begin{proof}[Proof of Theorem \ref{Theorem-curvature}]
		We first prove \eqref{Equ-product}. For this purpose, we consider the auxiliary function
		\[\varphi=\frac{a^{ll}}{|\nabla u|}.\]
		Noting that $\big(\frac{a^{ij}}{|\nabla u|}\big)$ is the inverse of $(|\nabla u|a_{ij})$, by \eqref{Equ-radius}, we obtain
		\begin{equation}\label{Equ-firstcalc}
			u_{ll}^2L\varphi=-L(|\nabla u|a_{ll})+2\sum_{i,\alpha,\beta}\frac{F^{\alpha\beta}}{u_{ii}}(|\nabla u|a_{li})_\alpha(|\nabla u|a_{li})_\beta.
		\end{equation}
		
		We first calculate $L(|\nabla u|a_{ll})$. Differentiating $\sigma_k(\nabla^2u)=0$ once and twice with respect to $x_l$, respectively, yields
		\begin{equation}\label{Equ-diffl}
			Lu_l=0,\qquad Lu_{ll}=-\sum_{\alpha,\beta,\gamma,\delta}
			F^{\alpha\beta,\gamma\delta}u_{\alpha\beta l}u_{\gamma\delta l}.
		\end{equation}
		Since $u_i=0$, $u_n=1$ and $h_{ij}=u_{ii}\delta_{ij}$ at $x_0$, differentiating \eqref{Equ-graph} twice implies that
		\[(|\nabla u|a_{ll})_{\alpha\beta}=\bigg(\frac{h_{ll}}{u_n^2}\bigg)_{\alpha\beta}-2u_{ll}u_{l\alpha}u_{l\beta}.\]
		On the other hand,
		\[
		\begin{aligned}
			L\bigg(\frac{h_{ll}}{u_n^2}\bigg)
			=&~L\bigg(u_{ll}-2\frac{u_lu_{ln}}{u_n}+\frac{u_l^2u_{nn}}{u_n^2}\bigg)\\
			=&~Lu_{ll}-4\sum_{\alpha,\beta}F^{\alpha\beta}u_{l\alpha}(u_{ln\beta}-u_{ln}u_{n\beta})
			+2u_{nn}\sum_{\alpha,\beta}F^{\alpha\beta}u_{l\alpha}u_{l\beta}.
		\end{aligned}
		\]
		Consequently,
		\begin{equation}\label{Equ-Lall}
			\begin{aligned}
				L(|\nabla u|a_{ll})
				=&~Lu_{ll}-4\sum_{\alpha,\beta}F^{\alpha\beta}u_{l\alpha}u_{ln\beta}\\
				&~+4u_{ln}\sum_{\alpha,\beta}F^{\alpha\beta}u_{l\alpha}u_{n\beta}
				+2(u_{nn}-u_{ll})\sum_{\alpha,\beta}F^{\alpha\beta}u_{l\alpha}u_{l\beta}.
			\end{aligned}
		\end{equation}
		
		For the second term on the right hand side of \eqref{Equ-firstcalc}, by \eqref{Equ-Codazzi},
		\[(|\nabla u|a_{li})_\alpha=u_{li\alpha}-u_{in}u_{l\alpha}-u_{ln}u_{i\alpha}.\]
		Thus
		\begin{equation}\label{Equ-firstexpand}
			\begin{aligned}
				&~2\sum_{i,\alpha,\beta}\frac{F^{\alpha\beta}}{u_{ii}}
				(|\nabla u|a_{li})_\alpha(|\nabla u|a_{li})_\beta\\
				=&~2\sum_{i,\alpha,\beta}\frac{F^{\alpha\beta}}{u_{ii}}u_{li\alpha}u_{li\beta}
				+2u_{ln}^2\sum_{i,\alpha,\beta}a^{ii}F^{\alpha\beta}u_{i\alpha}u_{i\beta}\\
				&~-4\sum_{\alpha,\beta}F^{\alpha\beta}u_{l\alpha}
				\sum_i\frac{u_{in}}{u_{ii}}u_{li\beta}
				-4u_{ln}\sum_{i,\alpha,\beta}\frac{F^{\alpha\beta}}{u_{ii}}u_{i\alpha}u_{li\beta}\\
				&~+2\bigg(\sum_i\frac{u_{in}^2}{u_{ii}}\bigg)
				\sum_{\alpha,\beta}F^{\alpha\beta}u_{l\alpha}u_{l\beta}
				+4u_{ln}\sum_{\alpha,\beta}F^{\alpha\beta}u_{l\alpha}
				\sum_i\frac{u_{in}}{u_{ii}}u_{i\beta}.
			\end{aligned}
		\end{equation}
		For the second term on the right hand side of \eqref{Equ-firstexpand}, it follows from $Lu=0$ and \eqref{Equ-normal} that
		\begin{equation}\label{Equ-rowsum}
			\begin{aligned}
				\sum_{i,\alpha,\beta}a^{ii}F^{\alpha\beta}u_{i\alpha}u_{i\beta}
				=&~\sum_{i,\alpha}F^{i\alpha}u_{i\alpha}
				+\sum_{i,\alpha}\frac{u_{in}}{u_{ii}}F^{n\alpha}u_{i\alpha}\\
				=&~F^{nn}\bigg(\sum_i\frac{u_{in}^2}{u_{ii}}-u_{nn}\bigg)\\
				=&~\sigma_k(a)+\sum_i\frac{u_{in}^2}{u_{ii}}\sigma_{k-1}(a|i).
			\end{aligned}
		\end{equation}
		Combining the third term on the right hand side of \eqref{Equ-firstexpand} with the term containing $u_{ln\beta}$ in $-L(|\nabla u|a_{ll})$, we get
		\[4\sum_{\alpha,\beta}F^{\alpha\beta}u_{l\alpha}
		\bigg(u_{ln\beta}-\sum_i\frac{u_{in}}{u_{ii}}u_{li\beta}\bigg).\]
		Let
		\[w_\alpha=u_{ln\alpha}-\sum_i\frac{u_{in}}{u_{ii}}u_{li\alpha}.\]
		For the fourth term on the right hand side of \eqref{Equ-firstexpand}, by \eqref{Equ-diffl},
		\[
		\begin{aligned}
			\sum_{i,\alpha,\beta}\frac{F^{\alpha\beta}}{u_{ii}}u_{i\alpha}u_{li\beta}
			=&~\sum_{i,\beta}F^{i\beta}u_{li\beta}
			+\sum_{i,\beta}\frac{u_{in}}{u_{ii}}F^{n\beta}u_{li\beta}\\
			=&~-\sum_\beta F^{n\beta}w_\beta.
		\end{aligned}
		\]
		Moreover, \eqref{Equ-normal} implies that
		\[\sum_i\frac{u_{in}}{u_{ii}}u_{i\alpha}=u_{n\alpha}
		-\frac{\sigma_n}{\sigma_n^{nn}}\delta_{n\alpha}.\]
		Substituting \eqref{Equ-Lall} and \eqref{Equ-firstexpand} into \eqref{Equ-firstcalc} and using \eqref{Equ-rowsum} and the above equalities, we obtain
		\begin{equation}\label{Estimate-firstcalc}
			\begin{aligned}
				u_{ll}^2L\varphi
				=&~-Lu_{ll}+2\sum_{i,\alpha,\beta}\frac{F^{\alpha\beta}}{u_{ii}}u_{li\alpha}u_{li\beta}
				+2u_{ll}\sum_{\alpha,\beta}F^{\alpha\beta}u_{l\alpha}u_{l\beta}\\
				&~+4\sum_{\alpha,\beta}F^{\alpha\beta}(u_{l\alpha}+u_{ln}\delta_{n\alpha})w_\beta\\
				&~-2\frac{\sigma_n}{\sigma_n^{nn}}\sum_{\alpha,\beta}F^{\alpha\beta}
				(u_{l\alpha}+u_{ln}\delta_{n\alpha})(u_{l\beta}+u_{ln}\delta_{n\beta})\\
				\geq&~-Lu_{ll}+2\sum_{i,\alpha,\beta}\frac{F^{\alpha\beta}}{u_{ii}}u_{li\alpha}u_{li\beta}\\
				&~+2\frac{\sigma_n^{nn}}{\sigma_n}\sum_{\alpha,\beta}F^{\alpha\beta}w_\alpha w_\beta
				+2u_{ll}\sum_{\alpha,\beta}F^{\alpha\beta}u_{l\alpha}u_{l\beta},
			\end{aligned}
		\end{equation}
		where the last inequality follows from the Cauchy-Schwarz inequality and $\sigma_n^{nn}>0>\sigma_n$.
		
		Taking $\xi_{\alpha\beta}=u_{\alpha\beta l}$ in \eqref{Equ-third}, by \eqref{Equ-thirdrow} and \eqref{Equ-diffl},
		\[-Lu_{ll}+2\sum_{i,\alpha,\beta}\frac{F^{\alpha\beta}}{u_{ii}}u_{li\alpha}u_{li\beta}
		+2\frac{\sigma_n^{nn}}{\sigma_n}\sum_{\alpha,\beta}F^{\alpha\beta}w_\alpha w_\beta\geq0.\]
		Thus, by \eqref{Estimate-firstcalc}, we obtain
		\begin{equation}\label{Equ-firstcurvature}
			L\bigg(\frac{a^{ll}}{|\nabla u|}\bigg)\geq2a^{ll}\sum_{\alpha,\beta}F^{\alpha\beta}u_{l\alpha}u_{l\beta}>0.
		\end{equation}
		Taking $l=n-1$, we conclude that \eqref{Equ-product} holds in the viscosity sense.
		
		We next prove \eqref{Equ-ratio}. Consider the auxiliary function
		\[\varphi=|\nabla u|a^{ll}.\]
		Taking the first derivative of $\varphi$, we get
		\[\varphi_\alpha=a^{ll}u_{n\alpha}-(a^{ll})^2a_{ll,\alpha}.\]
		By \eqref{Equ-radius},
		\[
		\begin{aligned}
			L\varphi
			=&~La^{ll}+a^{ll}L|\nabla u|
			-2(a^{ll})^2\sum_{\alpha,\beta}F^{\alpha\beta}u_{n\alpha}a_{ll,\beta}\\
			=&~La^{ll}+(a^{ll})^2La_{ll}-(a^{ll})^2L(|\nabla u|a_{ll})
			+2a^{ll}L|\nabla u|.
		\end{aligned}
		\]
		Since $Lu_n=0$,
		\[L|\nabla u|=\sum_{i,\alpha,\beta}F^{\alpha\beta}u_{i\alpha}u_{i\beta}.\]
		Thus, by \eqref{Equ-radius} again, we have
		\begin{equation}\label{Equ-secondcalc}
			L\varphi=-(a^{ll})^2L(|\nabla u|a_{ll})+2(a^{ll})^2\sum_{i,\alpha,\beta}a^{ii}F^{\alpha\beta}a_{li,\alpha}a_{li,\beta}+2a^{ll}\sum_{i,\alpha,\beta}F^{\alpha\beta}u_{i\alpha}u_{i\beta}.
		\end{equation}
		
		We first calculate the first term on the right hand side of \eqref{Equ-secondcalc}. By \eqref{Equ-diffl} and \eqref{Equ-Lall},
		\begin{equation}\label{Equ-Lallfirst}
			\begin{aligned}
				-L(|\nabla u|a_{ll})
				=&~\sum_{\alpha,\beta,\gamma,\delta}F^{\alpha\beta,\gamma\delta}u_{\alpha\beta l}u_{\gamma\delta l}
				+4\sum_{\alpha,\beta}F^{\alpha\beta}u_{l\alpha}u_{ln\beta}\\
				&~-4u_{ln}\sum_{\alpha,\beta}F^{\alpha\beta}u_{l\alpha}u_{n\beta}
				-2(u_{nn}-u_{ll})\sum_{\alpha,\beta}F^{\alpha\beta}u_{l\alpha}u_{l\beta}.
			\end{aligned}
		\end{equation}
		To estimate the terms involving the third derivatives of $u$ in \eqref{Equ-secondcalc}, we shall use \eqref{Equ-thirdnonnegative}. For the second term on the right hand side of \eqref{Equ-secondcalc}, by \eqref{Equ-coordinate} and \eqref{Equ-Codazzi}, we obtain
		\[a_{li,j}=a_{ij,l}=u_{ijl}-u_{ln}u_{ij}-u_{ll}(\delta_{il}u_{jn}+\delta_{jl}u_{in})\]
		and
		\[a_{li,n}=u_{inl}-2u_{ln}u_{in}-u_{ll}u_{nn}\delta_{il}.\]
		Thus
		\[a_{li,\alpha}-u_{ln}u_{ii}\delta_{i\alpha}
		=u_{i\alpha l}-2u_{ln}u_{i\alpha}-u_{ll}(\delta_{il}u_{n\alpha}+\delta_{\alpha l}u_{in}).\]
		Since $Lu_l=Lu=0$ and $F^{\alpha\beta}=F^{\beta\alpha}$, we have
		\[
		\begin{aligned}
			&~\sum_{\alpha,\beta}F^{\alpha\beta}
			\big(u_{\alpha\beta l}-2u_{ln}u_{\alpha\beta}
			-u_{ll}(\delta_{\alpha l}u_{n\beta}+\delta_{\beta l}u_{n\alpha})\big)\\
			=&~Lu_l-2u_{ln}Lu-2u_{ll}\sum_\alpha F^{l\alpha}u_{n\alpha}\\
			=&~-2u_{ll}\sum_\alpha F^{n\alpha}u_{l\alpha}\\
			=&~-u_{ll}\sum_{\alpha,\beta}F^{\alpha\beta}
			(\delta_{\alpha n}u_{l\beta}+\delta_{\beta n}u_{l\alpha}).
		\end{aligned}
		\]
		Thus
		\[\sum_{\alpha,\beta}F^{\alpha\beta}\xi_{\alpha\beta}=0,\]
		where
		\begin{equation}\label{Equ-wl}
			\xi_{\alpha\beta}=u_{\alpha\beta l}-2u_{ln}u_{\alpha\beta}+u_{ll}(\delta_{\alpha n}u_{l\beta}+\delta_{\beta n}u_{l\alpha}-\delta_{\alpha l}u_{n\beta}-\delta_{\beta l}u_{n\alpha}).
		\end{equation}
		In particular,
		\[\xi_{ij}=a_{li,j}-u_{ln}u_{ii}\delta_{ij},\qquad \xi_{in}=a_{li,n}+u_{ll}^2\delta_{il}.\]
		
		We now express the first term on the right hand side of \eqref{Equ-Lallfirst} in terms of $\xi_{\alpha\beta}$. Since $F^{\alpha\beta,\gamma\delta}=F^{\gamma\delta,\alpha\beta}$,
		\begin{equation}\label{Equ-xidiff}
			\sum_{\alpha,\beta,\gamma,\delta}F^{\alpha\beta,\gamma\delta}(u_{\alpha\beta l}u_{\gamma\delta l}-\xi_{\alpha\beta}\xi_{\gamma\delta})=\sum_{\alpha,\beta}(u_{\alpha\beta l}+\xi_{\alpha\beta})\sum_{\gamma,\delta}F^{\alpha\beta,\gamma\delta}(u_{\gamma\delta l}-\xi_{\gamma\delta}).
		\end{equation}
		By \eqref{Equ-wl} and the homogeneity of $F^{\alpha\beta}$,
		\begin{equation}\label{Equ-xihomogeneity}
			\begin{aligned}
				&~\sum_{\gamma,\delta}F^{\alpha\beta,\gamma\delta}(u_{\gamma\delta l}-\xi_{\gamma\delta})\\
				=&~2(k-1)u_{ln}F^{\alpha\beta}+u_{ll}\sum_\gamma\big[(F^{\alpha\beta,l\gamma}+F^{\alpha\beta,\gamma l})u_{n\gamma}-(F^{\alpha\beta,n\gamma}+F^{\alpha\beta,\gamma n})u_{l\gamma}\big].
			\end{aligned}
		\end{equation}
		To calculate the last term on the right hand side of \eqref{Equ-xihomogeneity}, differentiating
		\[\sum_\gamma F^{l\gamma}u_{n\gamma}=\sum_\gamma F^{n\gamma}u_{l\gamma}\]
		with respect to $u_{\alpha\beta}$ and symmetrizing in $\alpha,\beta$, we obtain
		\begin{equation}\label{Equ-xiidentity}
			\begin{aligned}
				&~\sum_\gamma\big[(F^{\alpha\beta,l\gamma}+F^{\alpha\beta,\gamma l})u_{n\gamma}
				-(F^{\alpha\beta,n\gamma}+F^{\alpha\beta,\gamma n})u_{l\gamma}\big]\\
				=&~\delta_{\alpha l}F^{n\beta}+\delta_{\beta l}F^{n\alpha}
				-\delta_{\alpha n}F^{l\beta}-\delta_{\beta n}F^{l\alpha}.
			\end{aligned}
		\end{equation}
		Noting that
		\[\sum_{\alpha,\beta}F^{\alpha\beta}(u_{\alpha\beta l}+\xi_{\alpha\beta})=0,\]
		it follows from \eqref{Equ-xidiff}, \eqref{Equ-xihomogeneity} and \eqref{Equ-xiidentity} that
		\begin{equation}\label{Equ-xidifference}
			\begin{aligned}
				&~\sum_{\alpha,\beta,\gamma,\delta}F^{\alpha\beta,\gamma\delta}
				(u_{\alpha\beta l}u_{\gamma\delta l}-\xi_{\alpha\beta}\xi_{\gamma\delta})\\
				=&~2u_{ll}\sum_\alpha F^{n\alpha}(u_{ll\alpha}+\xi_{l\alpha})
				-2u_{ll}\sum_\alpha F^{l\alpha}(u_{ln\alpha}+\xi_{n\alpha}).
			\end{aligned}
		\end{equation}
		For the second term on the right hand side of \eqref{Equ-Lallfirst}, by \eqref{Equ-coordinate},
		\[\sum_{\alpha,\beta}F^{\alpha\beta}u_{l\alpha}u_{ln\beta}
		=\sum_\alpha(u_{ll}F^{l\alpha}+u_{ln}F^{n\alpha})u_{ln\alpha}.\]
		Substituting the above equality and \eqref{Equ-xidifference} into \eqref{Equ-Lallfirst}, we obtain
		\begin{equation}\label{Equ-xifirst}
			\begin{aligned}
				-L(|\nabla u|a_{ll})
				=&~\sum_{\alpha,\beta,\gamma,\delta}F^{\alpha\beta,\gamma\delta}\xi_{\alpha\beta}\xi_{\gamma\delta}\\
				&~+2u_{ll}\sum_\alpha F^{l\alpha}(u_{ln\alpha}-\xi_{n\alpha})
				+2u_{ll}\sum_\alpha F^{n\alpha}(u_{ll\alpha}+\xi_{l\alpha})\\
				&~+4u_{ln}\sum_\alpha F^{n\alpha}u_{ln\alpha}
				-4u_{ln}\sum_{\alpha,\beta}F^{\alpha\beta}u_{l\alpha}u_{n\beta}\\
				&~-2(u_{nn}-u_{ll})\sum_{\alpha,\beta}F^{\alpha\beta}u_{l\alpha}u_{l\beta}.
			\end{aligned}
		\end{equation}
		
		We next calculate the second term on the right hand side of \eqref{Equ-secondcalc}. By \eqref{Equ-wl} and \eqref{Equ-Codazzi},
		\[a_{li,\alpha}=\xi_{i\alpha}+u_{ln}u_{ii}\delta_{i\alpha}-u_{ll}^2\delta_{il}\delta_{n\alpha}.\]
		Consequently,
		\begin{equation}\label{Equ-xisecond}
			\begin{aligned}
				2\sum_{i,\alpha,\beta}a^{ii}F^{\alpha\beta}a_{li,\alpha}a_{li,\beta}
				=&~2\sum_{i,\alpha,\beta}a^{ii}F^{\alpha\beta}\xi_{i\alpha}\xi_{i\beta}+4u_{ln}\sum_{i,\alpha}F^{i\alpha}\xi_{i\alpha}-4u_{ll}\sum_\alpha F^{n\alpha}\xi_{l\alpha}\\
				&~+2u_{ln}^2\sum_i F^{ii}u_{ii}-4u_{ll}^2u_{ln}F^{ln}+2u_{ll}^3F^{nn}\\
				=&~2\sum_{i,\alpha,\beta}a^{ii}F^{\alpha\beta}\xi_{i\alpha}\xi_{i\beta}-4u_{ln}\sum_\alpha F^{n\alpha}\xi_{n\alpha}-4u_{ll}\sum_\alpha F^{n\alpha}\xi_{l\alpha}\\
				&~+2u_{ln}^2\sum_i F^{ii}u_{ii}-4u_{ll}^2u_{ln}F^{ln}+2u_{ll}^3F^{nn},
			\end{aligned}
		\end{equation}
		where the last equality follows from
		\[\sum_{i,\alpha}F^{i\alpha}\xi_{i\alpha}=-\sum_\alpha F^{n\alpha}\xi_{n\alpha}.\]
		
		Adding \eqref{Equ-xifirst} and \eqref{Equ-xisecond}, we obtain
		\begin{equation}\label{Equ-xisum}
			\begin{aligned}
				&~-L(|\nabla u|a_{ll})+2\sum_{i,\alpha,\beta}a^{ii}F^{\alpha\beta}a_{li,\alpha}a_{li,\beta}\\
				=&~\sum_{\alpha,\beta,\gamma,\delta}F^{\alpha\beta,\gamma\delta}
				\xi_{\alpha\beta}\xi_{\gamma\delta}
				+2\sum_{i,\alpha,\beta}a^{ii}F^{\alpha\beta}\xi_{i\alpha}\xi_{i\beta}\\
				&~+2u_{ll}\sum_\alpha\big[F^{l\alpha}(u_{ln\alpha}-\xi_{n\alpha})
				+F^{n\alpha}(u_{ll\alpha}-\xi_{l\alpha})\big]\\
				&~+4u_{ln}\sum_\alpha F^{n\alpha}(u_{ln\alpha}-\xi_{n\alpha})\\
				&~+2u_{ln}^2\sum_i F^{ii}u_{ii}-4u_{ll}^2u_{ln}F^{ln}+2u_{ll}^3F^{nn}\\
				&~-4u_{ln}\sum_{\alpha,\beta}F^{\alpha\beta}u_{l\alpha}u_{n\beta}
				-2(u_{nn}-u_{ll})\sum_{\alpha,\beta}F^{\alpha\beta}u_{l\alpha}u_{l\beta}.
			\end{aligned}
		\end{equation}
		We now simplify the right hand side of \eqref{Equ-xisum} using the following two identities obtained from \eqref{Equ-wl},
		\[u_{ln\alpha}-\xi_{n\alpha}=2u_{ln}u_{n\alpha}-u_{ll}(u_{l\alpha}+u_{ln}\delta_{n\alpha}-u_{nn}\delta_{l\alpha})\]
		and
		\[u_{ll\alpha}-\xi_{l\alpha}=2u_{ln}u_{l\alpha}-u_{ll}(u_{ll}\delta_{n\alpha}-u_{n\alpha}-u_{ln}\delta_{l\alpha}).\]
		Noting that $Lu=0$ implies
		\[\sum_i F^{ii}u_{ii}=u_{nn}F^{nn}-2\sum_\alpha F^{n\alpha}u_{n\alpha},\]
		and
		\[\sum_\alpha F^{l\alpha}u_{n\alpha}
		=\sum_\alpha F^{n\alpha}u_{l\alpha}
		=u_{ll}F^{ln}+u_{ln}F^{nn},\]
		we obtain
		\[\begin{aligned}
			&~2u_{ll}\sum_\alpha\big[F^{l\alpha}(u_{ln\alpha}-\xi_{n\alpha})+F^{n\alpha}(u_{ll\alpha}-\xi_{l\alpha})\big]\\
			&~+4u_{ln}\sum_\alpha F^{n\alpha}(u_{ln\alpha}-\xi_{n\alpha})+2u_{ln}^2\sum_i F^{ii}u_{ii}-4u_{ll}^2u_{ln}F^{ln}+2u_{ll}^3F^{nn}\\
			=&~-2u_{ll}^2\sum_\alpha F^{l\alpha}u_{l\alpha}+2(u_{ll}^2+2u_{ln}^2)\sum_\alpha F^{n\alpha}u_{n\alpha}\\
			&~+2u_{nn}(u_{ll}^2F^{ll}+2u_{ll}u_{ln}F^{ln}+u_{ln}^2F^{nn})\\
			=&~-2u_{ll}^2\sum_\alpha F^{l\alpha}u_{l\alpha}+2(u_{ll}^2+2u_{ln}^2)\sum_\alpha F^{n\alpha}u_{n\alpha}+2u_{nn}\sum_{\alpha,\beta}F^{\alpha\beta}u_{l\alpha}u_{l\beta}.
		\end{aligned}\]
		Substituting the above equality into \eqref{Equ-xisum} yields
		\begin{equation}\label{Equ-xicombined}
			\begin{aligned}
				&~-L(|\nabla u|a_{ll})+2\sum_{i,\alpha,\beta}a^{ii}F^{\alpha\beta}
				a_{li,\alpha}a_{li,\beta}\\
				=&~\sum_{\alpha,\beta,\gamma,\delta}F^{\alpha\beta,\gamma\delta}\xi_{\alpha\beta}\xi_{\gamma\delta}+2\sum_{i,\alpha,\beta}a^{ii}F^{\alpha\beta}\xi_{i\alpha}\xi_{i\beta}-2u_{ll}^2\sum_\alpha F^{l\alpha}u_{l\alpha}\\
				&~+2(u_{ll}^2+2u_{ln}^2)\sum_\alpha F^{n\alpha}u_{n\alpha}-4u_{ln}\sum_{\alpha,\beta}F^{\alpha\beta}u_{l\alpha}u_{n\beta}
				+2u_{ll}\sum_{\alpha,\beta}F^{\alpha\beta}u_{l\alpha}u_{l\beta}\\
				=&~\sum_{\alpha,\beta,\gamma,\delta}F^{\alpha\beta,\gamma\delta}
				\xi_{\alpha\beta}\xi_{\gamma\delta}
				+2\sum_{i,\alpha,\beta}a^{ii}F^{\alpha\beta}\xi_{i\alpha}\xi_{i\beta}-2u_{ll}u_{ln}\sum_\alpha F^{n\alpha}u_{l\alpha}\\
				&~+2u_{ll}^2\sum_\alpha F^{n\alpha}u_{n\alpha},
			\end{aligned}
		\end{equation}
		where in the last equality we have used
		\[\sum_{\alpha,\beta}F^{\alpha\beta}u_{l\alpha}u_{n\beta}
		=u_{ll}\sum_\alpha F^{n\alpha}u_{l\alpha}
		+u_{ln}\sum_\alpha F^{n\alpha}u_{n\alpha}\]
		and
		\[\sum_{\alpha,\beta}F^{\alpha\beta}u_{l\alpha}u_{l\beta}
		=u_{ll}\sum_\alpha F^{l\alpha}u_{l\alpha}
		+u_{ln}\sum_\alpha F^{n\alpha}u_{l\alpha}.\]
		
		For the last two terms on the right hand side of \eqref{Equ-xicombined}, we deduce from \eqref{Equality-sigma_k}, \eqref{Relation-cofactors} and $\sigma_k(\nabla^2u)=0$ that
		\begin{equation}\label{Equ-tangentrow}
			\sum_\alpha F^{n\alpha}u_{i\alpha}=F^{ni}u_{ii}+F^{nn}u_{in}=u_{in}\sigma_{k-1}(a|i)
		\end{equation}
		and
		\begin{equation}\label{Equ-normalrow}
			\sum_\alpha F^{n\alpha}u_{n\alpha}=u_{nn}\sigma_{k-1}(a)-\sum_i u_{in}^2\sigma_{k-2}(a|i)=-\sigma_k(a).
		\end{equation}
		Substituting \eqref{Equ-xicombined} into \eqref{Equ-secondcalc} and using \eqref{Equ-tangentrow} and \eqref{Equ-normalrow}, we obtain
		\begin{equation}\label{Equ-radiuscalc}
			\begin{aligned}
				L\varphi
				=&~(a^{ll})^2\bigg(\sum_{\alpha,\beta,\gamma,\delta}F^{\alpha\beta,\gamma\delta}\xi_{\alpha\beta}\xi_{\gamma\delta}
				+2\sum_{i,\alpha,\beta}a^{ii}F^{\alpha\beta}\xi_{i\alpha}\xi_{i\beta}\bigg)\\
				&~+2a^{ll}\sum_{i,\alpha,\beta}F^{\alpha\beta}u_{i\alpha}u_{i\beta}
				-2\sigma_k(a)-2\frac{u_{ln}^2}{u_{ll}}\sigma_{k-1}(a|l).
			\end{aligned}
		\end{equation}
		
		The first term on the right hand side of \eqref{Equ-radiuscalc} is nonnegative by \eqref{Equ-thirdnonnegative}. For the remaining terms, taking $l=n-1$, we have $a^{ll}\geq a^{ii}$ for $1\leq i\leq n-1$. It follows from \eqref{Equ-rowsum} that
		\[\begin{aligned}
			L(|\nabla u|a^{ll})
			\geq&~2a^{ll}\sum_{i,\alpha,\beta}F^{\alpha\beta}u_{i\alpha}u_{i\beta}-2\sigma_k(a)-2\frac{u_{ln}^2}{u_{ll}}\sigma_{k-1}(a|l)\\
			=&~2\sum_{i,\alpha,\beta}(a^{ll}-a^{ii})F^{\alpha\beta}u_{i\alpha}u_{i\beta}+2\sum_{i\neq l}\frac{u_{in}^2}{u_{ii}}\sigma_{k-1}(a|i)\\
			\geq&~0.
		\end{aligned}\]
		This proves \eqref{Equ-ratio} in the viscosity sense. The maximum principle implies \eqref{Equ-ringcurv} and \eqref{Equ-ringcurv-ratio}. This completes the proof.
	\end{proof}
	
	\subsection{The Gauss curvature estimate}
	
	In this subsection, we prove Theorem \ref{Theorem-Gauss}. Motivated by Ma, Ou and Zhang \cite{Ma-etal-CPAM2010} and the calculation of $L(|\nabla u|a^{ll})$ in the previous subsection, we consider
	\[\frac{K}{\sigma_{n-2}(a)}=\bigg(\sum_l a^{ll}\bigg)^{-1}.\]
	We first estimate the sum of the principal radii of the level sets and then derive the Gauss curvature estimate by the arithmetic-geometric mean inequality.
	
	\begin{proof}[Proof of Theorem \ref{Theorem-Gauss}]
		Let
		\begin{equation}\label{Equ-Gauss}
			\varphi=\log\frac{K}{\sigma_{n-2}(a)}-\frac{k}{2(n-k)}\log|\nabla u|^2.
		\end{equation}
		For $u=G_k$, $\varphi$ is constant by \eqref{Equ-fundamental}. We shall prove that
		\begin{equation}\label{Equ-Gaussminimum}
			L\varphi\leq0\quad\mathrm{mod}\ \nabla\varphi,
		\end{equation}
		where the coefficients of the terms containing $\nabla\varphi$ are locally bounded.
		
		Writing
		\[\varphi=-\log\bigg(|\nabla u|\sum_l a^{ll}\bigg)+\frac{n-2k}{n-k}\log|\nabla u|,\]
		and differentiating with respect to $x_\alpha$, we obtain
		\begin{equation}\label{Equ-Gaussfirst}
			\sum_l(|\nabla u|a^{ll})_\alpha=\bigg(\sum_l a^{ll}\bigg)\bigg(\frac{n-2k}{n-k}u_{n\alpha}-\varphi_\alpha\bigg).
		\end{equation}
		Differentiating $\varphi$ once more yields
		\begin{equation}\label{Equ-Gausssecond}
			\begin{aligned}
				L\varphi
				=&~-\frac{\sum_l L(|\nabla u|a^{ll})}{\sum_l a^{ll}}+\frac{\sum_{\alpha,\beta}F^{\alpha\beta}\big(\sum_i|\nabla u|a^{ii}\big)_\alpha\big(\sum_j|\nabla u|a^{jj}\big)_\beta}{\big(\sum_l a^{ll}\big)^2}\\
				&~+\frac{n-2k}{n-k}L\log|\nabla u|.
			\end{aligned}
		\end{equation}
		Since $Lu_n=0$ and $(|\nabla u|)_{\alpha\beta}=u_{n\alpha\beta}+\sum\limits_i u_{i\alpha}u_{i\beta}$, we obtain
		\begin{equation}\label{Equ-loggradient}
			L\log|\nabla u|=\sum_{i,\alpha,\beta}F^{\alpha\beta}u_{i\alpha}u_{i\beta}-\sum_{\alpha,\beta}F^{\alpha\beta}u_{n\alpha}u_{n\beta}:=\mathrm{I}-\mathrm{II}.
		\end{equation}
		Substituting \eqref{Equ-Gaussfirst} and \eqref{Equ-loggradient} into \eqref{Equ-Gausssecond}, we get
		\[\begin{aligned}
			L\varphi
			=&~-\frac{\sum_l L(|\nabla u|a^{ll})}{\sum_l a^{ll}}+\frac{n-2k}{n-k}(\mathrm{I}-\mathrm{II})\\
			&~+\sum_{\alpha,\beta}F^{\alpha\beta}\bigg(\frac{n-2k}{n-k}u_{n\alpha}-\varphi_\alpha\bigg)\bigg(\frac{n-2k}{n-k}u_{n\beta}-\varphi_\beta\bigg).
		\end{aligned}\]
		Consequently, modulo $\nabla\varphi$,
		\begin{equation}\label{Equ-Gausscalc}
			\bigg(\sum_l a^{ll}\bigg)L\varphi=-\sum_l L(|\nabla u|a^{ll})+\frac{n-2k}{n-k}\bigg(\sum_l a^{ll}\bigg)\bigg(\mathrm{I}-\frac{k}{n-k}\mathrm{II}\bigg).
		\end{equation}
		
		For the first term on the right hand side of \eqref{Equ-Gausscalc}, summing \eqref{Equ-radiuscalc} over $l$ and using \eqref{Equ-thirdnonnegative}, we obtain
		\[\sum_l L(|\nabla u|a^{ll})\geq2\bigg(\sum_l a^{ll}\bigg)\mathrm{I}-2(n-1)\sigma_k(a)-2\sum_i\frac{u_{in}^2}{u_{ii}}\sigma_{k-1}(a|i).\]
		We now express the last term in terms of the principal radii. Let $b=(b_{ij})=(|\nabla u|a^{ij})$. At $x_0$, $b_{ij}=a^{ii}\delta_{ij}=\frac{1}{u_{ii}}\delta_{ij}$. Since
		\[\sigma_{n-k}(b)=\frac{\sigma_{k-1}(a)}{\sigma_{n-1}(a)},\qquad \sigma_{n-k-1}(b|i)=\frac{u_{ii}\sigma_{k-1}(a|i)}{\sigma_{n-1}(a)},\]
		it follows from \eqref{Relation-cofactors} that
		\[\sum_i\frac{u_{in}^2}{u_{ii}}\sigma_{k-1}(a|i)=F^{nn}\sum_i\frac{\sigma_{n-k-1}(b|i)}{\sigma_{n-k}(b)}\frac{u_{in}^2}{u_{ii}^2}.\]
		Denote
		\[H^{ij}=\frac{\partial\log\sigma_{n-k}(b)}{\partial b_{ij}}.\]
		By Lemma \ref{Lemma-sigma_k}, we have $H^{ij}=H^{ii}\delta_{ij}$ and
		\begin{equation}\label{Equ-Hii}
			H^{ii}=\frac{\sigma_{n-k-1}(b|i)}{\sigma_{n-k}(b)}=\frac{u_{ii}\sigma_{k-1}(a|i)}{F^{nn}}.
		\end{equation}
		Consequently,
		\begin{equation}\label{Estimate-sumradius}
			\sum_l L(|\nabla u|a^{ll})\geq2\bigg(\sum_l a^{ll}\bigg)\mathrm{I}-2(n-1)\sigma_k(a)-2F^{nn}\sum_i H^{ii}\frac{u_{in}^2}{u_{ii}^2}.
		\end{equation}
		
		We next estimate $\mathrm{I}-\frac{k}{n-k}\mathrm{II}$ on the right hand side of \eqref{Equ-Gausscalc}. Since $\sum\limits_\alpha F^{i\alpha}u_{n\alpha}=\sum\limits_\alpha F^{n\alpha}u_{i\alpha}$, it follows from \eqref{Equ-tangentrow} and \eqref{Equ-normalrow} that
		\begin{equation}\label{Equ-II}
			\begin{aligned}
				\mathrm{II}
				=&~u_{nn}\sum_\alpha F^{n\alpha}u_{n\alpha}
				+\sum_i u_{in}\sum_\alpha F^{n\alpha}u_{i\alpha}\\
				=&~-u_{nn}\sigma_k(a)+\sum_i u_{in}^2\sigma_{k-1}(a|i).
			\end{aligned}
		\end{equation}
		As in Section \ref{Section 2.2},
		\[\sigma_{k+1}(\nabla^2u)=\sigma_{k+1}(a)+u_{nn}\sigma_k(a)-\sum_i u_{in}^2\sigma_{k-1}(a|i).\]
		Hence
		\[\mathrm{II}=\sigma_{k+1}(a)-\sigma_{k+1}(\nabla^2u).\]
		On the other hand, by \eqref{Equality-sigma_k} and $\sigma_k(\nabla^2u)=0$,
		\[
		\begin{aligned}
			\mathrm{I}+\mathrm{II}
			=&~\sum_{\alpha,\beta,\gamma}F^{\alpha\beta}u_{\gamma\alpha}u_{\gamma\beta}
			=\sum_\alpha\lambda_\alpha^2\sigma_{k-1}(\lambda|\alpha)\\
			=&~-\sum_\alpha\lambda_\alpha\sigma_k(\lambda|\alpha)
			=-(k+1)\sigma_{k+1}(\nabla^2u).
		\end{aligned}
		\]
		Combining the above two equalities yields
		\begin{equation}\label{Equ-I}
			\mathrm{I}=k\mathrm{II}-(k+1)\sigma_{k+1}(a).
		\end{equation}
		
		We first estimate $\mathrm{II}$. By \eqref{Equ-normalrow},
		\[u_{nn}=\frac{1}{F^{nn}}\bigg(\sum_i u_{in}^2\sigma_{k-2}(a|i)-\sigma_k(a)\bigg).\]
		Substituting into \eqref{Equ-II} and using \eqref{Equality-sigma_k}, we get
		\[
		\begin{aligned}
			\mathrm{II}
			=&~\frac{\sigma_k^2(a)}{F^{nn}}
			+\sum_i\frac{\sigma_{k-1}(a)\sigma_{k-1}(a|i)-\sigma_k(a)\sigma_{k-2}(a|i)}{F^{nn}}u_{in}^2\\
			=&~\frac{\sigma_k^2(a)}{F^{nn}}
			+\sum_i\frac{\sigma_{k-1}^2(a|i)-\sigma_k(a|i)\sigma_{k-2}(a|i)}{F^{nn}}u_{in}^2.
		\end{aligned}
		\]
		By Newton's inequalities and \eqref{Equ-Hii},
		\begin{equation}\label{Estimate-II}
			\begin{aligned}
				\mathrm{II}
				\geq&~\frac{\sigma_k^2(a)}{F^{nn}}
				+\frac{n-1}{k(n-k)F^{nn}}\sum_i\sigma_{k-1}^2(a|i)u_{in}^2\\
				=&~\frac{\sigma_k^2(a)}{F^{nn}}
				+\frac{n-1}{k(n-k)}F^{nn}\sum_i(H^{ii})^2\frac{u_{in}^2}{u_{ii}^2}.
			\end{aligned}
		\end{equation}
		For the last term on the right hand side of \eqref{Equ-I}, Newton's inequalities imply that
		\[(k+1)\sigma_{k+1}(a)\leq\frac{k(n-k-1)}{n-k}\frac{\sigma_k^2(a)}{F^{nn}}.\]
		It follows from \eqref{Equ-I} and \eqref{Estimate-II} that
		\begin{equation}\label{Estimate-difference}
			\begin{aligned}
				\mathrm{I}-\frac{k}{n-k}\mathrm{II}
				=&~\frac{k(n-k-1)}{n-k}\mathrm{II}-(k+1)\sigma_{k+1}(a)\\
				\geq&~\frac{k(n-k-1)}{n-k}\bigg(\mathrm{II}-\frac{\sigma_k^2(a)}{F^{nn}}\bigg)\geq0
			\end{aligned}
		\end{equation}
		and
		\begin{equation}\label{Estimate-I}
			\begin{aligned}
				\mathrm{I}
				\geq&~k\bigg(\mathrm{II}-\frac{\sigma_k^2(a)}{F^{nn}}\bigg)
				+\frac{k}{n-k}\frac{\sigma_k^2(a)}{F^{nn}}\\
				\geq&~\frac{k}{n-k}\frac{\sigma_k^2(a)}{F^{nn}}
				+\frac{n-1}{n-k}F^{nn}\sum_i(H^{ii})^2\frac{u_{in}^2}{u_{ii}^2}.
			\end{aligned}
		\end{equation}
		
		We now return to \eqref{Estimate-sumradius}. For the first term on the right hand side of \eqref{Estimate-I}, by the Newton--Maclaurin inequalities,
		\begin{equation}\label{Estimate-Newton}
			\frac{k}{n-k}\frac{\sigma_k(a)}{\sigma_{k-1}(a)}\sum_l a^{ll}
			=\frac{k}{n-k}\frac{\sigma_{n-k-1}(b)\sigma_1(b)}{\sigma_{n-k}(b)}\geq n-1.
		\end{equation}
		For the second term, by \eqref{Equality-sigma_k},
		\[(n-k)\sigma_{n-k}(b|i)=\sum_{j\neq i}a^{jj}\sigma_{n-k-1}(b|ij)
		\leq\sigma_{n-k-1}(b|i)\sum_{j\neq i}a^{jj}.\]
		Thus
		\begin{equation}\label{Estimate-Hii}
			a^{ii}\leq\frac{1}{H^{ii}}=a^{ii}+\frac{\sigma_{n-k}(b|i)}{\sigma_{n-k-1}(b|i)}\leq\sum_l a^{ll}.
		\end{equation}
		Multiplying \eqref{Estimate-I} by $\sum\limits_l a^{ll}$ and using \eqref{Estimate-Newton} and \eqref{Estimate-Hii}, we obtain
		\[\bigg(\sum_l a^{ll}\bigg)\mathrm{I}\geq(n-1)\sigma_k(a)
		+\frac{n-1}{n-k}F^{nn}\sum_i H^{ii}\frac{u_{in}^2}{u_{ii}^2}.\]
		Substituting into \eqref{Estimate-sumradius} yields
		\begin{equation}\label{Estimate-trace}
			L\bigg(|\nabla u|\sum_l a^{ll}\bigg)\geq
			\frac{2(k-1)}{n-k}F^{nn}\sum_i H^{ii}\frac{u_{in}^2}{u_{ii}^2}\geq0.
		\end{equation}
		When $2k\geq n$, \eqref{Equ-Gaussminimum} follows from \eqref{Equ-Gausscalc}, \eqref{Estimate-difference} and \eqref{Estimate-trace}.
		
		In the following, we assume that $2k<n$. We sum \eqref{Equ-radiuscalc} over $l$ and substitute the resulting identity into \eqref{Equ-Gausscalc}. The terms involving $\mathrm{I}$ and $\mathrm{II}$ reduce to
		\[-\bigg(\sum_l a^{ll}\bigg)\bigg(\frac{n}{n-k}\mathrm{I}+\frac{k(n-2k)}{(n-k)^2}\mathrm{II}\bigg).\]
		It follows from \eqref{Estimate-II} and \eqref{Estimate-I} that
		\begin{equation}\label{Estimate-GaussI}
			\frac{n}{n-k}\mathrm{I}+\frac{k(n-2k)}{(n-k)^2}\mathrm{II}\geq\frac{2k}{n-k}\frac{\sigma_k^2(a)}{F^{nn}}+\frac{n}{n-k}F^{nn}\sum_i(H^{ii})^2\frac{u_{in}^2}{u_{ii}^2}.
		\end{equation}
		Moreover, by \eqref{Estimate-Hii},
		\begin{equation}\label{Estimate-GaussH}
			\begin{aligned}
				&~2H^{ii}-\frac{n}{n-k}\bigg(\sum_l a^{ll}\bigg)(H^{ii})^2\\
				=&~\frac{1}{\sum_l a^{ll}}-\frac{\big(1-H^{ii}\sum_l a^{ll}\big)^2}{\sum_l a^{ll}}-\frac{k}{n-k}\bigg(\sum_l a^{ll}\bigg)(H^{ii})^2\\
				\leq&~\frac{n-2k}{(n-k)\sum_l a^{ll}}.
			\end{aligned}
		\end{equation}
		Combining \eqref{Estimate-GaussI} and \eqref{Estimate-GaussH} with \eqref{Equ-Hii} and \eqref{Estimate-Newton}, we obtain modulo $\nabla\varphi$,
		\begin{equation}\label{Estimate-Gausscalc}
			\begin{aligned}
				\frac{\sum_l a^{ll}}{F^{nn}}L\varphi
				\leq&~-\sum_l\frac{(a^{ll})^2}{F^{nn}}\bigg(\sum_{\alpha,\beta,\gamma,\delta}F^{\alpha\beta,\gamma\delta}\xi_{\alpha\beta}\xi_{\gamma\delta}+2\sum_{i,\alpha,\beta}a^{ii}F^{\alpha\beta}\xi_{i\alpha}\xi_{i\beta}\bigg)\\
				&~+\frac{n-2k}{(n-k)\sum_l a^{ll}}\sum_i\frac{u_{in}^2}{u_{ii}^2},
			\end{aligned}
		\end{equation}
		where $(\xi_{\alpha\beta})$ is given by \eqref{Equ-wl} for each $l$.
		
		We shall use the first term on the right hand side of \eqref{Estimate-Gausscalc} to control the last one. For each fixed $l$, since $(b_{ij})$ is the inverse of $\big(\frac{a_{ij}}{|\nabla u|}\big)$, it follows from \eqref{Equ-wl} that
		\begin{equation}\label{Equ-bderivative}
			b_{ij,l}=-a^{ii}a^{jj}\bigg(\frac{a_{ij}}{|\nabla u|}\bigg)_l=-a^{ii}a^{jj}\xi_{ij}.
		\end{equation}
		To obtain a lower bound involving only $\xi_{ij}$, we use the quotient $\frac{\sigma_k}{F^{nn}}$. Since $\sigma_k=0$ and $\sum\limits_{\alpha,\beta}F^{\alpha\beta}\xi_{\alpha\beta}=0$, the quotient rule gives
		\begin{equation}\label{Equ-thirdexpand}
			\begin{aligned}
				&~\frac{1}{F^{nn}}\bigg(\sum_{\alpha,\beta,\gamma,\delta}F^{\alpha\beta,\gamma\delta}\xi_{\alpha\beta}\xi_{\gamma\delta}+2\sum_{q,\alpha,\beta}a^{qq}F^{\alpha\beta}\xi_{q\alpha}\xi_{q\beta}\bigg)\\
				=&~\sum_{\alpha,\beta,\gamma,\delta}\frac{\partial^2}{\partial u_{\alpha\beta}\partial u_{\gamma\delta}}\bigg(\frac{\sigma_k}{F^{nn}}\bigg)\xi_{\alpha\beta}\xi_{\gamma\delta}+2\sum_{q,\alpha,\beta}a^{qq}\frac{\partial}{\partial u_{\alpha\beta}}\bigg(\frac{\sigma_k}{F^{nn}}\bigg)\xi_{q\alpha}\xi_{q\beta}.
			\end{aligned}
		\end{equation}
		By the definition of $\sigma_k$, for any symmetric matrix $(u_{\alpha\beta})$ with positive definite tangential block $a=(u_{ij})$,
		\begin{equation}\label{Equ-quotientb}
			\frac{\sigma_k}{F^{nn}}=u_{nn}+\frac{\sigma_k(a)}{\sigma_{k-1}(a)}-\sum_{i,j}\frac{\partial\log\sigma_{k-1}(a)}{\partial a_{ij}}u_{in}u_{nj}.
		\end{equation}
		
		In the proof of \eqref{Equ-thirdnonnegative}, we only used the algebraic conditions $(u_{ij})=(u_{ii}\delta_{ij})>0$, $\sigma_k=0$ and $\sum\limits_{\alpha,\beta}F^{\alpha\beta}\xi_{\alpha\beta}=0$. Fix the tangential components of the two symmetric matrices $(u_{\alpha\beta})$ and $(\xi_{\alpha\beta})$. For any choice of their mixed components, the last two conditions determine $u_{nn}$ and $\xi_{nn}$ successively, since
		\begin{equation}\label{Equ-normalentries}
			\begin{aligned}
				\sigma_{k-1}(a)u_{nn}=&~\sum_i\sigma_{k-2}(a|i)u_{in}^2-\sigma_k(a),\\
				\sigma_{k-1}(a)\xi_{nn}=&~-\sum_{i,j}F^{ij}\xi_{ij}-2\sum_i F^{in}\xi_{in}
			\end{aligned}
		\end{equation}
		and $\sigma_{k-1}(a)>0$. In particular, $\lambda_{n-1}>0>\lambda_n$ by \eqref{Equ-normal} and \eqref{Equ-tanlower}.
		
		By \eqref{Equ-quotientb}, the term $u_{nn}$ contributes only $2\sum\limits_q a^{qq}\xi_{qn}^2$ to the right hand side of \eqref{Equ-thirdexpand}. The last sum in \eqref{Equ-quotientb} gives only terms of the form $u_{in}u_{jn}$, $u_{in}\xi_{jn}$ and $\xi_{in}\xi_{jn}$. Thus the right hand side of \eqref{Equ-thirdexpand} is the sum of a constant and a quadratic form in $(u_{in},\xi_{in})$. By \eqref{Equ-thirdnonnegative} and \eqref{Equ-normalentries}, this sum is nonnegative for all $(u_{in},\xi_{in})$. The quadratic form is therefore nonnegative, since otherwise the sum would be unbounded from below. Keeping only the constant term, we obtain
		\begin{equation}\label{Estimate-tangentialpart}
			\begin{aligned}
				&~\frac{1}{F^{nn}}\bigg(\sum_{\alpha,\beta,\gamma,\delta}F^{\alpha\beta,\gamma\delta}\xi_{\alpha\beta}\xi_{\gamma\delta}+2\sum_{q,\alpha,\beta}a^{qq}F^{\alpha\beta}\xi_{q\alpha}\xi_{q\beta}\bigg)\\
				\geq&~\sum_{i,j,p,q}\frac{\partial^2}{\partial a_{ij}\partial a_{pq}}\bigg(\frac{\sigma_k(a)}{\sigma_{k-1}(a)}\bigg)\xi_{ij}\xi_{pq}+2\sum_{q,i,j}a^{qq}\frac{\partial}{\partial a_{ij}}\bigg(\frac{\sigma_k(a)}{\sigma_{k-1}(a)}\bigg)\xi_{qi}\xi_{qj}.
			\end{aligned}
		\end{equation}
		
		We now apply \eqref{Estimate-tangentialpart} to $(\xi_{\alpha\beta})$ given by \eqref{Equ-wl}. To express the right hand side in terms of $b_{ij,l}$, we note that by \eqref{Equality-sigma_k} and the definition of $H^{ij}$, in a neighborhood of $x_0$,
		\begin{equation}\label{Equ-quotienttrace}
			\frac{\sigma_k(a)}{|\nabla u|\sigma_{k-1}(a)}=\frac{\sigma_{n-k-1}(b)}{\sigma_{n-k}(b)}=\frac{1}{k}\sum_p H^{pp}.
		\end{equation}
		Differentiating $\sum\limits_q\frac{a_{pq}}{|\nabla u|}b_{qj}=\delta_{pj}$ with respect to the entries of $b$ gives
		\[\frac{\partial}{\partial b_{ij}}\bigg(\frac{a_{pq}}{|\nabla u|}\bigg)=-\frac{a_{pi}a_{jq}}{|\nabla u|^2}.\]
		Thus, by \eqref{Equ-quotienttrace} and the homogeneity of $\frac{\sigma_k}{\sigma_{k-1}}$, we obtain
		\begin{equation}\label{Equ-Hfirst}
			\frac{1}{k}\sum_p\frac{\partial H^{pp}}{\partial b_{ij}}=-\sum_{p,q}\frac{a_{pi}a_{jq}}{|\nabla u|^2}\frac{\partial}{\partial a_{pq}}\bigg(\frac{\sigma_k(a)}{\sigma_{k-1}(a)}\bigg).
		\end{equation}
		Differentiating \eqref{Equ-Hfirst} with respect to $x_l$, we multiply both sides by $b_{ij,l}$ and sum over $i,j$. At $x_0$, it follows from \eqref{Equ-bderivative} that
		\begin{equation}\label{Equ-quotientleft}
			\begin{aligned}
				&~\frac{1}{k}\sum_{p,i,j}\bigg(\frac{\partial H^{pp}}{\partial b_{ij}}\bigg)_{\!,l}b_{ij,l}\\
				=&~\sum_{i,j}\bigg[\frac{\partial}{\partial a_{ij}}\bigg(\frac{\sigma_k(a)}{\sigma_{k-1}(a)}\bigg)\bigg]_{\!,l}\xi_{ij}+2\sum_{q,i,j}a^{qq}\frac{\partial}{\partial a_{ij}}\bigg(\frac{\sigma_k(a)}{\sigma_{k-1}(a)}\bigg)\xi_{qi}\xi_{qj}\\
				=&~\sum_{i,j,p,q}\frac{\partial^2}{\partial a_{ij}\partial a_{pq}}\bigg(\frac{\sigma_k(a)}{\sigma_{k-1}(a)}\bigg)\xi_{ij}\xi_{pq}+2\sum_{q,i,j}a^{qq}\frac{\partial}{\partial a_{ij}}\bigg(\frac{\sigma_k(a)}{\sigma_{k-1}(a)}\bigg)\xi_{qi}\xi_{qj},
			\end{aligned}
		\end{equation}
		where in the last equality we have used $a_{pq,l}=\xi_{pq}+u_{ln}a_{pq}$ and
		\[\sum_{p,q}\frac{\partial^2}{\partial a_{ij}\partial a_{pq}}\bigg(\frac{\sigma_k(a)}{\sigma_{k-1}(a)}\bigg)a_{pq}=0.\]
		It follows from \eqref{Estimate-tangentialpart} and \eqref{Equ-quotientleft} that
		\begin{equation}\label{Estimate-thirdexpand}
			\frac{1}{F^{nn}}\bigg(\sum_{\alpha,\beta,\gamma,\delta}F^{\alpha\beta,\gamma\delta}\xi_{\alpha\beta}\xi_{\gamma\delta}+2\sum_{i,\alpha,\beta}a^{ii}F^{\alpha\beta}\xi_{i\alpha}\xi_{i\beta}\bigg)\geq\frac{1}{k}\sum_{p,i,j}\bigg(\frac{\partial H^{pp}}{\partial b_{ij}}\bigg)_{\!,l}b_{ij,l}.
		\end{equation}
		
		It remains to estimate the right hand side of \eqref{Estimate-thirdexpand}. For each fixed $p$, as in \eqref{Equ-quotientb},
		\[\frac{1}{H^{pp}}=\frac{\sigma_{n-k}(b)}{\sigma_{n-k-1}(b|p)}=b_{pp}+\frac{\sigma_{n-k}(b|p)}{\sigma_{n-k-1}(b|p)}-\sum_{i,j\neq p}\frac{\partial\log\sigma_{n-k-1}(b|p)}{\partial b_{ij}}b_{ip}b_{pj}.\]
		Differentiating as in \eqref{Equ-quotientleft} and using $b_{ip}=0$ for $i\neq p$ at $x_0$, we obtain
		\[\begin{aligned}
			&~\frac{2(H^{pp}_{,l})^2}{(H^{pp})^3}-\frac{1}{(H^{pp})^2}\sum_{i,j}\bigg(\frac{\partial H^{pp}}{\partial b_{ij}}\bigg)_{\!,l}b_{ij,l}\\
			=&~\sum_{i,j}\bigg(\frac{\partial}{\partial b_{ij}}\bigg(\frac{1}{H^{pp}}\bigg)\bigg)_{\!,l}b_{ij,l}\\
			=&~\sum_{i,j\neq p}\bigg(\frac{\partial}{\partial b_{ij}}\bigg(\frac{\sigma_{n-k}(b|p)}{\sigma_{n-k-1}(b|p)}\bigg)\bigg)_{\!,l}b_{ij,l}-2\sum_{i\neq p}\frac{\sigma_{n-k-2}(b|ip)}{\sigma_{n-k-1}(b|p)}b_{ip,l}^2\\
			\leq&~-2\sum_{i\neq p}\frac{\sigma_{n-k-2}(b|ip)}{\sigma_{n-k-1}(b|p)}b_{ip,l}^2,
		\end{aligned}\]
		where the last inequality follows from the concavity of $\frac{\sigma_{n-k}}{\sigma_{n-k-1}}$ for $k\geq2$ and $\sigma_{n-k}(b|p)=0$ for $k=1$.
		
		For $i\neq p$, Lemma \ref{Lemma-sigma_k} gives
		\[H^{ip}_{,l}=-\frac{\sigma_{n-k-2}(b|ip)}{\sigma_{n-k}(b)}b_{ip,l},\]
		and by \eqref{Equality-sigma_k} and Newton's inequalities,
		\[H^{ii}H^{pp}-\frac{\sigma_{n-k-2}(b|ip)}{\sigma_{n-k}(b)}=\frac{\sigma_{n-k-1}^2(b|ip)-\sigma_{n-k}(b|ip)\sigma_{n-k-2}(b|ip)}{\sigma_{n-k}^2(b)}\geq0.\]
		Here $\sigma_{n-k}(b|ip)=0$ for $k=1,2$. Thus, by \eqref{Equ-Hii},
		\begin{equation}\label{Equ-tangentialthird}
			\begin{aligned}
				\sum_{i,j}\bigg(\frac{\partial H^{pp}}{\partial b_{ij}}\bigg)_{\!,l}b_{ij,l}
				\geq&~2\frac{(H^{pp}_{,l})^2}{H^{pp}}+2H^{pp}\sum_{i\neq p}\frac{\sigma_{n-k-2}(b|ip)}{\sigma_{n-k}(b)}b_{ip,l}^2\\
				\geq&~2\sum_i\frac{(H^{ip}_{,l})^2}{H^{ii}}.
			\end{aligned}
		\end{equation}
		Summing \eqref{Equ-tangentialthird} over $p$ and using \eqref{Estimate-thirdexpand} yields
		\begin{equation}\label{Equ-thirdexact}
			\sum_{\alpha,\beta,\gamma,\delta}F^{\alpha\beta,\gamma\delta}\xi_{\alpha\beta}\xi_{\gamma\delta}+2\sum_{i,\alpha,\beta}a^{ii}F^{\alpha\beta}\xi_{i\alpha}\xi_{i\beta}\geq\frac{2F^{nn}}{k}\sum_{i,j}\frac{(H^{ij}_{,l})^2}{H^{ii}}.
		\end{equation}
		Substituting \eqref{Equ-thirdexact} into \eqref{Estimate-Gausscalc}, we get modulo $\nabla\varphi$,
		\begin{equation}\label{Estimate-Gaussthird}
			\frac{\sum_l a^{ll}}{F^{nn}}L\varphi\leq-\frac{2}{k}\sum_{i,j,l}\frac{(a^{ll})^2}{H^{ii}}(H^{ij}_{,l})^2+\frac{n-2k}{(n-k)\sum_l a^{ll}}\sum_i\frac{u_{in}^2}{u_{ii}^2}.
		\end{equation}
		
		We now estimate the last term on the right hand side of \eqref{Estimate-Gaussthird} in terms of the first one. For $i\neq j$, differentiating $b_{ij}=|\nabla u|a^{ij}$ and using \eqref{Equ-Codazzi} gives
		\begin{equation}\label{Equ-bcodazzi}
			\begin{aligned}
				a^{ii}b_{jj,i}-a^{jj}b_{ij,j}
				=&~a^{ii}a^{jj}u_{in}-a^{ii}(a^{jj})^2(a_{jj,i}-a_{ij,j})\\
				=&~a^{jj}\frac{u_{in}}{u_{ii}}.
			\end{aligned}
		\end{equation}
		By Lemma \ref{Lemma-sigma_k}, \eqref{Equ-bcodazzi} and \eqref{Equality-sigma_k}, we obtain
		\begin{equation}\label{Equ-Hdiv}
			\begin{aligned}
				\sum_j a^{jj}H^{ij}_{,j}
				=&~\sum_{j\neq i}\frac{\sigma_{n-k-2}(b|ij)}{\sigma_{n-k}(b)}(a^{ii}b_{jj,i}-a^{jj}b_{ij,j})-a^{ii}H^{ii}\sum_j H^{jj}b_{jj,i}\\
				=&~(n-k-1)H^{ii}\frac{u_{in}}{u_{ii}}-a^{ii}H^{ii}\sum_j H^{jj}b_{jj,i}.
			\end{aligned}
		\end{equation}
		On the other hand, differentiating $\sum\limits_{j,p}b_{jp}H^{jp}=n-k$ with respect to $x_i$ yields
		\[\sum_j H^{jj}b_{jj,i}=-\sum_j a^{jj}H^{jj}_{,i}.\]
		Thus, by \eqref{Equ-Hdiv},
		\begin{equation}\label{Equ-Hderivative}
			(n-k-1)\frac{u_{in}}{u_{ii}}=\frac{1}{H^{ii}}\sum_j a^{jj}H^{ij}_{,j}-a^{ii}\sum_j a^{jj}H^{jj}_{,i}.
		\end{equation}
		For each fixed $i$, combining the two terms involving $H^{ii}_{,i}$ in \eqref{Equ-Hderivative} and applying the Cauchy inequality, we obtain
		\[\begin{aligned}
			(n-k-1)^2\frac{u_{in}^2}{u_{ii}^2}
			\leq&~\bigg(\frac{n-1}{H^{ii}}-2a^{ii}+\sum_j(a^{jj})^2H^{jj}\bigg)\\
			&~\cdot\bigg(\sum_j\frac{(a^{ii})^2}{H^{jj}}(H^{jj}_{,i})^2+\sum_{j\neq i}\frac{(a^{jj})^2}{H^{ii}}(H^{ij}_{,j})^2\bigg).
		\end{aligned}\]
		By \eqref{Estimate-Hii},
		\[\frac{n-1}{H^{ii}}-2a^{ii}+\sum_j(a^{jj})^2H^{jj}\leq n\sum_l a^{ll}.\]
		Summing over $i$ and noting that the two sums in the second factor contain distinct terms, we conclude that
		\begin{equation}\label{Estimate-Hderivative}
			\sum_{i,j,l}\frac{(a^{ll})^2}{H^{ii}}(H^{ij}_{,l})^2\geq\frac{(n-k-1)^2}{n\sum_l a^{ll}}\sum_i\frac{u_{in}^2}{u_{ii}^2}.
		\end{equation}
		
		Combining \eqref{Estimate-Gaussthird} with \eqref{Estimate-Hderivative}, we obtain modulo $\nabla\varphi$,
		\begin{equation}\label{Estimate-Gaussfinal}
			\frac{\sum_l a^{ll}}{F^{nn}}L\varphi\leq-\bigg(\frac{2(n-k-1)^2}{nk}-\frac{n-2k}{n-k}\bigg)\frac{1}{\sum_l a^{ll}}\sum_i\frac{u_{in}^2}{u_{ii}^2}.
		\end{equation}
		Since $n-k-1\geq k$ and $2(n-k-1)\geq n-k$,
		\[\frac{2(n-k-1)^2}{nk}-\frac{n-2k}{n-k}\geq\frac{n-k}{n}-\frac{n-2k}{n-k}=\frac{k^2}{n(n-k)}>0.\]
		This proves \eqref{Equ-Gaussminimum}.
		
		Applying the minimum principle to $\varphi$, we obtain \eqref{Estimate-radii}. By the arithmetic-geometric mean inequality,
		\[K^{\frac{1}{n-1}}\geq\frac{n-1}{\sum_i\frac{1}{\kappa_i}}=\frac{(n-1)K}{\sigma_{n-2}(a)}.\]
		This, together with \eqref{Estimate-radii}, proves \eqref{Estimate-Gauss}.
		
		Finally, let $u$ be the solution of \eqref{Equ-ring}. If equality holds in either \eqref{Estimate-radii} or \eqref{Estimate-Gauss} at an interior point, then $\varphi$ attains its minimum there. By \eqref{Equ-Gaussminimum} and the strong minimum principle, $\varphi$ is constant.
		
		For $n\geq3$, when $2k<n$, it follows from \eqref{Estimate-Gaussfinal} that $u_{in}=0$ for $1\leq i\leq n-1$. When $2k\geq n$, the same conclusion follows from \eqref{Equ-Gausscalc}, \eqref{Estimate-difference} and \eqref{Estimate-trace}, since $k\geq2$. Thus $|\nabla u|$ is constant on each connected component of a level set.
		
		When $n=2$, $k=1$ and $u_{22}=-u_{11}$. Keeping $u_2=|\nabla u|$ arbitrary, by $\varphi_2=0$,
		\[a_{11,2}=a_{11}\frac{u_{22}}{u_2}=-a_{11}^2.\]
		Let $s$ denote the arc length of the level curve. By \eqref{Equ-Codazzi}, we obtain
		\[\begin{aligned}
			\frac{\dd^2}{\dd s^2}\bigg(\frac{1}{|\nabla u|}\bigg)
			=&~\bigg(\frac{1}{|\nabla u|}\bigg)_{11}-a_{11}\bigg(\frac{1}{|\nabla u|}\bigg)_2\\
			=&~-\frac{u_{112}}{u_2^2}+\frac{2u_{12}^2-u_{11}^2+u_{11}u_{22}}{u_2^3}\\
			=&~-\frac{a_{11,2}+a_{11}^2}{u_2}=0.
		\end{aligned}\]
		As $|\nabla u|>0$, the level sets are diffeomorphic to $\partial\Omega_1$ along the integral curves of $\frac{\nabla u}{|\nabla u|^2}$. In particular, each level set $\Sigma$ is closed and connected. Hence $|\nabla u|$ is constant on $\Sigma$ in both cases. It follows from \eqref{Equ-Gauss} that $\sum\limits_i\frac{1}{\kappa_i}$ is constant on $\Sigma$.
		
		Let $h$ be the support function of $\Sigma$ on $\mathbb S^{n-1}$. As in Ma and Zhang \cite{Ma-Zhang2013}, the eigenvalues of $(h_{ij}+h\delta_{ij})$ are the principal radii, where $h_{ij}$ are the covariant derivatives on $\mathbb S^{n-1}$. Thus, for some $c>0$,
		\[\Delta_{\mathbb S^{n-1}}(h-c)+(n-1)(h-c)=0,\qquad (n-1)c=\sum_i\frac{1}{\kappa_i}.\]
		It follows that $h-c$ is the restriction of a linear function to $\mathbb S^{n-1}$. Hence $\Sigma$ is a sphere. Writing $h(\theta,s)$ for the support function of $\{u=s\}$, we have
		\[h(\theta,s)=c(s)+\sum_\alpha c_\alpha(s)\theta_\alpha,\qquad h_s(\theta,s)=\frac{1}{|\nabla u|}.\]
		The last equality follows by differentiating $u(x(\theta,s))=s$ at the point with outer unit normal $\theta$. Since $h_s$ is independent of $\theta$, $c_\alpha'(s)=0$ for each $\alpha$. Thus $\Omega_0$ and $\Omega_1$ are concentric balls. The converse follows from \eqref{Equ-fundamental} and uniqueness.
	\end{proof}
	
	\subsection{Curvature estimates for the Green function}
	
	In this subsection, we prove Corollary \ref{Theorem-levels} by applying the preceding curvature estimates to the approximating solutions in the proof of Theorem \ref{Theorem-Green}.
	
	\begin{proof}[Proof of Corollary \ref{Theorem-levels}]
		Assume that $a=0$. Let $u_r$ and $u$ be as in the proof of Theorem \ref{Theorem-Green}. Since $G=m^{-\frac{1}{k}}u$, by homogeneity it suffices to prove the estimates for $u$. In the following, we let $r\rightarrow0$ along the subsequence for which $u_r$ converges to $u$ in $C^2_{\mathrm{loc}}(\overline{\Omega}\setminus\{0\})$. We use $\kappa_i$ for the principal curvatures of the level sets of the function under consideration.
		
		We first prove \eqref{Equ-greenproduct}. On $\partial B_r$, $\kappa_i=\frac{1}{r}$ for $1\leq i\leq n-1$. By \eqref{Estimate-normal} and \eqref{Equ-fundamental},
		\[|\nabla u_r|\kappa_{n-1}\geq\frac{G_k'(r)}{r}=c_{n,k}r^{-\frac{n}{k}}\longrightarrow+\infty\quad\mathrm{as}\ r\rightarrow0.\]
		Thus, by \eqref{Equ-ringcurv} and \eqref{Equ-outergradient}, for $r$ sufficiently small,
		\[|\nabla u_r(x)|\kappa_{n-1}(x)\geq\min_{\partial\Omega}(u_r)_\nu\kappa_{n-1}^{\partial\Omega}\quad\mathrm{in}\ \Omega\setminus\overline{B}_r.\]
		Letting $r\rightarrow0$ yields \eqref{Equ-greenproduct}.
		
		We next prove \eqref{Equ-greenlow} and \eqref{Equ-greenratio}. Let $L$ be the linearized operator at $u_r$. Since $Lu_r=0$, any affine function of $u_r$ satisfies the linearized equation. Moreover,
		\[u_r=G_k(r)-G_k(R)\quad\mathrm{on}\ \partial B_r,\qquad u_r=0\quad\mathrm{on}\ \partial\Omega.\]
		Thus, for any $\phi\in C(\overline{\Omega}\setminus B_r)$ satisfying $L\phi\geq0$ in the viscosity sense in $\Omega\setminus\overline{B}_r$, the maximum principle implies that
		\begin{equation}\label{Estimate-height}
			\phi(x)\leq\frac{-u_r(x)}{G_k(R)-G_k(r)}\max_{\partial B_r}\phi+\bigg(1+\frac{u_r(x)}{G_k(R)-G_k(r)}\bigg)\max_{\partial\Omega}\phi.
		\end{equation}
		Applying \eqref{Estimate-height} to $\frac{|\nabla u_r|}{\kappa_{n-1}}$ in view of \eqref{Equ-ratio}, we obtain
		\begin{equation}\label{Estimate-greenheight}
			\begin{aligned}
				\frac{|\nabla u_r(x)|}{\kappa_{n-1}(x)}
				\leq&~\frac{-u_r(x)}{G_k(R)-G_k(r)}\max_{\partial B_r}r|\nabla u_r|\\
				&~+\bigg(1+\frac{u_r(x)}{G_k(R)-G_k(r)}\bigg)\max_{\partial\Omega}\frac{(u_r)_\nu}{\kappa_{n-1}^{\partial\Omega}}.
			\end{aligned}
		\end{equation}
		For the first term on the right hand side of \eqref{Estimate-greenheight}, it follows from \eqref{Estimate-normal} that
		\[\frac{rG_k'(r)}{G_k(R)-G_k(r)}\leq\frac{\max\limits_{\partial B_r}r|\nabla u_r|}{G_k(R)-G_k(r)}\leq\frac{rG_k'(r)}{G_k(2r_0)-G_k(r)}.\]
		Hence, by \eqref{Equ-fundamental},
		\begin{equation}\label{Equ-innerheight}
			\lim_{r\rightarrow0}\frac{\max\limits_{\partial B_r}r|\nabla u_r|}{G_k(R)-G_k(r)}=\begin{cases}
				\displaystyle\frac{n-2k}{k},&2k<n,\\[5pt]
				0,&2k\geq n.
			\end{cases}
		\end{equation}
		When $2k\leq n$, $G_k(r)\rightarrow-\infty$. Letting $r\rightarrow0$ in \eqref{Estimate-greenheight} and using \eqref{Equ-innerheight}, we obtain
		\[\frac{|\nabla u(x)|}{\kappa_{n-1}(x)}+\frac{n-2k}{k}u(x)\leq\max_{\partial\Omega}\frac{u_\nu}{\kappa_{n-1}^{\partial\Omega}}.\]
		When $2k>n$, $G_k(r)\rightarrow0$ and $u(0)=-G_k(R)$. Similarly,
		\[\frac{|\nabla u(x)|}{\kappa_{n-1}(x)}\leq\bigg(1-\frac{u(x)}{u(0)}\bigg)\max_{\partial\Omega}\frac{u_\nu}{\kappa_{n-1}^{\partial\Omega}}.\]
		This proves \eqref{Equ-greenlow} and \eqref{Equ-greenratio}.
		
		It remains to prove \eqref{Estimate-radii} for $u$. We first consider the case $2k\leq n$. Applying Theorem \ref{Theorem-Gauss} to $u_r$, we obtain
		\begin{equation}\label{Estimate-ringradii}
			\begin{aligned}
				&~|\nabla u_r(x)|^{\frac{k}{n-k}}\sum_i\frac{1}{\kappa_i(x)}\\
				\leq&~\max\bigg\{(n-1)r\max_{\partial B_r}|\nabla u_r|^{\frac{k}{n-k}},~\max_{\partial\Omega}\bigg((u_r)_\nu^{\frac{k}{n-k}}\sum_i\frac{1}{\kappa_i^{\partial\Omega}}\bigg)\bigg\}.
			\end{aligned}
		\end{equation}
		For the first term on the right hand side of \eqref{Estimate-ringradii}, by \eqref{Estimate-normal} and \eqref{Equ-fundamental},
		\[c_{n,k}\leq r^{\frac{n-k}{k}}|\nabla u_r|\leq c_{n,k}\frac{G_k(R)-G_k(r)}{G_k(2r_0)-G_k(r)}\quad\mathrm{on}\ \partial B_r.\]
		Since $G_k(r)\rightarrow-\infty$, it follows that
		\begin{equation}\label{Estimate-innerradii}
			r^{\frac{n-k}{k}}|\nabla u_r|\longrightarrow c_{n,k}\quad\mathrm{uniformly\ on}\ \partial B_r\quad\mathrm{as}\ r\rightarrow0.
		\end{equation}
		Letting $r\rightarrow0$ in \eqref{Estimate-ringradii} and using \eqref{Estimate-innerradii} yields
		\begin{equation}\label{Estimate-limitradii}
			|\nabla u(x)|^{\frac{k}{n-k}}\sum_i\frac{1}{\kappa_i(x)}\leq\max\bigg\{(n-1)c_{n,k}^{\frac{k}{n-k}},~\max_{\partial\Omega}\bigg(u_\nu^{\frac{k}{n-k}}\sum_i\frac{1}{\kappa_i^{\partial\Omega}}\bigg)\bigg\}.
		\end{equation}
		
		We compare the two terms on the right hand side of \eqref{Estimate-limitradii}. As in the proof of \eqref{Equ-flux}, integration by parts in $\Omega\setminus\overline{B}_r$ yields
		\[\int_{\partial\Omega}(u_r)_\nu^k\sigma_{k-1}(\kappa)\dd S=\binom{n-1}{k-1}r^{1-k}\int_{\partial B_r}|\nabla u_r|^k\dd S.\]
		Letting $r\rightarrow0$ and using \eqref{Estimate-innerradii}, we get
		\begin{equation}\label{Equ-greenflux}
			\int_{\partial\Omega}u_\nu^k\sigma_{k-1}(\kappa)\dd S=|\mathbb S^{n-1}|\binom{n-1}{k-1}c_{n,k}^k=k.
		\end{equation}
		In particular, $m=1$ by \eqref{Estimate-mass}. On $\partial\Omega$, the Maclaurin inequalities imply that
		\[\begin{aligned}
			\frac{\sigma_{k-1}(\kappa)}{K}
			=&~\sigma_{n-k}\bigg(\frac{1}{\kappa_1},\frac{1}{\kappa_2},\cdots,\frac{1}{\kappa_{n-1}}\bigg)\\
			\leq&~\binom{n-1}{k-1}\bigg(\frac{1}{n-1}\sum_i\frac{1}{\kappa_i}\bigg)^{n-k}.
		\end{aligned}\]
		Noting that $\int_{\partial\Omega}K\dd S=|\mathbb S^{n-1}|$, we deduce from \eqref{Equ-greenflux} that
		\[\begin{aligned}
			|\mathbb S^{n-1}|c_{n,k}^k
			\leq&~\int_{\partial\Omega}K\bigg(\frac{u_\nu^{\frac{k}{n-k}}}{n-1}\sum_i\frac{1}{\kappa_i}\bigg)^{n-k}\dd S\\
			\leq&~|\mathbb S^{n-1}|\bigg(\frac{1}{n-1}\max_{\partial\Omega}\bigg(u_\nu^{\frac{k}{n-k}}\sum_i\frac{1}{\kappa_i}\bigg)\bigg)^{n-k}.
		\end{aligned}\]
		Consequently,
		\begin{equation}\label{Estimate-outerradii}
			(n-1)c_{n,k}^{\frac{k}{n-k}}\leq\max_{\partial\Omega}\bigg(u_\nu^{\frac{k}{n-k}}\sum_i\frac{1}{\kappa_i^{\partial\Omega}}\bigg).
		\end{equation}
		Combining \eqref{Estimate-limitradii} with \eqref{Estimate-outerradii} proves \eqref{Estimate-radii} for $u$ when $2k\leq n$.
		
		For $2k>n$, we write
		\[|\nabla u_r|^{\frac{k}{n-k}}\sum_i\frac{1}{\kappa_i}=\frac{|\nabla u_r|\sum\limits_i\frac{1}{\kappa_i}}{|\nabla u_r|^{\frac{n-2k}{n-k}}}.\]
		Accordingly, we consider the auxiliary function
		\[\phi=|\nabla u_r|\sum_i\frac{1}{\kappa_i}-|\nabla u_r|^{\frac{n-2k}{n-k}}\max_{\partial\Omega}\bigg((u_r)_\nu^{\frac{k}{n-k}}\sum_i\frac{1}{\kappa_i^{\partial\Omega}}\bigg).\]
		For the first term in $\phi$, \eqref{Estimate-trace} gives
		\[L\bigg(|\nabla u_r|\sum_i\frac{1}{\kappa_i}\bigg)\geq0.\]
		For the second term, choosing the coordinates as in \eqref{Equ-coordinate} and keeping $(u_r)_n=|\nabla u_r|$ arbitrary, it follows from $L((u_r)_n)=0$ and \eqref{Estimate-difference} that
		\[\begin{aligned}
			&~L\big(|\nabla u_r|^{\frac{n-2k}{n-k}}\big)\\
			=&~\frac{n-2k}{n-k}|\nabla u_r|^{-\frac{n}{n-k}}\bigg(\sum_{i,\alpha,\beta}F^{\alpha\beta}(u_r)_{i\alpha}(u_r)_{i\beta}-\frac{k}{n-k}\sum_{\alpha,\beta}F^{\alpha\beta}(u_r)_{n\alpha}(u_r)_{n\beta}\bigg)\\
			\leq&~0.
		\end{aligned}\]
		Consequently, $L\phi\geq0$ in $\Omega\setminus\overline{B}_r$. Clearly,
		\[\phi\leq0\quad\mathrm{on}\ \partial\Omega\]
		and
		\[\phi\leq(n-1)r|\nabla u_r|\quad\mathrm{on}\ \partial B_r.\]
		Applying \eqref{Estimate-height} to $\phi$ and using \eqref{Equ-innerheight}, for each fixed $x\in\Omega\setminus\{0\}$, we get
		\[\phi(x)\leq-(n-1)u_r(x)\frac{\max\limits_{\partial B_r}r|\nabla u_r|}{G_k(R)-G_k(r)}\longrightarrow0\quad\mathrm{as}\ r\rightarrow0.\]
		Thus
		\[|\nabla u(x)|\sum_i\frac{1}{\kappa_i(x)}\leq|\nabla u(x)|^{\frac{n-2k}{n-k}}\max_{\partial\Omega}\bigg(u_\nu^{\frac{k}{n-k}}\sum_i\frac{1}{\kappa_i^{\partial\Omega}}\bigg).\]
		Dividing both sides by $|\nabla u(x)|^{\frac{n-2k}{n-k}}$ proves \eqref{Estimate-radii} also in this case.
		
		Since $G=m^{-\frac{1}{k}}u$, \eqref{Estimate-radii} holds for $G$. Let $\varphi$ be given by \eqref{Equ-Gauss} with $u=G$. By the arithmetic-geometric mean inequality and \eqref{Estimate-radii},
		\[\frac{K^{\frac{1}{n-1}}}{|\nabla G|^{\frac{k}{n-k}}}\geq\frac{n-1}{|\nabla G|^{\frac{k}{n-k}}\sum\limits_i\frac{1}{\kappa_i}}=(n-1)e^\varphi\geq(n-1)\min_{\partial\Omega}e^\varphi.\]
		This proves \eqref{Estimate-Gauss}.
		
		Finally, if equality holds in either \eqref{Estimate-radii} or \eqref{Estimate-Gauss} at an interior point, then $\varphi$ attains its minimum there. By \eqref{Equ-Gaussminimum} and the strong minimum principle, $\varphi$ is constant in $\Omega\setminus\{0\}$.
		
		For $G(0)<s<0$, the level set $\{G=s\}$ is connected, since it is diffeomorphic to $\partial\Omega$ along the integral curves of $\frac{\nabla G}{|\nabla G|^2}$. By Theorem \ref{Theorem-Green}, $\{G<s\}$ is a smooth uniformly convex domain. The function $\frac{G}{-s}$ satisfies \eqref{Equ-ring} with $\Omega_0=\Omega$ and $\Omega_1=\{G<s\}$. Since $\varphi$ is constant, equality holds in \eqref{Estimate-radii} throughout this ring. It follows from the equality case of Theorem \ref{Theorem-Gauss} that $\Omega$ and $\{G<s\}$ are concentric balls. As $s\rightarrow G(0)$, the sublevel sets shrink to the origin. Hence $\Omega$ is a ball centered at the origin.
		
		Conversely, when $\Omega=B_R$ and $a=0$, $G(x)=G_k(x)-G_k(R)$ and $\kappa_i=\frac{1}{r}$ for $1\leq i\leq n-1$, where $r=|x|$. By \eqref{Equ-fundamental},
		\[rG_k'(r)+\frac{n-2k}{k}\big(G_k(r)-G_k(R)\big)=RG_k'(R),\qquad 2k\leq n,\]
		and
		\[rG_k'(r)=\frac{G_k(r)}{G_k(R)}RG_k'(R),\qquad 2k>n.\]
		Thus equality holds in \eqref{Equ-greenlow} and \eqref{Equ-greenratio} in the respective cases. Equality in \eqref{Estimate-radii} and \eqref{Estimate-Gauss} follows from
		\[r(G_k'(r))^{\frac{k}{n-k}}=c_{n,k}^{\frac{k}{n-k}}.\]
		This completes the proof.
	\end{proof}

	\section{Power convexity of the Green function}\label{Section 5}
	
	In this section, we prove Theorem \ref{Theorem-power}. Assume that $a=0$ and $2k<n$. Let us first explain the choice of the exponent and the auxiliary function. In the case of a ball $B_R$ centered at the origin, the Green function is $u(r)=G_k(r)-G_k(R)$. For $0<p<\frac{k}{n-2k}$, we have
	\[\frac{(-u(r))^{-p}}{r}\sim\left(\frac{kc_{n,k}}{n-2k}\right)^{-p}r^{\frac{p(n-2k)}{k}-1}\rightarrow+\infty\quad\mathrm{as}\ r\rightarrow0. \] This contradicts the monotonicity of the difference quotient of a convex function vanishing at the origin. Hence a necessary condition is $p\geq \frac{k}{n-2k}$.
	
	Suppose that $u<0$ solves $\sigma_k(\nabla^2u)=0$ with $|\nabla u|>0$ and strictly convex level sets. For $p>0$, let $v=(-u)^{-p}$. Differentiating twice, we have \[v_{\alpha\beta}=p(-u)^{-p-1}\left(u_{\alpha\beta}-\frac{p+1}{u}u_\alpha u_\beta\right). \] Choose the frame in \eqref{Equ-coordinate}. Since $u_i=0$ for $1\leq i\leq n-1$, expanding $\sigma_n(\nabla^2v)$ along the last row and using \eqref{Equ-levelminor}, we have
	\begin{align*}
		\frac{\sigma_n(\nabla^2v)}{(p(-u)^{-p-1})^n}
		=&~\sigma_n(\nabla^2u)-\frac{p+1}{u}u_n^2\sigma_{n-1}(\nabla^2u|n)\\
		=&-\frac{(p+1)\sigma_n}{u}\left(\frac{1}{\sigma_n}\sum_{\alpha,\beta}\sigma_n^{\alpha\beta}u_\alpha u_\beta-\frac{u}{p+1}\right).
	\end{align*}
	Since $v_{ij}=p(-u)^{-p-1}u_{ii}\delta_{ij}$ and $u_{ii}>0$ for $1\leq i, j\leq n-1$, it suffices to prove $\sigma_n(\nabla^2v)>0$. Since $\sigma_n(\nabla^2u)<0$, this holds if and only if
	\begin{equation}\label{Equ-powercriterion}
		\frac{1}{\sigma_n}\sum_{\alpha,\beta}\sigma_n^{\alpha\beta}u_\alpha u_\beta-\frac{u}{p+1}<0.
	\end{equation}
	
	\begin{proof}[Proof of Theorem \ref{Theorem-power}]
		Let $u=u_r$ be as in the proof of Theorem \ref{Theorem-Green} and let
		\[\phi_r=\frac{1}{\sigma_n}\sum_{\alpha, \beta}\sigma_n^{\alpha\beta}u_\alpha u_\beta. \] By \eqref{Equ-level sign}, $L\phi_r\geq 0$. Applying \eqref{Estimate-height} as in the proof of Corollary \ref{Theorem-levels}, we have
		\begin{equation}\label{Equ-powerheight}
			\phi_r(x)\leq -\frac{u_r(x)}{G_k(R)-G_k(r)}\max_{\partial B_r}\phi_r
			+\bigg(1+\frac{u_r(x)}{G_k(R)-G_k(r)}\bigg)\max_{\partial\Omega}\phi_r.
		\end{equation}
		
		We first calculate the limit of $\frac{\phi_r}{G_k(R)-G_k(r)}$ as $r\rightarrow0^+$, uniformly on $\partial B_r$. For any $x_0\in\partial B_r$, choose $e_n=\frac{x_0}{r}$. In the following calculation, the indices $i,j$ run from $1$ to $n-1$. At $x_0$, we have \[u_i=0, \quad u_n=|\nabla u|, \quad u_{ij}=\frac{u_n}{r}\delta_{ij}. \] As in Gao, Ma and Zhang \cite{Gao-Ma-Zhang2023}, we use $x_nu_i-x_iu_n$ to estimate $u_{in}$. Since $x_nu_i-x_iu_n=0$ on $\partial B_r$, by \eqref{Equ-rotation}, \eqref{Equ-outergradient} and the maximum principle, we have
		\[\left|x_nu_i-x_iu_n\right|\leq C\left(1+\frac{u}{G_k(R)-G_k(r)}\right)\quad\mathrm{in}\ \Omega\setminus\overline B_r. \] Taking the normal derivative at $x_0$, we obtain
		\begin{equation}\label{Estimate-mixed}
			\frac{r|u_{in}|}{u_n}=\frac{|(x_nu_i-x_iu_n)_n|}{u_n}\leq \frac{C}{G_k(R)-G_k(r)}.
		\end{equation}
		Substituting $u_{ij}=\frac{u_n}{r}\delta_{ij}$ into the equation and using \eqref{Equ-normal} and \eqref{Equ-levelminor}, we have
		\begin{equation}\label{Equ-sphere}
			\begin{aligned}
				u_{nn}=&~-\frac{n-k}{k}\frac{u_n}{r}+\frac{k-1}{n-1}\frac{r}{u_n}\sum_i u_{in}^2, \\
				\phi_r=&~\frac{u_n^2}{u_{nn}-\frac{r}{u_n}\sum\limits_i u_{in}^2}
				=-\frac{k}{n-k}\frac{ru_n}{1+\frac{k}{n-1}\sum\limits_i\frac{r^2u_{in}^2}{u_n^2}}.
			\end{aligned}
		\end{equation}
		By \eqref{Estimate-normal}, \[\frac{rG_k'(r)}{G_k(R)-G_k(r)}\leq \frac{ru_n}{G_k(R)-G_k(r)} \leq \frac{rG_k'(r)}{G_k(2r_0)-G_k(r)}. \] Since $rG_k'(r)=-\frac{n-2k}{k}G_k(r)$ and $G_k(r)\rightarrow-\infty$, both sides tend to $\frac{n-2k}{k}$. Thus it follows by \eqref{Estimate-mixed} and \eqref{Equ-sphere} that 	\[\frac{\phi_r}{G_k(R)-G_k(r)}\rightarrow-\frac{n-2k}{n-k}\quad\mathrm{uniformly\ on}\ \partial B_r. \]
		
		By \eqref{Estimate-mass} and \eqref{Equ-greenflux}, $m=1$ and hence $u=G_{\Omega,0}$. Letting $r\rightarrow0$ in \eqref{Equ-powerheight} along the chosen subsequence and using the smooth convergence up to $\partial\Omega$ and \eqref{Equ-levelminor}, we obtain	\[\frac{1}{\sigma_n}\sum_{\alpha,\beta}\sigma_n^{\alpha\beta}u_\alpha u_\beta-\frac{n-2k}{n-k}u\leq\max_{\partial\Omega}\frac{u_\nu^{n+1}\kappa_1^{\partial\Omega}\cdots\kappa_{n-1}^{\partial\Omega}}{\sigma_n(\nabla^2u)}<0. \] Since $\frac{1}{p+1}=\frac{n-2k}{n-k}$ for $p=\frac{k}{n-2k}$, by \eqref{Equ-powercriterion} we obtain $\nabla^2v>0$ for $v=(-G_{\Omega,0})^{-\frac{k}{n-2k}}$. Since $G_{\Omega,0}=G_k+O(1)$ near the origin, $v$ is continuous at $0$ with $v(0)=0$. On each line through the origin, $v$ is convex on either side of $0$ and attains its minimum at $0$. Hence $v$ is convex in $\Omega$. The calculation on $B_R$ proves the optimality of the exponent.
	\end{proof}
	
	\begin{proposition}\label{Proposition-ball}
		Let $\frac{n}{2}\leq k<n$, $R>0$, and $u=G_{B_R,0}$. For every $p>0$, both $(-u)^{-p}$ and $-(-u)^p$ have a negative radial second derivative for all sufficiently small $r=|x|>0$. In particular, neither power transformation is convex.
	\end{proposition}
	\begin{proof}
		By \eqref{Equ-fundamental}, we know that $u(r)=G_k(r)-G_k(R)$, $u'(r)>0$ and $\frac{ru''}{u'}=\frac{k-n}{k}$. When $2k\geq n$, we have $-\frac{ru'}{u}\rightarrow0$ as $r\rightarrow0$. Therefore,	\[
		\begin{aligned}
			\frac{r[(-u)^{-p}]''}{[(-u)^{-p}]'}=&~\frac{k-n}{k}-(p+1)\frac{ru'}{u}\rightarrow\frac{k-n}{k}<0, \\
			\frac{r[-(-u)^p]''}{[-(-u)^p]'}=&~\frac{k-n}{k}+(p-1)\frac{ru'}{u}\rightarrow\frac{k-n}{k}<0.
		\end{aligned}\] Since both first derivatives are positive, the conclusion follows.
	\end{proof}

	\section{The Brunn-Minkowski inequality for Hessian capacity}\label{Section 6}
	
	In this section we assume $1\leq k<n/2$. We first apply Theorem \ref{Theorem-curvature} to the exterior Dirichlet problem and then prove Theorem \ref{Theorem-BM}.
	
	\subsection{The exterior Dirichlet problem} Let $K$ be a smooth uniformly convex body. After a translation, we may assume that $\overline B_\rho\subset\operatorname{int}K$ and $K\subset B_{r_0}$. We consider
	\begin{equation}\label{Equ-exterior}
		\begin{cases}
			\sigma_k(\nabla^2U)=0 & \mathrm{in} \ \mathbb R^n\setminus K, \\
			\hspace{12mm}U=-1 & \mathrm{on} \ \partial K, \\
			\hspace{12mm}U\rightarrow0 & \mathrm{as} \ |x|\rightarrow\infty.
		\end{cases}
	\end{equation}
	The existence and uniqueness of the admissible solution of \eqref{Equ-exterior} follow from Ma and Zhang \cite{Ma-Zhang2022}. We next prove the following regularity result.
	
	\begin{lemma}\label{Lemma-exterior}
		The admissible solution $U_K$ of \eqref{Equ-exterior} belongs to $C^\infty(\mathbb R^n\setminus\operatorname{int}K)$. Moreover, $|\nabla U_K|>0$ and each intermediate level set is a smooth closed strictly convex hypersurface.
	\end{lemma}
	
	\begin{proof}
		For $R$ sufficiently large, let $u=u_R$ be the solution of \eqref{Equ-ring} in $B_R\setminus K$ with $u=-1$ on $\partial K$ and $u=0$ on $\partial B_R$. By Theorem \ref{Theorem-ring}, $u$ is smooth and its level sets are strictly convex. We first show that
		\begin{equation}\label{Equ-exteriorbounds}
			c|x|^{1-\frac{n}{k}}\leq |\nabla u|\leq C|x|^{1-\frac{n}{k}}, \qquad
			|\nabla^2u|\leq C|x|^{-\frac{n}{k}},
		\end{equation}
		where $c, C>0$ are independent of $R$.
		
		We use the estimates of Ma and Zhang \cite{Ma-Zhang2022} for the approximating equations in $B_R\setminus K$. The corresponding admissible solutions $v_\varepsilon$ satisfy
		\[\begin{cases}
			0<\sigma_k(\nabla^2v_\varepsilon)\leq C\varepsilon^2 & \mathrm{in}\ B_R\setminus K, \\
			\hspace{1cm}v_\varepsilon=-1 & \mathrm{on}\ \partial K, \\
			\hspace{1cm}v_\varepsilon=b_\varepsilon & \mathrm{on} \ \partial B_R,
		\end{cases}\] where \[ b_\varepsilon=-\bigg(\frac{4r_0^2+\varepsilon^2}{R^2+\varepsilon^2}\bigg)^{\frac{n-2k}{2k}}. \] Moreover,  the estimates \eqref{Equ-exteriorbounds} hold with $v_\varepsilon$ in place of $u$, with constants independent of $\varepsilon$ and $R$. Here we have used $|x|\geq \rho$ in the estimate of the right hand side of the approximating equation. Since $1+b_\varepsilon\geq c>0$, the comparison principle yields \[u+A\varepsilon^{\frac{2}{k}}(|x|^2-R^2)\leq \frac{v_\varepsilon-b_\varepsilon}{1+b_\varepsilon}\leq u \quad \mathrm{in} \ B_R\setminus K\] for sufficiently large $A$. Fixing $R$ and letting $\varepsilon\rightarrow0$, we obtain \eqref{Equ-exteriorbounds} as before.
		
		On $\partial K$ and $\partial B_R$, respectively, the estimates \eqref{Equ-exteriorbounds} imply that \[\frac{\kappa_{n-1}}{|\nabla u|}=\frac{\kappa_{n-1}^{\partial K}}{u_\nu}\geq c, \qquad \frac{\kappa_{n-1}}{|\nabla u|}=\frac{1}{R u_\nu}\geq cR^{\frac{n-2k}{k}}.  \] Combining \eqref{Equ-ringcurv-ratio} with \eqref{Equ-tanlower}, we obtain
		\begin{equation}\label{Estimate-extlower}
			\lambda_{n-1}\geq |\nabla u|\kappa_{n-1}\geq c|\nabla u|^2\geq c|x|^{2-\frac{2n}{k}} \quad \mathrm{in} \ \overline B_R\setminus\operatorname{int}K.
		\end{equation}
		Since the level sets of $u$ are convex and enclose $B_\rho$, we have \[\sum_\alpha x_\alpha u_\alpha\geq\rho|\nabla u|. \]
		
		By the comparison principle, we have \[0\leq u_R-U_K\leq \max\limits_{\partial B_R}|U_K| \quad \mathrm{in} \ B_R\setminus K. \] Fix $r>2r_0$ and take $R>2r$. It follows from \eqref{Equ-exteriorbounds} and \eqref{Estimate-extlower} that the ellipticity constants in $B_{2r}\setminus K$ are independent of $R$. Applying the interior estimates near $\partial B_r$ and the boundary estimates near $\partial K$ as in the proof of Theorem \ref{Theorem-Green}, we have \[\|u_R\|_{C^{m,\gamma}(\overline B_r\setminus\operatorname{int}K)}\leq C(m,r), \quad m\geq 2. \] Letting $R\rightarrow\infty$, we conclude that $U_K$ is smooth up to $\partial K$ and satisfies \[\sum_\alpha x_\alpha(U_K)_\alpha>0, \qquad \kappa_{n-1}\geq c|\nabla U_K|>0. \]
		Hence every intermediate level set is a smooth closed strictly convex radial graph over $\mathbb{S}^{n-1}$.
	\end{proof}
	
	\subsection{The Hessian capacity} Following Trudinger and Wang \cite{Trudinger-Wang2002}, we define the relative $k$-Hessian capacity of a compact set $E\subset\subset B_R$ by \[\operatorname{cap}_k(E, B_R)=\sup\{\mu_k[\varphi](E)\mid \varphi\ \mathrm{is\ admissible\ in}\ B_R, \ -1<\varphi<0\}. \] Here $\mu_k[\varphi]$ denotes the $k$-Hessian measure
	associated with $\varphi$, which coincides with $\sigma_k(\nabla^2\varphi)dx$ when $\varphi$ is of class $C^2$. The absolute $k$-Hessian capacity is defined by \[\mathrm{Cap}_k(E)=\lim_{R\rightarrow\infty}\operatorname{cap}_k(E, B_R). \]
	Since the relative capacity is nonincreasing with respect to the outer domain, the limit exists and is independent of the choice of exhausting balls. A change of variables gives
	\begin{equation}\label{Equ-caphom}
		\mathrm{Cap}_k(b+sE)=s^{n-2k}\mathrm{Cap}_k(E)
	\end{equation}
	for any $b\in\mathbb{R}^n$ and $s>0$. 
	
	We extend $u_R$ and $U_K$ by $-1$ on $K$. As in the proof of Theorem \ref{Theorem-Green}, these extensions are admissible and their Hessian measures are supported on $\partial K$. If $\varphi$ is admissible in $B_R$, $\varphi\leq 0$ in $B_R$ and $\varphi\leq -1$ on $K$, then the comparison principle yields $\varphi\leq u_R$ in $B_R\setminus K$. Thus $u_R$ is the relative extremal function of $K$ in $B_R$. By the capacity formula of Labutin \cite{Labutin2002}, we have
	\begin{equation}\label{Equ-relative}
		\operatorname{cap}_k(K, B_R)=\mu_k[u_R](K)=\mu_k[u_R](B_R).
	\end{equation}
	It follows from \eqref{Equ-relative}, \eqref{Equ-flux} and the divergence theorem in $B_R\setminus K$ that \[\operatorname{cap}_k(K, B_R)=\frac{1}{k}\int_{\partial K}|\nabla u_R|^k\sigma_{k-1}(\kappa)\dd S. \]
	Letting $R\rightarrow\infty$ and using the $C^1$ convergence of $u_R$ to $U_K$ up to $\partial K$, we obtain
	\begin{equation}\label{Equ-capflux}
		\mathrm{Cap}_k(K)=\frac{1}{k}\int_{\partial K}|\nabla U_K|^k\sigma_{k-1}(\kappa)\dd S,
	\end{equation}
	where $\kappa_i$ are the principal curvatures of $\partial K$. In particular, for $K=\overline B_r$, we have \[U_K(x)=-\left(\frac{r}{|x|}\right)^{\frac{n-2k}{k}} \quad \mathrm{for} \ |x|\geq r. \] By \eqref{Equ-capflux}, \[\mathrm{Cap}_k(\overline B_r)=\left(\frac{n-2k}{kc_{n, k}}\right)^k r^{n-2k}. \] By monotonicity, the capacity of any convex body is positive and finite. 
	
	For $-1<s<0$, the exterior potential of $\{U_K\leq s\}$ is given by $-\frac{U_K}{s}$ in $\{U_K>s\}$. Applying \eqref{Equ-capflux} and the divergence formula in $\{-1<U_K<s\}$, we obtain
	\begin{align*}
		(-s)^k\mathrm{Cap}_k(\{U_K\leq s\})
		=&~\frac{1}{k}\int_{\{U_K=s\}}|\nabla U_K|^k\sigma_{k-1}(\kappa)\dd S\\*
		=&~\frac{1}{k}\int_{\partial K}|\nabla U_K|^k\sigma_{k-1}(\kappa)\dd S
		=\mathrm{Cap}_k(K).
	\end{align*}
	By the asymptotic estimate of Xiao \cite{Xiao2022} and the uniqueness of the exterior potential, there exists a constant $\gamma_K>0$ such that
	\begin{equation}\label{Equ-farfield}
		|x|^{\frac{n-2k}{k}}(-U_K(x))\rightarrow\gamma_K\quad\mathrm{as}\ |x|\rightarrow\infty
	\end{equation}
	uniformly in direction. This asymptotic behavior, together with the negativity of $U_K$ on compact sets, implies that 
	\begin{equation}\label{Equ-levelballs}
		\overline B_{(\gamma_K-\delta)^{\frac{k}{n-2k}}}\subset
		(-s)^{\frac{k}{n-2k}}\{U_K\leq s\}\subset\overline B_{(\gamma_K+\delta)^{\frac{k}{n-2k}}},
	\end{equation}
	provided $\delta\in(0, \gamma_K)$ and $s<0$ sufficiently small. By \eqref{Equ-caphom}, the capacity of the middle set is $\mathrm{Cap}_k(K)$.  Letting $\delta\rightarrow0$ and using the capacity formula for balls, we obtain
	\begin{equation}\label{Equ-mass}
		\mathrm{Cap}_k(K)=\left(\frac{(n-2k)\gamma_K}{kc_{n,k}}\right)^k.
	\end{equation}
	
	\subsection{Proof of the Brunn--Minkowski inequality} We now use the regularity and asymptotic properties established above to prove the Brunn--Minkowski inequality for the $k$-Hessian capacity.
	\begin{proof}[Proof of Theorem \ref{Theorem-BM}] 
		We may assume that $0<\lambda<1$. Let $K_\lambda=(1-\lambda)K_0+\lambda K_1$ and $u=U_{K_\lambda}$. Following Colesanti and Salani \cite{Colesanti-Salani2003}, we define a function $v$ by prescribing its sublevel sets as
		\begin{equation}\label{Def-Minkowski}
			\{v\leq s\}=(1-\lambda)\{U_{K_0}\leq s\}+\lambda\{U_{K_1}\leq s\} \quad \mathrm{for} \ -1\leq s<0.
		\end{equation}
		By Lemma \ref{Lemma-exterior}, these sublevel sets form a strictly increasing family of convex bodies, starting from $K_\lambda$ at $s=-1$ and exhausting $\mathbb R^n$ as $s\rightarrow0^-$. We shall prove that
		\begin{equation}\label{Equ-supportsuper}
			\sigma_k(\nabla^2v)\leq 0\quad\mathrm{in}\ \mathbb R^n\setminus K_\lambda.
		\end{equation}
		
		For $y\in\mathbb R^n\setminus\{0\}$ and $-1<s<0$, let \[h^l(y, s)=\max_{\{U_{K_l}\leq s\}}\langle x, y\rangle, \quad \mathrm{for} \ l=0, 1. \] It follows from the definition of $v$ that the support function of $\{v\leq s\}$ is given by
		\begin{equation}\label{Equ-support}
			h(y, s)=(1-\lambda)h^0(y, s)+\lambda h^1(y, s).
		\end{equation}
		Throughout the following calculation, Greek and Latin subscripts on the support functions denote partial derivatives with respect to the corresponding components of $y$. 
		
		By Lemma \ref{Lemma-exterior}, the unique point $x=x(y, s)$ on $\{U_{K_l}=s\}$ with outer unit normal $y/|y|$ depends smoothly on $y$ and $s$. Differentiating the identities $h^l(y, s)=\langle x, y\rangle$ and $U_{K_l}(x)=s$, we obtain
		\begin{align*}
			h^l_\alpha=&~x_\alpha+\sum_\beta y_\beta\frac{\partial x_\beta}{\partial y_\alpha}=x_\alpha, \\ 
			h^l_s=&\sum_\beta y_\beta\frac{\partial x_\beta}{\partial s}=\frac{|y|}{|\nabla U_{K_l}|}.
		\end{align*}
		Consequently, \[U_{K_l}(\nabla_yh^l)=s, \qquad \nabla U_{K_l}(\nabla_yh^l)=\frac{1}{h^l_s}y, \qquad h^l_s>0. \] For each fixed $l$, at $y=e_n$, we choose $e_1, e_2, \ldots, e_{n-1}$ along the principal directions of $\{U_{K_l}=s\}$ at the corresponding point $x$. Then \[h^l_{\alpha n}=0, \qquad h^l_{ij}=\frac{1}{\kappa_i}\delta_{ij}. \] The first identity follows from the fact that $h^l$ is homogeneous of degree one in $y$, while the second follows by differentiating the unit normal with respect to $y_j$. 
		
		It follows from \eqref{Equ-support} that $h_s>0$ and $\nabla_y^2h$ is positive definite on $e_n^\perp$ at $y=e_n$. Since $h_{ns}=h_s$ at this point, the Jacobian determinant of the map $x=\nabla_yh(y, s)$ with respect to local coordinates $y_1, y_2, \ldots, y_{n-1}$ on $\mathbb S^{n-1}$ and the variable $s$ is $h_s\sigma_{n-1}(\nabla_y^2h)>0$. Thus, $v$ is smooth in $\mathbb{R}^n\setminus{K_\lambda}$ and satisfies \[v(\nabla_yh)=s, \qquad \nabla v(\nabla_yh)=\frac{y}{h_s}. \] At $y=e_n$, choosing $e_1, e_2, \ldots, e_{n-1}$ along the principal directions of $\{v=s\}$, we have \[h_{ij}=\frac{\delta_{ij}}{\kappa_i}, \qquad h_{\alpha n}=0, \qquad h_{ns}=h_s. \] Unless otherwise stated, the derivatives of $h$ are evaluated at $(e_n, s)$ and those of $v$ at $\nabla_yh(e_n, s)$. By Longinetti and Salani \cite{Longinetti-Salani2007}, for $1\leq j\leq n$ we have
		\begin{equation}\label{Equ-levelsum}
			h_s^{j+2}\sigma_j(\nabla^2v)=\sigma_{j-2}(\kappa)-\sigma_{n-1}(\kappa)\sigma_{n-j+1}(\nabla^2_{y, s}h).
		\end{equation}
		The homogeneity relation $h(ry, s)=rh(y, s)$ for $r>0$ yields \[rh_{\alpha\beta}(re_n, s)=h_{\alpha\beta}, \qquad h_{\alpha s}(re_n, s)=h_{\alpha s}, \qquad	h_{ss}(re_n, s)=rh_{ss}. \] Thus, compared with $\nabla_{y, s}^2h(e_n, s)$, each principal minor of $r\nabla_{y, s}^2h(re_n, s)$ involving the last row and column is multiplied by $r^2$, while all other principal minors remain unchanged. Note that 	\[\sigma_{n-1}(\kappa)\sigma_{n-j+1}(\nabla_y^2h)=\sigma_{j-2}(\kappa). \] By \eqref{Equ-levelsum}, we obtain
		\begin{equation}\label{Equ-lastminors}
			\begin{aligned}
				&~r^{n-j+1}\sigma_{n-1}(\kappa)\sigma_{n-j+1}(\nabla_{y,s}^2h(re_n,s))\\
				=&~(1-r^2)\sigma_{j-2}(\kappa)+r^2\sigma_{n-1}(\kappa)\sigma_{n-j+1}(\nabla_{y,s}^2h)\\
				=&~\sigma_{j-2}(\kappa)-r^2h_s^{j+2}\sigma_j(\nabla^2v).
			\end{aligned}
		\end{equation}
		
		For $l=0,1$, Lemma \ref{Lemma-exterior}, \eqref{Equ-tanlower} and Lemma \ref{Lemma-branch} imply that \[\sigma_k(\nabla^2U_{K_l})=0, \qquad \sigma_j(\nabla^2U_{K_l})<0, \quad k<j\leq n. \] Applying the scaling identity \eqref{Equ-lastminors} to $h^l$, we obtain \[\sigma_{n-j+1}(\nabla_{y, s}^2h^l(re_n, s))\geq 0, \quad k\leq j\leq n. \]
		Thus $\nabla_{y, s}^2h^l(re_n, s)\in\overline\Gamma_{n-k+1}$, where the cone is taken in dimension $n+1$. By \eqref{Equ-support} and the convexity of the G\r{a}rding cone, at $(re_n, s)$ we have 	\[\nabla_{y, s}^2h=(1-\lambda)\nabla_{y, s}^2h^0+\lambda\nabla_{y, s}^2h^1\in\overline\Gamma_{n-k+1}. \] Taking $j=k$ in \eqref{Equ-lastminors}, we obtain \[h_s^{k+2}\sigma_k(\nabla^2v)\leq \frac{1}{r^2}\sigma_{k-2}(\kappa). \] Since $\nabla_yh(re_n, s)=\nabla_yh(e_n, s)$, letting $r\rightarrow\infty$ gives the desired inequality \eqref{Equ-supportsuper}.
		
		We next prove that $u\leq v$. For sufficiently large $R$ and any $\varepsilon>0$, consider the function \[u+\varepsilon(|x|^2-R^2)-v \quad  \mathrm{in} \ B_R\setminus K_\lambda. \] At an interior maximum point, we would have \[\nabla^2v\geq \nabla^2u+2\varepsilon I, \qquad \sigma_k(\nabla^2v)\geq \sigma_k(\nabla^2u+2\varepsilon I)>0, \] since $\nabla^2u\in\overline\Gamma_k$. This contradicts \eqref{Equ-supportsuper}. Hence the maximum is attained on the boundary. Using the boundary condition $u=v=-1$ on $\partial K_\lambda$ and letting $\varepsilon\rightarrow0$ and then $R\rightarrow\infty$, we obtain \[u(x)-v(x)\leq \lim_{R\rightarrow\infty}\max\bigg\{0, \max_{\partial B_R}(u-v)\bigg\}=0. \] Consequently, \[(1-\lambda)\{U_{K_0}\leq s\}+\lambda\{U_{K_1}\leq s\}\subset\{U_{K_\lambda}\leq s\} \quad \mathrm{for} \ -1<s<0. \] Multiplying both sides of this inclusion by $(-s)^{\frac{k}{n-2k}}$ and applying \eqref{Equ-levelballs}, we obtain \[(1-\lambda)(\gamma_{K_0}-\delta)^{\frac{k}{n-2k}}+\lambda(\gamma_{K_1}-\delta)^{\frac{k}{n-2k}}\leq (\gamma_{K_\lambda}+\delta)^{\frac{k}{n-2k}}\] for sufficiently small $\delta>0$ and all $s<0$ sufficiently close to zero. Letting $\delta\rightarrow0$ yields \[\gamma_{K_\lambda}^{\frac{k}{n-2k}} \geq (1-\lambda)\gamma_{K_0}^{\frac{k}{n-2k}} +\lambda\gamma_{K_1}^{\frac{k}{n-2k}}. \] Together with \eqref{Equ-mass}, this proves \eqref{Equ-BM}. 
		
		Finally, if $K_1=b+cK_0$ with $c>0$, then $K_\lambda=\lambda b+(1-\lambda+\lambda c)K_0$, and equality in \eqref{Equ-BM} follows from \eqref{Equ-caphom}.
	\end{proof}
	
	\section*{Declaration of AI use.} The authors used OpenAI's ChatGPT to assist in developing and checking the proofs throughout this paper and in finding a suitable auxiliary function for the proof of regularity. The auxiliary functions used in the curvature estimates are based on the first author's previous work. The authors take full responsibility for the content of this paper.
	
	\bibliographystyle{plain}
	
	\bibliography{k_Green}
	
\end{document}